\documentclass[11pt,letterpaper]{article}
\usepackage[T1]{fontenc}
\usepackage{lmodern}
\ifdefined\pdfglyphtounicode
  \InputIfFileExists{glyphtounicode.tex}{\pdfgentounicode=1}{}
\fi
\usepackage{amsmath,amssymb,amsthm,mathtools}
\usepackage[letterpaper,margin=1.02in,top=0.98in,bottom=0.98in]{geometry}
\usepackage{microtype}
\usepackage{needspace}
\usepackage{tikz}
\usetikzlibrary{arrows}
\definecolor{figInk}{RGB}{31,46,61}
\definecolor{figTeal}{RGB}{19,100,94}
\definecolor{figTint}{RGB}{228,241,238}
\definecolor{figRust}{RGB}{169,57,29}
\definecolor{figGrey}{RGB}{81,98,112}
\tikzset{
  paper diagram/.style={x=1pt,y=1pt,font=\footnotesize,
    text=figInk,line cap=round,line join=round,>=stealth',
    every node/.style={inner sep=1.3pt,outer sep=0pt}},
  panel heading/.style={font=\small\bfseries},
  diagram axis/.style={->,figInk,line width=.55pt},
  diagram guide/.style={figGrey!65,densely dashed,line width=.45pt},
  diagram boundary/.style={figTeal,line width=1.05pt},
  diagram focus/.style={figRust,line width=1.6pt},
  diagram note/.style={font=\scriptsize\itshape},
  diagram divider/.style={figGrey!28,line width=.4pt},
  diagram arrow/.style={->,figInk,line width=.65pt}
}
\usepackage[hidelinks]{hyperref}

\hypersetup{
  pdftitle={Sharp reversed space-time estimates for the three-dimensional Schrodinger equation},
  pdfauthor={Bowen An, Wenjuan Li, Huiju Wang},
  pdfkeywords={Schrodinger equation, reversed mixed norms, maximal estimates, Fourier extension, wave packets, polynomial partitioning}
}
\numberwithin{equation}{section}
\newtheorem{theorem}{Theorem}[section]
\newtheorem{corollary}{Corollary}[section]
\newtheorem{lemma}{Lemma}[section]
\newtheorem{proposition}{Proposition}[section]
\theoremstyle{definition}
\newtheorem{definition}{Definition}[section]
\theoremstyle{remark}
\newtheorem{remark}{Remark}[section]
\newcommand{\R}{\mathbb R}
\newcommand{\Z}{\mathbb Z}
\newcommand{\eps}{\varepsilon}
\newcommand{\calA}{\mathcal A}
\newcommand{\calD}{\mathcal D}
\newcommand{\ind}{\mathbf 1}
\newcommand{\dd}{\,d}
\newcommand{\norm}[1]{\left\lVert#1\right\rVert}
\newcommand{\br}[1]{\langle #1\rangle}
\newcommand{\dist}{\operatorname{dist}}
\newcommand{\supp}{\operatorname{supp}}
\newcommand{\Sch}{Schr\"odinger}

\newcommand{\pstar}{p_\ast}

\newcommand{\wt}{\widetilde}
\newcommand{\opE}{\mathsf E}
\newcommand{\coef}{\mathfrak C}
\allowdisplaybreaks[2]
\makeatletter
\renewcommand\section{\@startsection{section}{1}{\z@}%
  {-3.0ex \@plus -0.8ex \@minus -0.2ex}{1.25ex \@plus 0.2ex}%
  {\normalfont\large\bfseries}}
\renewcommand\subsection{\@startsection{subsection}{2}{\z@}%
  {-2.5ex \@plus -0.6ex \@minus -0.2ex}{1.05ex \@plus 0.2ex}%
  {\normalfont\normalsize\bfseries}}
\renewcommand\subparagraph{\@startsection{subparagraph}{5}{\z@}%
  {1.6ex \@plus 0.3ex \@minus 0.2ex}{-0.65em}%
  {\normalfont\normalsize\bfseries}}
\renewcommand{\@seccntformat}[1]{\csname the#1\endcsname.\enspace}
\makeatother

\title{\textbf{Sharp reversed space--time estimates for the
three-dimensional Schr\"odinger equation}}
\author{Bowen An,\quad Wenjuan Li,\quad Huiju Wang
  \thanks{This work is supported by the National Key R\&D Program of China
    (No.~2023YFA1010800) and the Natural Science Foundation of China
    (Nos.~12301113 and 12271435).}
}

\begin{document}

	\date{}
\maketitle

\begin{abstract}
We settle the corrected form of Planchon's conjecture on reversed space-time estimates for the free Schr\"odinger equation in three dimensions. More precisely, for \(1\le p,q<\infty\), we prove that the global estimate
\[
\|e^{it\Delta}f\|_{L_x^pL_t^q(\mathbb R^3\times\mathbb R)}
\lesssim \|f\|_{\dot H^{3/2-3/p-2/q}(\mathbb R^3)}
\]
holds if and only if
\[
q\ge 2,\qquad p\ge\frac{30}{11},\qquad
\frac4p+\frac1q\le\frac32.
\]
In particular, we obtain the endpoint estimate at
\((p,q)=(30/11,30)\), where the necessary conditions arising from
the wave packet and maximal function examples are simultaneously
sharp. Even with the weighted restriction estimate at \(a=30/11\),
Lin's interpolation criterion requires \(p>36/13\) on the critical
line. Our result covers the remaining segment
\(30/11\le p\le36/13\), including both endpoints. We also establish
the sharp global \(L^{30/11}\) Schr\"odinger maximal estimate for
frequency-localized data.

The main ingredient is a weighted extension estimate exhibiting a strict gain in decay for waves with separated frequencies. For measures with at most cubic growth and mass at most \(T^{-1}\) on unit balls, we show that frequency separation improves the optimal linear decay \(T^{-1/30}\) by a positive power of \(T\). We obtain this improvement through a geometric localization of tangential wave packets to affine planes and an iteration of polynomial partitions at two distinct scales. The additional decay allows us to sum simultaneously over the frequency and time scales at the critical endpoint.
\end{abstract}

\section{Introduction}\label{sec:intro}
\subsection{The problem and the main result}
For a Schwartz function $f$ on $\R^3$, write
\[
 Uf(x,t)=e^{it\Delta}f(x)
   =\int_{\R^3}e^{i(x\cdot\xi-t|\xi|^2)}\widehat f(\xi)\dd\xi,
 \qquad
 \widehat f(\xi)=(2\pi)^{-3}\int_{\R^3}e^{-ix\cdot\xi}f(x)\dd x.
\]
We consider estimates of the form
\begin{equation}\label{intro:question}
 \norm{Uf}_{L_x^pL_t^q}
 \lesssim \norm f_{\dot H^s(\R^3)},\qquad
 \norm{Uf}_{L_x^pL_t^q}
 =\left(\int_{\R^3}\left(\int_{\R}|Uf(x,t)|^q\dd t\right)^{p/q}
 \dd x\right)^{1/p}.
\end{equation}
Here the time norm is taken first. The order of integration is of
particular importance in this problem. Already for data in a fixed
frequency annulus, a Galilean transformation replaces the vertical
lines of integration by oblique lines. Scaling forces
$s=3/2-3/p-2/q$ in \eqref{intro:question}.

Planchon \cite{Planchon} studied reversed space--time estimates in
connection with the two-dimensional cubic nonlinear \Sch{} equation.
Lee, Rogers and Vargas \cite{LRV} obtained endpoint estimates in
higher dimensions. In the formulation of Planchon's conjecture in
\cite[Conjecture 1.2]{LMY}, the proposed conditions in dimension
three are $2\le p,q<\infty$ and $4/p+1/q\le3/2$. A moving wave
packet forces the latter inequality, and separated time translates
force $q\ge2$.

There is an additional obstruction from the maximal function.
For data supported in a fixed annulus, $Uf(x,\cdot)$ has bounded
time-frequency support. Bernstein's
inequality bounds its supremum by its $L_t^q$ norm. The examples
of Du, Kim, Wang and Zhang \cite{DKWZ}, in the form given by
\cite[Proposition 5.2]{Lin}, therefore require
\begin{equation}\label{nec}
 p\ge\max_{m\in\{1,2,3\}}
 \left(2+\frac4{2+m+3/m}\right)=\frac{30}{11}.
\end{equation}
In particular, for $8/3<p<30/11$ the finite exponent
$q=2p/(3p-8)$ gives equality in $4/p+1/q\le3/2$, yet
\eqref{intro:question} fails. See also \cite[Remark 5.3]{Lin}.
The following theorem settles the corrected three-dimensional
problem for finite exponents.

\begin{theorem}\label{th:main}
Let $1\le p,q<\infty$ and $s=3/2-3/p-2/q$. Then
\begin{equation}\label{fullrange}
 \norm{Uf}_{L_x^pL_t^q}\lesssim_{p,q}\norm f_{\dot H^s(\R^3)}
\end{equation}
holds if and only if
\begin{equation}\label{cond}
 q\ge2,\qquad p\ge30/11,\qquad 4/p+1/q\le3/2 .
\end{equation}
Here $\dot H^s$ is the completion of Schwartz functions whose Fourier
transforms vanish near zero, in the norm $\norm{|\xi|^s\widehat f}_2$.
\end{theorem}

The two nontrivial boundaries of \eqref{cond} meet at
$(p_*,q_*)=(30/11,30)$. In particular, Theorem~\ref{th:main} gives
\begin{equation}\label{endpoint}
 \norm{Uf}_{L_x^{30/11}L_t^{30}}\lesssim\norm f_{\dot H^{1/3}}.
\end{equation}

Moreover the time rearrangement used in the proof yields the
stronger norm $L_t^{30,30/11}$ at this point (see
Corollary~\ref{cor:lorentz}).
Once \eqref{endpoint} is known, the rest of the sufficient range
can also be obtained on a fixed annulus from the spherical restriction
estimate at $(4,2)$, followed by Bernstein's inequality and summation
over annuli (see Section~\ref{sec:sum}).

\begin{corollary}[Frequency-localized maximal estimate]\label{cor:maximal}
For $N>0$ and $\supp\widehat f\subset\{\xi:N/2\le|\xi|\le2N\}$,
\begin{equation}\label{eq:maximal}
 \left\|\sup_{t\in\R}|Uf(x,t)|\right\|_{L_x^{30/11}(\R^3)}
 \lesssim N^{2/5}\norm f_2 .
\end{equation}
The spatial exponent cannot be lowered, even for $N=1$.
\end{corollary}

For comparison, the local maximal estimate in
\cite[Theorem 1.1 and Table 2]{DL} holds in dimension three at
$p=96/35$ with a factor $R^\eps$ on balls of radius $R$ for data
in the unit frequency ball. Summing \eqref{eq:maximal} over the
annuli $N=2^{-j}$, $j\ge0$, gives a global estimate at $30/11$
for the same frequency support, since $\sum_{j\ge0}2^{-2j/5}<\infty$.
The frequency restriction matters here. The summation in
Theorem~\ref{th:main} over all annuli uses $q<\infty$.

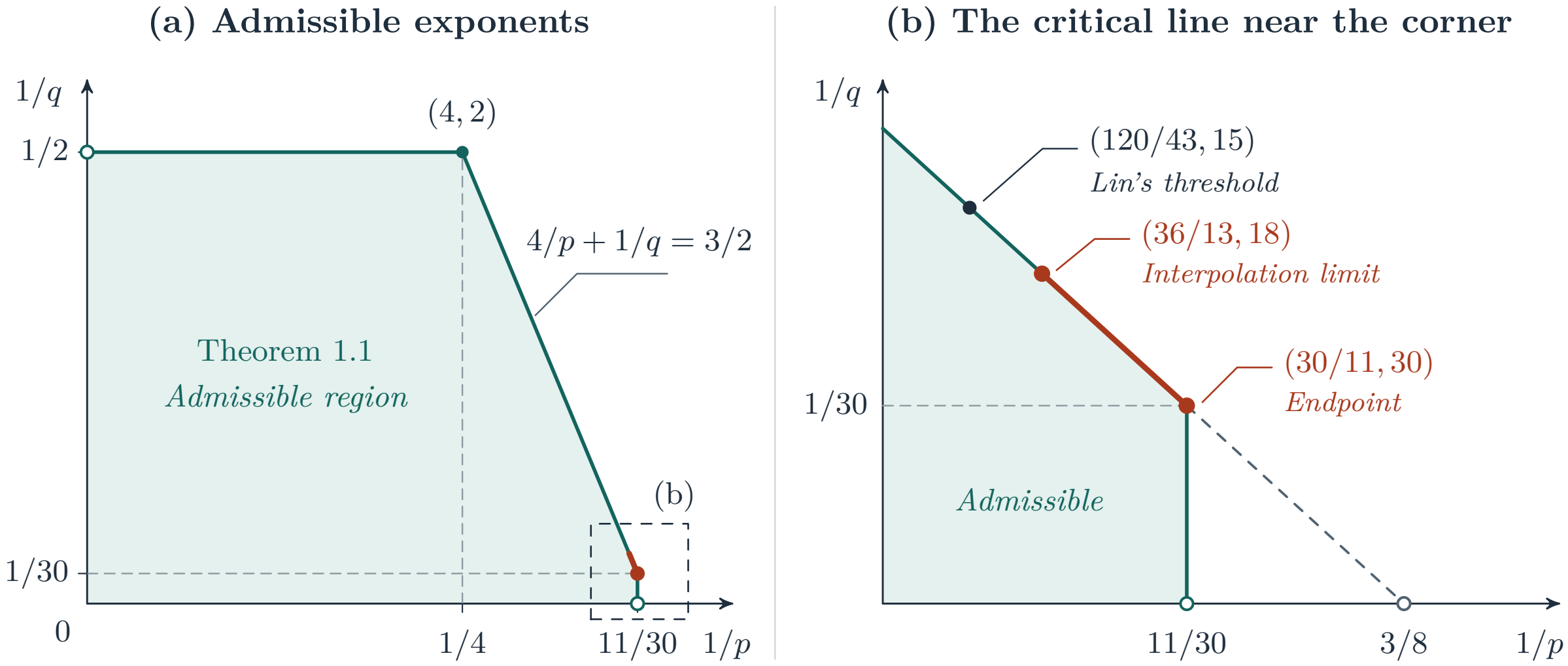
\begin{figure}[!htbp]
\centering
\begin{tikzpicture}[paper diagram]
  \node[panel heading] at (107,185) {(a) Admissible exponents};
  \node[panel heading] at (346,185) {(b) The critical line near the corner};
  \draw[diagram divider] (224,2)--(224,190);

  % Full range. Here x = 26 + 432/p and y = 18 + 260/q.
  \fill[figTint] (26,18)--(26,148)--(134,148)--(184.4,26.667)
                --(184.4,18)--cycle;
  \draw[diagram axis] (26,18)--(212,18);
  \draw[diagram axis] (26,18)--(26,169);
  \node at (12,165) {$1/q$};
  \node at (210,6) {$1/p$};
  \node at (19,10) {$0$};
  \draw[diagram guide] (134,18)--(134,148) (26,26.667)--(184.4,26.667);
  \draw[figInk] (134,18)--(134,15.5) (184.4,18)--(184.4,15.5)
                (23.5,148)--(26,148) (23.5,26.667)--(26,26.667);
  \node at (134,6) {$1/4$};
  \node at (184.4,6) {$11/30$};
  \node[anchor=east] at (22,148) {$1/2$};
  \node[anchor=east] at (22,26.667) {$1/30$};
  \draw[diagram boundary] (26,148)--(134,148)--(182,32.444)
                          (184.4,26.667)--(184.4,18);
  \draw[diagram focus] (182,32.444)--(184.4,26.667);
  \fill[figTeal] (134,148) circle (1.8pt);
  \fill[figRust] (184.4,26.667) circle (2.1pt);
  \draw[figTeal,fill=white,line width=.75pt] (26,148) circle (1.8pt)
                                                (184.4,18) circle (1.8pt);
  \node at (134,159) {$(4,2)$};
  \node[text=figTeal] at (83,91) {Theorem~\ref{th:main}};
  \node[text=figTeal,font=\footnotesize\itshape] at (83,77) {Admissible region};
  \draw[figGrey,line width=.45pt] (155,101)--(167,113)--(193,113);
  \node at (185,122) {$4/p+1/q=3/2$};
  \draw[figInk,dashed,line width=.5pt] (171,13.5) rectangle (199,41);
  \node at (195,49) {(b)};

  % The cutoffs correspond to p = 120/43, 36/13, 30/11.
  \fill[figTint] (255,18)--(255,154.8)--(342.5,75)--(342.5,18)--cycle;
  \draw[diagram axis] (255,18)--(450,18);
  \draw[diagram axis] (255,18)--(255,169);
  \node at (242,165) {$1/q$};
  \node at (444,6) {$1/p$};
  \draw[diagram guide] (255,75)--(342.5,75);
  \node[anchor=east] at (252,75) {$1/30$};
  \draw[diagram boundary] (255,154.8)--(300.833,113) (342.5,75)--(342.5,18);
  \draw[diagram focus] (300.833,113)--(342.5,75);
  \draw[figGrey,dashed,line width=.7pt] (342.5,75)--(405,18);
  \fill[figInk] (280,132) circle (2pt);
  \draw[figInk,line width=.45pt] (284,134)--(301,149)--(311,149);
  \node[anchor=west] at (313,151) {$(120/43,15)$};
  \node[anchor=west,diagram note] at (313,139.5) {Lin's threshold};
  \fill[figRust] (300.833,113) circle (2.35pt) (342.5,75) circle (2.35pt);
  \draw[figRust,line width=.5pt] (305,114)--(316,123)--(326,123)
                            (347,76)--(357,86)--(367,86);
  \node[anchor=west,text=figRust] at (328,124) {$(36/13,18)$};
  \node[anchor=west,diagram note,text=figRust] at (328,112.5) {Interpolation limit};
  \node[anchor=west,text=figRust] at (369,87) {$(30/11,30)$};
  \node[anchor=west,diagram note,text=figRust] at (369,75.5) {Endpoint};
  \node[font=\footnotesize\itshape,text=figTeal] at (297,48) {Admissible};
  \draw[figTeal,fill=white,line width=.75pt] (342.5,18) circle (1.8pt);
  \draw[figGrey,fill=white,line width=.75pt] (405,18) circle (1.8pt);
  \node at (342.5,6) {$11/30$};
  \node at (405,6) {$3/8$};
\end{tikzpicture}
\caption{\small The range in Theorem~\ref{th:main}. The axes are $1/p$ and
$1/q$, while the labels of marked points give $(p,q)$. The heavy segment
in (b) is the part of the critical line left open by Lin's interpolation
argument even assuming the weighted restriction estimate at $a=30/11$.
The dashed continuation violates $p\ge30/11$.}
\label{fig:range}
\end{figure}

\begin{remark}
On the critical line, Lin's criterion \cite[Theorem 1.1]{Lin}
takes the form $a/p+(3-a)/q<1$ for a weighted restriction
exponent $a$. The Du--Li exponent $a=96/35$ gives $p>120/43$
on this line. Substituting $a=30/11$ and $1/q=3/2-4/p$ gives
\[
 \frac{18}{11p}+\frac9{22}<1,
 \qquad\text{or equivalently}\qquad p>\frac{36}{13}.
\]
Thus this interpolation argument would still leave
$30/11\le p\le36/13$ on the critical line. We keep track of
the distribution in time before summing over frequency scales.
Figure~\ref{fig:range} shows the remaining segment on a larger scale.
\end{remark}

% Figure 1. Both panels use reciprocal coordinates. In the detail,
% x = 255 + 7500(1/p - .355), y = 18 + 1710/q.

\subsection{Weighted estimates for separated waves}
Write
\[
 \opE_n g(x,t)=\int_{\R^n}e^{i(x\cdot\xi-t|\xi|^2)}g(\xi)\dd\xi,
 \qquad \opE=\opE_3.
\]
A measure $\mu$ on $\R^4$ is called admissible for $T\ge1$ if
\begin{equation}\label{admiss}
 \mu(B_r)\le r^3\quad(r\ge1),\qquad \mu(B_1)\le T^{-1}
\end{equation}
for all balls. Fixed multiplicative constants on the right are allowed
by normalization. The relevance of the second condition is as follows.
In a finite space--time box, on each vertical line choose a set $A_T(x)$
of length at most $T$ where $|Uf(x,t)|$ is largest. The measure
\[
 d\mu_T=T^{-1}\ind_{A_T(x)}(t)\dd x\dd t
\]
has mass at most $C r^3\min(1,r/T)$ in a ball of radius $r$.
Consequently \eqref{admiss} retains information on the length of
the time sets selected in estimating the mixed norm.

We use $\mathcal B(F_1,F_2)=\min(|F_1|,|F_2|)$.
The following two estimates are the principal intermediate results.

\begin{theorem}\label{th:sep}
Let $p=p_*$ and let $g_1,g_2$ be supported in a fixed bounded frequency
cube, with their supports separated by a fixed positive distance.
For every $0<\beta<1/30$ and every admissible measure,
\begin{equation}\label{sep}
 \norm{\mathcal B(\opE g_1,\opE g_2)}_{L^p(d\mu)}
 \lesssim_\beta T^{-\beta}\max_i\norm{g_i}_2 .
\end{equation}
\end{theorem}

\begin{theorem}\label{th:corner}
Under the hypotheses of Theorem~\ref{th:sep}, there exists $\tau>0$
such that
\begin{equation}\label{intro:strict}
 \norm{\mathcal B(\opE g_1,\opE g_2)}_{L^p(d\mu)}
 \lesssim T^{-1/30-\tau}\max_i\norm{g_i}_2 .
\end{equation}
\end{theorem}

The first theorem suffices for the entire region \eqref{cond}
except its corner. The second involves a strict gain at the critical
power $1/30$. To explain why this gain is needed, consider a frequency
cube of side $\theta$ about $\xi_0$. The change of variables
\[
 (x,t)\longmapsto(\theta(x-2t\xi_0),\theta^2t)
\]
takes $\mu$ to a measure satisfying \eqref{admiss} after multiplication
of the pushforward by $\theta^4$, with $\max(1,\theta T)$ in place
of $T$. The $L^2$-normalized change of frequency variables contributes
the factor $\theta^{3/2-4/p_*}=\theta^{1/30}$.
At the corner the time rearrangement contributes $T^{1/30}$.
Thus if the separated bound has decay $b(T)$, the factor to be
summed over the frequency and time scales is
\[
 k(\theta T),\qquad
 k(s)=s^{1/30}b(\max(1,s)).
\]
By Lemma~\ref{lem:mixed}, it suffices to have
$\sum_{j\in\Z} k(2^j)^{4/15}<\infty$. With
$b(T)=T^{-1/30-\tau}$ the kernel has geometric decay in both directions.
The power $T^{-1/30}$ alone would give a constant kernel when
$\theta T\ge1$. This is the obstruction at the corner.

\begin{remark}
The exponent $1/30$ is optimal for the corresponding linear weighted
estimate. In fact the frequency summation applied to
Theorem~\ref{th:corner} gives
\begin{equation}\label{intro:linearsharp}
 \norm{\opE g}_{L^{p_*}(d\mu)}\lesssim T^{-1/30}\norm g_2
\end{equation}
for data in a fixed cube. For sharpness take a normalized packet
supported in a frequency ball of radius $T^{-1}$ about a fixed
nonzero frequency. The modulus of its extension is $\gtrsim T^{-3/2}$ on a tube of
spatial radius $cT$ and time length $cT^2$. Put $d\mu=c_0T^{-1}\dd x\dd t$
on the tube and zero outside. For $1\le r\le T$ its mass in $B_r$ is
$O(c_0r^4/T)$, and for $r\ge T$ it is $O(c_0T^2r)$. A sufficiently
small $c_0$ makes it admissible. The total mass is comparable to
$T^4$, and the resulting norm is bounded below by
$T^{-3/2+4/p_*}=T^{-1/30}$. The strict improvement in
Theorem~\ref{th:corner} is therefore a consequence of frequency
separation.

The optimal exponent for separated data remains open. One can
nevertheless bound it from above. Fix distinct bounded numbers
$a_1,a_2$ and let $g_i$ be the $L^2$-normalized indicator of
\[
 \{|\xi_1-a_i|\le H^{-2},\ |\xi_2|,|\xi_3|\le H^{-1}\},
 \qquad H\gg1 .
\]
For a small fixed $c>0$, both extensions have modulus
$\gtrsim H^{-2}$ on
$\Omega=\{|x_1|,|t|\le cH^2,\ |x_2|,|x_3|\le cH\}$.
Indeed after removal of the phase at $a_i e_1$, the phase
variation on either box is $O(c)$ there. The measure
$d\mu=c_0 H^{-1}\ind_\Omega\dd x\dd t$ has mass comparable to
$H^5$ and satisfies
\[
 \mu(B_r)\lesssim c_0\min(r^4/H,Hr^2)\le c_0 r^3
 \quad(r\ge1)
\]
up to an absolute factor. Thus a sufficiently small $c_0$ gives
\eqref{admiss} with $T=H$. It follows that
\[
 \norm{\mathcal B(\opE g_1,\opE g_2)}_{L^{p_*}(d\mu)}
 \gtrsim H^{-2+5/p_*}=H^{-1/6}.
\]
In particular any uniform decay $T^{-\beta}$ for separated waves
requires $\beta\le1/6$, so the gain $\tau$ in
Theorem~\ref{th:corner} is at most $2/15$.
\end{remark}

\subsection{Outline of the proof}
The proof of the separated estimates rests on an estimate for two
families of packets of radius $H$ and length $H^2$. We normalize the
squared $\ell^2$ norm of the coefficients in each family to be at
most one. On the tangential part of a polynomial partition the
incident frequencies at a point are constrained to an affine plane.
Proposition~\ref{prop:tangent} shows that this part satisfies the
strong estimate
\[
 \norm{\mathcal B(F_1,F_2)}_{L^{p_*}(X,d\nu)}
 \lesssim (1+d+E)^C T^{-1/25}.
\]
Here $d$ is the degree of the hypersurface and $E/H$ the tangency
tolerance. The measure $\nu$ satisfies the growth condition only up
to radius $H$. Since $1/25>1/30$, this estimate provides the local
gain required in both Theorems~\ref{th:sep} and~\ref{th:corner}.
Its proof has two parts.

First suppose that the packets can be grouped according to frequency
lines, each group having width $D/H$. As in \cite[Section 6]{Planar},
we project a narrow group onto its frequency line. Here we have two
transverse variables, and we need a distribution estimate which
retains the unit ball bound on the measure. We derive the requisite
sixth power estimate from \cite[Theorem 5.1]{Planar}.
To apply this estimate we construct positive weights by decoupling
within successive frequency cubes. When three noncollinear children
contribute, the weights reduce the relevant sixth power integral to
a fourth power integral. Proposition 3.1 of \cite{Planar} gives a
strict saving for such triples. To apply that proposition we
express the projected fields in terms of exact planar extensions
in Section~\ref{sec:trans}. The three-direction Kakeya
inequality then combines the savings for two separated families.
For small level sets we use a redistribution of energy on a shorter
time interval, working in coordinates moving with the packets.

To describe the second part, denote the two squared packet envelopes
on a level set of measure $A$ by $a_1,a_2$, up to fixed factors.
The single-tube and intersecting-tube bounds give
$Aa_i\lesssim H^4$ and $Aa_1a_2\lesssim H^3$. We use the parameter
\[
 L=\max\left(1,\frac{H^4}{Aa_1},\frac{H^4}{Aa_2},
                         \frac{H^3}{Aa_1a_2}\right)
\]
to measure the distance from equality in these bounds.
The preceding estimates yield, for a level $\lambda$,
\[
 \lambda A^{1/p_*}
 \lesssim_\eps (1+d+E)^{C_\eps} D^\eps T^{-9/200}L^{-c_*},
 \qquad c_*>0
\]
with $c_*$ independent of $\eps$. The localization of tubes to
planes in \cite[Section 7]{Planar} suggests how to remove the loss
in $D$. In our setting the tubes lie in $\R^4$ and the bounds
above concern two separated families. We choose representative
lines from one family by their contacts with tubes of the other.
Suppose two tubes with separated directions pass near a common
point and meet the same two representatives away from that point,
at separated times. Then both tubes lie near a common two-plane. The plane may be chosen in terms of the
representatives alone. This gives groups of width at most
$(CLT)^C/H$. The estimate for the maximum over groups allows us
to keep both original envelopes and hence the gain in $L$.
Absorbing the width loss leaves a factor $L^{-c'}$, $c'>0$,
which we shall use at the corner.

For Theorem~\ref{th:sep}, a localization argument first finds a ball
on which a definite portion of the mass is dispersed at a smaller
radius. Polynomial partitioning makes the cellular contribution
small by the energy bound. Transverse contributions are small by the
dispersal, and the tangential contribution is handled by
Proposition~\ref{prop:tangent}.

The argument at the corner uses the same local estimate in a
different way. On a time interval of relative length $f$, the
single-tube envelope bound improves from $H^4$ to
$O((f+H^{-1})H^4)$. Hence the gain in $L$ yields a gain on short
time intervals. We use two wall radii. The finer radius rules out
dispersed mass for the original pair of separated waves. At the
coarser radius the short-time estimate would force precisely such
dispersal for a tangential part of a single wave. This permits us to
follow one packet subfamily through successive partitions while
retaining quantitative control of its energy and its mass. The
iteration proves Theorem~\ref{th:corner}.

\subsection{Organization and notation}
Section~\ref{sec:sum} proves necessity and reduces sufficiency to
estimates for separated waves. Section~\ref{sec:packets} introduces
the packet model. The main steps in the proof are
\[
\begin{array}{rcl}
 \text{Sections \ref{sec:frame}--\ref{sec:small}}
 &\xrightarrow{\ \S\ref{sec:relative}\ }&
 \text{Proposition \ref{prop:relative}}
 \xrightarrow{\ \S\ref{sec:planes}\ }
 \text{Proposition \ref{prop:tangent} and \eqref{restricted}}\\[3pt]
 \text{Proposition \ref{prop:tangent}}
 &\xrightarrow{\ \S\S\ref{sec:global}\text{--}\ref{sec:finish}\ }&
 \text{Theorem \ref{th:sep}}\ \Longrightarrow\
 \text{Corollary \ref{cor:maximal}}\\[3pt]
 \text{Theorem \ref{th:sep} and \eqref{restricted}}
 &\xrightarrow{\ \S\ref{sec:limit}\ }&
 \text{Theorem \ref{th:corner}}
 \xrightarrow{\ \text{Lemma \ref{lem:mixed}}\ }
 \text{Theorem \ref{th:main} at the corner}.
\end{array}
\]
For the last step it is important to retain the factor $L^{-c'}$
in \eqref{restricted} before summing the level sets
(see Corollary~\ref{cor:restricted}). The planar results used in
the first step are stated in the notation of this paper in
Sections~\ref{sec:frame} and~\ref{sec:trans}.

In the sections on packet and weighted estimates we set $p=p_*$,
except in statements involving a general pair of exponents.
We use $z=(x,t)$, $v_\xi=2\xi$, and $B_r$ for a Euclidean ball
of radius $r$ with arbitrary centre. The notation $A\lesssim B$
means $A\le CB$, and $A\sim B$ means that both $A\lesssim B$ and
$B\lesssim A$ hold. We write $\br z=1+|z|$. Constants may depend
on the fixed frequency region, the fixed separation and the profile
bounds. A factor $(1+d+E)^{O_\eps(1)}$ has a finite exponent depending
on $\eps$ and uniform in $d,E$ and all scale parameters.
Packet sums are initially finite. Lemma~\ref{lem:projected} gives
the partition bounds for finite Borel measures, including their
projections. In the global localization argument we first use
compactly supported densities, then pass to general measures as
explained at the end of Section~\ref{sec:finish}.

\begin{center}
\small
\renewcommand{\arraystretch}{1.16}
\begin{tabular}{@{}l@{\qquad}l@{}}
\hline
Symbol & Meaning in the proof\\
\hline
$T$ & Reciprocal upper bound for the mass of a unit ball\\
$H,\ H^2$ & Spatial radius and time scale of a packet\\
$d,\ E/H$ & Degree bound and tangency tolerance\\
$D/H,\ L$ & Frequency width and the level set parameter in \eqref{L}\\
$e(F),\ W_F$ & Squared coefficient norm and its envelope in \eqref{weight}\\
$P_I,\ S$ & Weights for the sixth power and the sum over triples in \eqref{Sdef}\\
$u,\ h=H/u$ & Reciprocal side of a frequency cube and rescaled packet radius\\
$\sigma,\ m,\ e$ & Original probability measure, retained mass and wave energy in \S\ref{sec:limit}\\
$h,\ \varsigma$ & Exponents $p/2$ and $27/20$ in the iteration in \S\ref{sec:limit}\\
\hline
\end{tabular}
\end{center}

\section{A separated estimate and critical summation}\label{sec:sum}
We first establish the summation criterion, which also applies to the
packet decompositions below. We then prove necessity and deduce
Theorem~\ref{th:main} away from the corner from Theorem~\ref{th:sep}.
Subdivide a fixed frequency cube into dyadic cubes of
relative side $\theta$. Write $I\leftrightarrow J$ if their closures
are disjoint and their parents have intersecting closures. The distance
of the two cubes is then comparable to $\theta$. For a sum $F$ write
$F_I$ for its part in $I$, using half-open cubes.

\subsection{Frequency summation}

\begin{lemma}\label{lem:tree}
Let $S_j$ be the maximum of $\sum_{I\in\mathcal C}|F_I|$ over
collections of cubes of generation $j$ whose closures have a common
point. Then
\begin{equation}\label{tree}
 |F|\le S_m+C\sum_{j=1}^m
       \max_{I\leftrightarrow J,\ \theta=2^{-j}}\mathcal B(F_I,F_J).
\end{equation}
If $e_I^2$ is the mass of $I$ under a finite positive measure $\omega$,
then, for $p>2$,
\begin{equation}\label{energytree}
 \sum_{I\leftrightarrow J} e_{\min}^{\,2}e_{\max}^{\,p-2}
 \lesssim_p \omega(\R^3)^{p/2},
 \qquad e_{\min}=\min(e_I,e_J),\quad e_{\max}=\max(e_I,e_J).
\end{equation}
\end{lemma}
\begin{proof}
Among the children of a maximizing collection for $S_{j-1}$, those
larger than the maximum in \eqref{tree} have pairwise intersecting
closures. Axis-parallel boxes with this property have a common point.
There are at most $4^3$ children in all, which proves the recurrence.

For the second assertion use finitely many adjacent dyadic grids.
For each pair choose a cube $Q$ in one of the grids containing both
members with side at most a fixed multiple of theirs. This covering
property follows, for example, by using the three grids in one
dimension with offsets $0,(-1)^j/3,-(-1)^j/3$ in units of the side
at generation $j$, and taking products. At a fixed depth $b$ below $Q$,
the descendants meeting $I$ and those meeting $J$ are disjoint
collections. For $r=p/2>1$ and $0\le a\le b'$,
\[
 a(b')^{r-1}\lesssim_r (a+b')^r-a^r-(b')^r.
\]
The expression on the right is increasing in each argument. Thus a
pair costs at most a constant times
$\omega(Q)^r-\sum_{Q'\in\calD_b(Q)}\omega(Q')^r$,
where $\calD_b(Q)$ denotes all descendants at depth $b$.
Each $Q$ occurs a bounded number of times. Sum the differences
separately in the $b$ residue classes of generations.

For clarity, the convexity inequality follows from
$(a+b')^r-(b')^r\ge r a(b')^{r-1}$ and $a^r\le a(b')^{r-1}$.
In taking the descendants of $Q$, merge those meeting $I$ and those
meeting $J$ into two separate groups. Superadditivity of the power
$r>1$ shows that the difference for $Q$ dominates the difference for
these groups, even if either group extends outside its original cube.
The groups have masses at least $e_I^2,e_J^2$. The telescoping sums
are each bounded by the $r$th power of the total mass.
\end{proof}

For a cube of side comparable to $\theta$ near $\xi_0$ use the map
\begin{equation}\label{scaling}
 \Phi(z)=(\theta(x-2t\xi_0),\theta^2t),\qquad
 \mu'=\theta^4\Phi_\#\mu .
\end{equation}
For $0<\theta\le1$ the inverse image of $B_r$ is covered by
$O(\theta^{-1})$ balls of radius $Cr/\theta$. The inverse image of
$B_1$ is also covered by $O(\theta^{-5})$ unit balls. Thus $\mu'$
satisfies \eqref{admiss} up to constants, with
$T'=\max(1,\theta T)$. The $L^2$-normalized change of frequency variables
gives the factor
\begin{equation}\label{capexp}
 \theta^{3/2-4/p}=\theta^{1/30}.
\end{equation}

Indeed if $\wt g(\eta)=\theta^{3/2}g(\xi_0+\theta\eta)$, then
$\norm{\wt g}_2=\norm g_2$ and
\[
 \opE g(z)=\theta^{3/2}e^{i(x\cdot\xi_0-t|\xi_0|^2)}
 \opE\wt g(\Phi(z)).
\] Consequently the $p$th power of the weighted
norm changes by $\theta^{3p/2-4}$. The ball covering in
\eqref{scaling} gives growth $\theta^4\theta^{-1}(r/\theta)^3=r^3$,
and the unit ball bound is at most $C\theta^4\theta^{-5}T^{-1}$.
Taking the smaller of these two bounds at radius one gives the
claimed parameter.
In applying this observation to $I\leftrightarrow J$, one can rescale
by $\min(1,C\theta)$, with $C$ fixed, so that the rescaled pair lies in
the original cube with a fixed separation. We take this separation
sufficiently small throughout. Larger separations are then allowed.
Bounded enlargements of the frequency region are handled by a fixed
dilation and translation.

\subsection{The mixed-norm criterion}

\begin{lemma}\label{lem:mixed}
Let $2<P<Q<\infty$ satisfy $4/P+1/Q\le3/2$.
Suppose that for separated supports as in Theorem~\ref{th:sep}
\[
 \norm{\mathcal B(\opE g_1,\opE g_2)}_{L^P(d\mu)}
 \lesssim b(T)\max_i\norm{g_i}_2
\]
for a positive function $b$ comparable on intervals $[s,2s]$,
$s\ge1$. Put $k(s)=s^{1/Q}b(\max(1,s))$. If
$\sum_{l\in\Z} k(2^l)^{1-2/P}<\infty$, then \eqref{fullrange}
holds for $(P,Q)$.
\end{lemma}
\begin{proof}
Let $B_R$ be the best constant for the mixed norm on
$[-R,R]^3\times[-R,R]$, with Fourier support in a fixed cube, and
extend the restriction $F$ of $\opE g$ by zero. For dyadic $T>0$
and $x\in[-R,R]^3$ choose $A_T(x)\subset[-R,R]$ of length $T$
where $|F(x,\cdot)|$ is largest, taking the whole set on which
$|F(x,\cdot)|>0$ if its length is at most $T$. Put
$A_T(x)=\varnothing$ for $x\notin[-R,R]^3$. Using the measurable
quantile of $|F(x,\cdot)|$ and taking ties in increasing order of
time makes $(x,t)\mapsto\ind_{A_T(x)}(t)$ measurable. Put
\[
 d\mu_T=T^{-1}\ind_{A_T(x)}(t)\dd x\dd t .
\]
This measure is supported in the box and satisfies \eqref{admiss}
up to constants with parameter $\max(1,T)$. For $I\leftrightarrow J$ write
$g_I=g\ind_I$, $e_I=\norm{g_I}_2$. By \eqref{scaling} and the hypothesis,
\[
 T^{1/Q}\norm{\mathcal B(\opE g_I,\opE g_J)}_{L^P(d\mu_T)}
 \lesssim \theta^{3/2-4/P-1/Q} k(\theta T)e_{\max}
 \le k(\theta T)e_{\max}
\]
up to a constant. By H\"older on each time set, the same left side
is bounded by $B_Re_{\min}$. More explicitly, H\"older gives
$T^{1/Q-1/P}|A_T(x)|^{1/P-1/Q}\le1$, and the minimum is bounded
by the field with smaller data norm. Combining this with the rescaled
separated bound gives
\[
 T^{P/Q}\norm{\mathcal B(\opE g_I,\opE g_J)}_{L^P(d\mu_T)}^P
 \lesssim B_R^2 k(\theta T)^{P-2}e_{\min}^2e_{\max}^{P-2}.
\]
Here the powers of the two estimates are $2$ and $P-2$. This is
the reason for using the energy inequality \eqref{energytree}.

Let $F_x^*$ denote the decreasing rearrangement of $|F(x,\cdot)|$.
Since $P<Q$ and $|A_T(x)|=T$ whenever $F_x^*(T)>0$,
\[
 \norm F_{L_x^PL_t^Q}^P
 \lesssim\sum_{T\in 2^\Z}T^{P/Q}\norm{F_x^*(T)}_{L_x^P}^{P}
 \le\sum_{T\in 2^\Z}T^{P/Q}\norm{F}_{L^P(d\mu_T)}^P .
\]
In \eqref{tree}, $S_m\to0$ pointwise by absolute continuity of the
integral of $|g|$. Taking the maximum at a scale in $\ell^P$ gives
\[
 \norm F_{L_x^PL_t^Q}
 \lesssim B_R^{2/P}
 \left\|\sum_\theta k(\theta T)^{1-2/P}
   \left(\sum_{I\leftrightarrow J\text{ at }\theta}
    e_{\min}^2e_{\max}^{P-2}\right)^{1/P}\right\|_{\ell_T^P}.
\]
Let $a_j^P$ be the inner sum at $\theta=2^{-j}$, with $a_j=0$
for $j\le0$. By \eqref{energytree}, $\sum_j a_j^P\lesssim_P\norm g_2^P$.
Writing $T=2^l$, we obtain by Young's inequality
\[
 \left\|\sum_j k(2^{l-j})^{1-2/P}a_j\right\|_{\ell_l^P}
 \le \left(\sum_l k(2^l)^{1-2/P}\right)\norm{a}_{\ell^P}.
\]
Thus $B_R\lesssim B_R^{2/P}$. Since $B_R$ is finite by
Cauchy--Schwarz and $2/P<1$, it is bounded independently of $R$.

For frequency $|\xi|\sim N$ the norm scales by
$N^s$ with $s=3/2-3/P-2/Q$. The time frequencies of $UP_Nf$ satisfy
$|\sigma|\sim N^2$ for spatial Littlewood--Paley projections $P_N$.
The square function inequality in time at each $x$, followed by
Minkowski in $L_x^{P/2}L_t^{Q/2}$, gives
\[
 \norm{Uf}_{L_x^PL_t^Q}^2
 \lesssim\left\|\sum_N|UP_Nf|^2\right\|_{L_x^{P/2}L_t^{Q/2}}
 \le \sum_N\norm{UP_Nf}_{L_x^PL_t^Q}^2
 \lesssim\sum_N N^{2s}\norm{P_Nf}_2^2 .
\]
This is first proved for finite sums and then extended by density.
\end{proof}

\begin{remark}
The summation criterion is independent of the three-dimensional
geometry used in the remainder of the paper. In $n$ spatial
dimensions start with growth $\mu(B_r)\lesssim r^n$ and the same
unit-ball bound, and replace $\theta^4\Phi_\#\mu$ by
$\theta^{n+1}\Phi_\#\mu$. The rescaled unit ball condition still
has parameter $\max(1,\theta T)$. For $2<P<Q<\infty$ the same
proof yields the mixed norm whenever the separated estimate has
decay $b(T)$, the corresponding kernel is summable to power
$1-2/P$, and $n/2-(n+1)/P-1/Q\ge0$. The Sobolev exponent is then
$n/2-n/P-2/Q$. The remaining question in each dimension is the
corresponding geometric estimate for separated waves.
\end{remark}

\begin{proposition}\label{prop:criterion}
The estimate \eqref{endpoint} follows if \eqref{sep} holds with
$T^{-\beta}$ replaced by $T^{-1/30}(\log(2+T))^{-a}$ for some
$a>15/4$.
\end{proposition}
\begin{proof}
In Lemma~\ref{lem:mixed} take $P=30/11$ and $Q=30$.
The series over $l\ge0$ converges because
$a(1-2/P)=4a/15>1$. The terms for $l<0$ decay geometrically.
\end{proof}

\subsection{Necessary conditions}
We include the packet and time-translation tests for completeness.
Choose a nonnegative smooth function $\phi$ supported in the unit
ball with positive integral, and take $g(\xi)=\delta^{-3/2}
\phi((\xi-e_1)/\delta)$ for $0<\delta\ll1$. The $L^2$ norm is independent
of $\delta$. Direct substitution gives
\[
 \opE g(x,t)=\delta^{3/2}e^{i(x_1-t)}
 \int e^{i[\delta(x-2te_1)\cdot\eta-\delta^2t|\eta|^2]}
          \phi(\eta)\dd\eta .
\]
For $|x-2te_1|\le c\delta^{-1}$ and $|t|\le c\delta^{-2}$ the
integral has a positive real part, uniformly in $\delta$, for small
fixed $c$. The spatial projection of a smaller such tube has volume
comparable to $\delta^{-4}$. Above each of its points the time set has
length comparable to $\delta^{-1}$. Hence the proposed estimate on
an annulus implies
\[
 1\gtrsim\delta^{3/2-4/p-1/q},
\]
which forces the sloping boundary in \eqref{cond}.

For the time restriction, fix smooth annular data $g$ such that
$|\opE g|$ has a positive lower bound on a product of a spatial ball
and a time interval about zero. Put
$g_M=\sum_{j=1}^M e^{ijL|\xi|^2}g$. On the same spatial ball,
the other time translates contribute at most
$C\sum_{k\ne0}(L|k|)^{-2}$ on the $j$th translated time interval by
nonstationary phase. Fix $L$ large enough to retain the lower bound.
Also $|\langle e^{ijL|\xi|^2}g,e^{ikL|\xi|^2}g\rangle|
\lesssim(1+L|j-k|)^{-2}$ by integration by parts. Thus
$\norm{g_M}_2\lesssim M^{1/2}$, whereas
$\norm{\opE g_M}_{L_x^pL_t^q}\gtrsim M^{1/q}$. Letting $M$ increase
gives $q\ge2$.

For the last restriction we give the argument of
\cite[Proposition 5.2]{Lin} in dimension three. If
$\supp\widehat f\subset\{|\xi|\sim R\}$, Bernstein's inequality
in time and \eqref{fullrange} give
\[
 \left\|\sup_{t\in\R}|Uf(\cdot,t)|\right\|_p
 \lesssim R^{2/q}\norm{Uf}_{L_x^pL_t^q}
 \lesssim R^{3/2-3/p}\norm f_2 .
\]
By approximation this holds for all $L^2$ data on the annulus.
Taking $n=3$ and $m=2$ in \cite[Proposition 2.1]{DKWZ}, for each
$R>1$ we have such an $f_R$ of norm one and a set
$E_R\subset B(0,1)$ of measure comparable to $R^{-1/2}$ on which
\[
 \sup_{t\in\R}|Uf_R(x,t)|\gtrsim R^{1/3+1/4}.
\]
Consequently $R^{7/12-1/(2p)}\lesssim R^{3/2-3/p}$, which gives
$p\ge30/11$ on letting $R\to\infty$.

\subsection{Sufficiency away from the corner}
\begin{proof}[Proof of Theorem~\ref{th:main} away from the corner]
For $P=30/11$ and $Q>30$ choose $1/Q<\beta<1/30$
in \eqref{sep} and apply Lemma~\ref{lem:mixed}.
Next fix $30/11<P\le 3$ and $4/P+1/Q=3/2$.
Choose $3<r<10/3$. Tao's bilinear restriction theorem
\cite{Tao} implies for separated supports
\begin{equation}\label{taoweight}
 \norm{\mathcal B(\opE g_1,\opE g_2)}_{L^r(d\mu)}
 \lesssim_r T^{-1/r}(\norm{g_1}_2\norm{g_2}_2)^{1/2}.
\end{equation}
In fact $G=(\opE g_1)(\opE g_2)$ has bounded Fourier support in
space-time. Reproduce $G$ by convolution with a Schwartz kernel
$\phi$. H\"older gives $|G|^{r/2}\lesssim |\phi|*|G|^{r/2}$, and
$\norm{|\phi|*\mu}_\infty\lesssim T^{-1}$ by the unit ball bound.
Now apply the Lebesgue space estimate at $r/2>3/2$.

Write $1/P=(1-a)/\pstar+a/r$. H\"older between
\eqref{sep} and \eqref{taoweight} gives the power
$b(T)=T^{-b_0}$ with $b_0=(1-a)\beta+a/r$. Since
\[
 b_0-1/Q=a(5/r-3/2)-(1-a)(1/30-\beta),
\]
one has $b_0>1/Q$ for $\beta$ sufficiently close to $1/30$.
Lemma~\ref{lem:mixed} proves the assertion on this segment.

For the rest, first restrict to $1/2\le|\xi|\le2$.
Plancherel in time with $\sigma=r^2$, followed by Minkowski, gives
\[
 \norm{\opE g}_{L_x^4L_t^2}^2
 \lesssim \int_{1/2}^2 r^3
 \left\|\int_{\mathbb S^2}e^{irx\cdot\omega}
                  g(r\omega)\dd\sigma_{\mathbb S^2}(\omega)\right\|_4^2\dd r
 \lesssim \norm g_2^2.
\]
For the last inequality cover the sphere by finitely many small caps.
On the sum of a cap with itself, $\sigma_{\mathbb S^2}*\sigma_{\mathbb S^2}$
is bounded, since its density is $2\pi |x|^{-1}\ind_{\{|x|<2\}}$.
For a cap with surface measure $\sigma_0$ and data $a$, one has
pointwise
\[
 |(a\sigma_0)*(a\sigma_0)|^2
 \le (\sigma_0*\sigma_0)
       \big((|a|^2\sigma_0)*(|a|^2\sigma_0)\big).
\]
Integration gives the fourth power bound by $C\norm a_2^4$,
uniformly for $1/2\le r\le2$ after dilating space.
Mixed H\"older between $(4,2)$ and $(3,6)$ covers the last segment.
On the fixed annulus the Fourier support in each variable is bounded,
so convolution with reproducing kernels and Minkowski give the
estimate when either exponent increases. Every pair in
\eqref{cond} other than the corner is obtained in this way, using
the vertical boundary for $Q>30$. Rescaling and the same time square
function argument give \eqref{fullrange}.
\end{proof}

\section{Packets and tangency}\label{sec:packets}

The remaining sections use a packet representation with compactly
supported profiles. This permits us to retain subfamilies according
to their intersections with cells and walls. In
Section~\ref{sec:finish} we relate this representation to exact
extensions in both directions. We begin with the geometric estimates
that determine the normalization throughout the proof.
Let $H\ge1$. We use sums of the form
\begin{equation}\label{packets}
 F(x,t)=H^{-3/2}\sum_{\ell}c_\ell e^{i(x\cdot\xi_\ell-t|\xi_\ell|^2)}
 \psi_\ell\left(\frac{x-b_\ell-v_{\xi_\ell}t}{H},\frac{t}{H^2}\right).
\end{equation}
The $\xi_\ell$ lie in a fixed cube. Every unit ball contains at most
a fixed number of the points $(b_\ell/H,H\xi_\ell)$. The profiles are
supported in a fixed box and have $C^N$ norm at most one, for a
sufficiently large finite $N$. Fixed changes in these bounds cost
only a constant by subdivision and normalization. Use
\begin{equation}\label{weight}
 \begin{split}
  w_\ell(z)&=\left(1+\frac{|x-b_\ell-v_{\xi_\ell}t|}H+
          \frac{|t|}{H^2}\right)^{-P_0},\\
  W_F&=\sum_\ell |c_\ell|^2w_\ell,\qquad e(F)=\sum_\ell|c_\ell|^2 ,
 \end{split}
\end{equation}
where $P_0\ge100$ is fixed. Subscripts on $W$ and $e$ indicate
restriction of the packet index set. We call $e(F)$ the energy of
the given representation.

For the packet estimates we require only
\begin{equation}\label{localmu}
 \nu(B_r)\le r^3\quad(1\le r\le H),\qquad
 \nu(B_1)\le T^{-1},\qquad T\ge1 .
\end{equation}
At this scale the following elementary estimates will be useful.
\begin{lemma}\label{lem:elementary}
For frequency separated families $F_1,F_2$,
\begin{align}
 \int W_F\dd z &\lesssim H^5 e(F),&
 \int W_F\dd\nu &\lesssim H^4 e(F),\label{single}\\
 \int W_1W_2\dd\nu &\lesssim H^3 e(F_1)e(F_2),&
 \int |F|^2\dd z &\lesssim H^2e(F). \label{double}
\end{align}
For a frequency cube $I$ of side $1/u$, $1\le u\le H$,
\begin{equation}\label{crude}
 |F_I|\lesssim H^{-3/2}(1+H/u)^{3/2}\sqrt{W_I}.
\end{equation}
The last two estimates concerning $F$ also hold for bounded families
of profiles obtained by differentiating in the natural coordinates
of a cap after removing its central phase.
\end{lemma}
\begin{proof}
A tube of radius $H$ and length $O(H^2)$ has volume $O(H^5)$
and is covered by $O(H)$ balls of radius $H$. Its $\nu$-mass is
therefore $O(H^4)$. If two separated tubes meet at time $t_0$,
then any other time $t$ of simultaneous contact satisfies
\[
 |v_{\xi_1}-v_{\xi_2}|\,|t-t_0|\lesssim H .
\]
The time set has length $O(H)$ and the intersection is covered
by $O(1)$ balls of radius $H$, so it has mass $O(H^3)$.
The corresponding bounds for the decaying weights follow by writing
each weight as a sum of indicators of dyadic enlargements with
coefficients $O(2^{-jP_0})$. For example, expanding $W_1W_2$ and
using the weighted intersection bound gives
\[
 \int W_1W_2\dd\nu
 \le\sum_{\ell,k}|c_{1,\ell}|^2 |c_{2,k}|^2
        \int w_{1,\ell}w_{2,k}\dd\nu
 \lesssim H^3 e(F_1)e(F_2).
\] A dilation of their radii and lengths
by $2^j$ costs at most a fixed dimensional power of $2^j$, which is
summable against the tails in \eqref{weight}. This proves the first
three estimates. For fixed $|t|\lesssim H^2$, the spatial inner
product of two normalized packets, by integration by parts, is
$O_M(\br{H(\xi_\ell-\xi_k)}^{-M})$ and vanishes unless their spatial
centres differ by $O(H)$. The change
$(b/H,H\xi)\mapsto ((b+2t\xi)/H,H\xi)$ is uniformly bi-Lipschitz.
Schur's test and integration in time prove the last part of
\eqref{double}. The number of nonzero summands at a point in $F_I$
is $O((1+H/u)^3)$, which gives \eqref{crude}.

In fact, after grouping the frequencies on the unit lattice in the
$H\xi$ variables, only boundedly many spatial centres can be incident
within each lattice cube. Cauchy--Schwarz with $w_\ell\gtrsim1$
on the compact support then gives
\[
 |F_I|\lesssim H^{-3/2}
 \left(\sum_{\ell\text{ active}}1\right)^{1/2}
 \left(\sum_{\ell\in I}|c_\ell|^2w_\ell\right)^{1/2}.
\]
The same calculation applies to the indicated normalized derivatives.
\end{proof}

We choose a large fixed constant $C_*$ compared with all support
radii in \eqref{packets}. A packet is \emph{incident} to $z=(x,t)$
if $|x-b_\ell-v_{\xi_\ell}t|\le C_*H$. Incidence is tested at the
time of $z$, even when the actual profile vanishes there.

\begin{definition}\label{def:tangent}
Let $E\ge E_*$, where $E_*$ is a sufficiently large absolute constant.
We consider two hypotheses on a set $X$ with $|t|\lesssim H^2$.
\begin{enumerate}
\item[(i)] At each $z\in X$ the frequencies of the incident packets
are within $E/H$ of a line that may depend on $z$.
\item[(ii)] There is a nonsingular real algebraic hypersurface
$Z(P)$ of degree at most $d$ and a fixed spatial unit vector $e$.
At each $z\in X$ there is an anchor $z_0=(x-a(z)e,t)\in Z(P)$ with
$|a(z)|\le C_*H$. Up to sign,
$n(z_0)=\nabla_xP(z_0)/|\nabla_xP(z_0)|$ is within $1/10$ of $e$.
Every incident packet satisfies
\begin{equation}\label{tangent}
 |(\partial_t+v_{\xi_\ell}\cdot\nabla_x)P(z_0)|
 \le (E/H)|\nabla_xP(z_0)|.
\end{equation}
\end{enumerate}
The anchor can be chosen measurably by ordering the finitely many
simple roots in the indicated interval. In (i) take $d=1$.
\end{definition}

Both hypotheses imply that the incident frequencies at each point
are within $O(E/H)$ of a plane.

For (ii), put $n=\nabla_xP/|\nabla_xP|$ at the anchor. The condition
reads
$|2\xi_\ell\cdot n+\partial_tP/|\nabla_xP||\le E/H$.
All the incident frequencies therefore lie near the same affine
plane, including when their packet profiles vanish at the test point.
This feature is needed when we localize or differentiate the
profiles. Both hypotheses pass to subfamilies and are preserved
under \eqref{scaling} for a single frequency
cluster, with scale $\theta H$ in place of $H$. Indeed, spatial
distances at equal time are multiplied by $\theta$, the spatial normal
is unchanged, and the ratio on the left of \eqref{tangent} to
$|\nabla_xP|$ is divided by $\theta$. The transformed polynomial has
the same degree. The packet representation changes by a phase and
the factor $\theta^{3/2}$, with the same profiles and multiplicity.
The growth calculation following \eqref{scaling} applies up to
$\theta H$.

\begin{proposition}[Tangential estimate]\label{prop:tangent}
Let the two separated families in \eqref{packets} have energy at most
one and satisfy either hypothesis of Definition~\ref{def:tangent} on
$X$. For measures satisfying \eqref{localmu},
\begin{equation}\label{tangtarget}
 \norm{\mathcal B(F_1,F_2)}_{L^p(X,d\nu)}
 \lesssim (1+d+E)^C T^{-1/25}.
\end{equation}
The constants are independent of $H$ and of the coefficients of $P$.
\end{proposition}

Here is the estimate with a loss from which we will deduce
Proposition~\ref{prop:tangent}. A family has \emph{width} $D/H$ if
its frequencies lie within $C D/H$ of one fixed affine line, where
$1\le D\le H$. We always allow $D=H$. We need a version for several
disjoint groups of packets, each with its own line. Partition each
family into groups $F_{i,r}$ with $\sum_r e(F_{i,r})\le1$ and write
\begin{equation}\label{groups}
 V_i=\max_r |F_{i,r}|,\qquad W_i=\sum_r W_{i,r}.
\end{equation}
Throughout, separation is imposed between the two full families.
Suppose that on $X$,
\begin{equation}\label{level}
 V_i\ge\lambda,\qquad a_1\le W_1<2a_1,\quad a_2\le W_2<2a_2,
 \qquad A=\nu(X)>0 .
\end{equation}
Set
\begin{equation}\label{L}
 y=A/H^5,\qquad
 L=\max\left(1,\frac{H^4}{Aa_1},\frac{H^4}{Aa_2},
                         \frac{H^3}{Aa_1a_2}\right).
\end{equation}

By Lemma~\ref{lem:elementary}, $Aa_i\lesssim H^4$ and
$Aa_1a_2\lesssim H^3$. Thus the three ratios in the maximum are
bounded below by an absolute positive constant. A gain in $L$
amounts to a quantitative improvement when at least one of these
elementary bounds is far from equality. We shall retain this gain
throughout the proof of Proposition~\ref{prop:tangent}.
\begin{proposition}[Dependence on the width]\label{prop:relative}
Under either hypothesis of Definition~\ref{def:tangent}, if every group
has width $D/H$, then for some absolute $c_*>0$ and every $\eps>0$,
\begin{equation}\label{relative}
 \lambda A^{1/p}\lesssim_\eps
 (1+d+E)^{C_\eps}D^\eps T^{-9/200} L^{-c_*}.
\end{equation}
The number of groups does not affect the constant. The regularity
required of the profiles may depend on $\eps$.
\end{proposition}
The independence of $c_*$ from $\eps$ is essential. We use
\eqref{relative} with a single, sufficiently small, fixed $\eps$
in the proof of \eqref{tangtarget}.

\section{An estimate along a frequency line}\label{sec:frame}

The first step towards Proposition~\ref{prop:relative} is a weighted
distribution estimate for a narrow frequency group. The
one-dimensional bound is used after projecting the group to its
frequency line. The two powers of the weight in the resulting
sixth power estimate will be important in the next section.

\subsection{One spatial dimension}
We first derive a scalar consequence of \cite[Theorem 5.1]{Planar}.
For $s\ge1$ consider
\[
 V(y,t)=\sum_\ell a_\ell e^{i(y\eta_\ell-t\eta_\ell^2)}
  \phi_\ell((y-b_\ell-2t\eta_\ell)/s,t/s^2).
\]
Here $\eta_\ell$ are bounded, $(b_\ell/s,s\eta_\ell)$ have bounded
unit multiplicity, and the profiles have fixed compact supports and
bounded derivatives of sufficiently high finite order. Put
\[
 S_V^2=\sum_\ell |a_\ell|^2
 \left(1+|y-b_\ell-2t\eta_\ell|/s+|t|/s^2\right)^{-P_1}.
\]
Take $P_1$ sufficiently large and fixed.

\smallskip
\noindent\emph{Bilinear frame estimate \cite[Theorem 5.1]{Planar}.}
Let $s^{-1/2}\le\delta\lesssim1$ and take two such sums with
frequencies in intervals of length $\delta$ at distance at least
$c\delta$ from one another. For $A_i,B_i>0$ with $A_i/B_i\ge C$,
count the unit lattice squares containing a point at which
$|V_i|\ge A_i$ and $S_{V_i}\le B_i$ hold simultaneously for
$i=1,2$. Their number is bounded by
\[
 C'\delta^{-C'}\prod_{i=1}^2(B_i/A_i)^2
 \sum_{i=1}^2\frac{s^3}{A_i^2}\sum_\ell |a_{i,\ell}|^2 .
\]
The constants and the number of derivatives required depend only
on the fixed frequency, support, multiplicity and profile bounds,
$c$ and $P_1$. We use this estimate after rescaling to fixed
separation, with $\delta=1$, $A_i=a$ and $B_i=b$. The bound then
becomes $Cs^3 b^4 a^{-6}\sum_{i,\ell}|a_{i,\ell}|^2$.

\begin{lemma}\label{lem:frame}
Suppose $\rho(B_r)\lesssim r$ for $1\le r\le s$ and
$\rho(B_1)\lesssim T^{-1}$. Then
\begin{equation}\label{frame}
 \lambda^6 \rho\{|V|\ge\lambda,\ S_V\le b\}
 \lesssim T^{-9/10}s^3b^4\sum_\ell |a_\ell|^2 .
\end{equation}
\end{lemma}
\begin{proof}
The sum of the squared suprema on unit lattice squares is at most
$Cs^3\sum|a_\ell|^2$. This follows by Sobolev on enlarged squares
and spatial almost orthogonality, as in Lemma~\ref{lem:elementary}.
It proves the assertion when $\lambda\lesssim b$. Otherwise, by
splitting the fixed frequency interval into boundedly many intervals
of length one, we may work on a single such interval. Apply
Lemma~\ref{lem:tree} in dimension one with thresholds
$c\lambda\theta^\alpha$, where $0<\alpha<1/60$ and
$c\sum_\theta\theta^\alpha$ is sufficiently small. Continue down to
the last dyadic scale $\theta_0\ge1/s$ for which the threshold is at
least $C b$. If no scale qualifies, the first argument applies with
an enlarged constant.

For a separated pair of intervals of length $\theta$, let $\eta_0$
be the centre of the first interval and put
\[
 (y',t')=(\theta(y-2t\eta_0),\theta^2t),\quad
 \eta_\ell'=(\eta_\ell-\eta_0)/\theta,\quad b_\ell'=\theta b_\ell .
\]
Up to a common phase we have the same sums at scale $s\theta\ge1$.
The intervals now have length one and fixed separation, and
\[
 (b_\ell'/(s\theta),s\theta\eta_\ell')
   =(b_\ell/s,s\eta_\ell-s\eta_0).
\]
Thus the multiplicity is unchanged. At the image of the point
selected by \eqref{tree} both fields exceed the threshold in
modulus and both square envelopes are at most $b$, since each
is obtained by restricting the original sum of squares.
The inverse image of a unit square has mass at most
\[
 C\min(\theta^{-2},T^{-1}\theta^{-3})
 \le C T^{-9/10}\theta^{-29/10}.
\]
The first bound uses a cover by $O(\theta^{-1})$ balls of radius
$\theta^{-1}$, within the range of growth. Apply the cited frame
estimate at fixed separation. Summing over pairs costs bounded
multiplicity at each scale. Relative to the right side of
\eqref{frame} the resulting series is
$\sum_\theta\theta^{1/10-6\alpha}<\infty$.

Indeed the rescaled count at threshold $c\lambda\theta^\alpha$
is bounded by a constant times
$(s\theta)^3 b^4(\lambda\theta^\alpha)^{-6}$
times the square energy of the pair. Multiplying by
$T^{-9/10}\theta^{-29/10}$ and then by $\lambda^6$ gives
the factor $\theta^{3-29/10-6\alpha}$. At each fixed scale the
sum of the pair energies is controlled by the total energy.

For the terminal term a single interval must have modulus $\gtrsim
\lambda$. If $\theta_0\sim1/s$, bounded multiplicity makes its size
$O(b)$ at such a point. Otherwise
$\theta_0\lesssim(b/\lambda)^{1/\alpha}$. The squared supremum
bound in the rescaled boxes is $C(s\theta_0)^3\sum |a_\ell|^2$.
Summing over the terminal intervals, using the unit-square mass
bound and multiplying by $\lambda^6$, gives
\[
 C T^{-9/10}s^3\theta_0^{1/10}\lambda^4\sum_\ell|a_\ell|^2 .
\]
Since $1/(10\alpha)>6$ and $\lambda\gtrsim b$, we have
$\theta_0^{1/10}\lambda^4\lesssim b^4$, as required.
\end{proof}

\subsection{Projection of a family of narrow frequency blocks}
Fix one group of width $D/H$ and put $s=H/D$. Use a grid of
frequency cubes $I$ of side $1/s$, with axes adapted to the line.
There are boundedly many cubes over each interval in the line.
For any cube of side $1/u$ write
\begin{equation}\label{metric}
 d_I(z,z')=u^{-1}|x-x'-v_{\xi_I}(t-t')|+u^{-2}|t-t'|
\end{equation}
where $\xi_I$ denotes its centre. A box at scale $u$ has bounded
diameter in this metric. Removing the phase at $\xi_I$ and
differentiating in $( (x-v_{\xi_I}t)/u,t/u^2 )$ gives the functions
$F_I^{(\alpha)}$ after restoring the phase. Each is a sum of the
form \eqref{packets} with uniformly bounded modified profiles, since
$u|\xi_\ell-\xi_I|\lesssim1$ and $u\le H$.

\begin{lemma}\label{lem:lift}
For each root cube $I$ suppose $P_I\ge H^{-3/2}W_I$ and
\begin{equation}\label{moderate}
 P_I(z')\le C(1+d_I(z,z'))^B P_I(z)
\end{equation}
for a fixed $B$. Let $\mathcal N_I$ consist of the boxes of a
fixed sufficiently large radius in $d_I$ centred on $X$.
Suppose for a sufficiently large fixed $n$ that
\begin{equation}\label{sixhyp}
 \sum_I\sum_{|\alpha|\le n}
 \int_{\mathcal N_I}\frac{|F_I^{(\alpha)}|^6}{P_I^2}\dd z
 \le \Lambda H^{-1}e(F),\qquad \Lambda\ge1.
\end{equation}
Then, with $P=\sum_I P_I$,
\begin{equation}\label{lift}
 \lambda^6\nu\{z\in X:\ |F(z)|\ge\lambda,\ P(z)\le b\}
 \lesssim (1+\log(2D))^6\Lambda T^{-9/10}H^{-1}b^2 e(F).
\end{equation}
The corresponding assertion holds for a maximum over groups
with $P$ summed over the groups and $e(F)$ replaced by the sum
of their energies.
\end{lemma}
\begin{proof}
Rotate and remove a bounded Galilean velocity so that the line is the
first coordinate axis. Group time into intervals of length $s^2$
and the last two coordinates into squares of side $s$. For each
such pair restrict attention to the corresponding block. In the first
coordinate use smooth translates at spacing $s$ moving with velocity
$2\eta_I$, where $\eta_I$ is the projection of $\xi_I$ onto the axis.
The resulting boxes $U$ have volume comparable to $s^5$.
They have bounded overlap for each $I$, also after a fixed enlargement.
Keep only boxes meeting $X$. In this proof $P_I(U)$ means its value
at the centre.

Demodulate $F_I$ at $(\eta_I,0,0)$ and write it in the coordinates
of $U$. Multiply by the corresponding member of the partition in
the first coordinate and by smooth cutoffs in the last two coordinates
and time equal to one on the block. Let $c_U$ be the $C^{m_0}$ norm
of this function, where $m_0$ suffices for Lemma~\ref{lem:frame}
and the Fourier expansion below. Discard the terms with $c_U=0$
and divide each remaining function by $c_U$ to obtain its
normalized profile.
Since the transverse component of $\xi_I$ is $O(1/s)$, changing
the modulation and moving coordinates only takes bounded linear
combinations of the normalized derivatives. With $n\ge m_0+3$,
Sobolev's inequality on the unit box gives, for $r=2,6$,
\[
 s^5c_U^r\lesssim\sum_{|\alpha|\le n}\int_{U^*}
                  |F_I^{(\alpha)}|^r\dd z ,
\]
where $U^*$ is a fixed enlargement of $U$. For each $I$ these
enlargements have bounded overlap and lie in $\mathcal N_I$.
Since $P_I\sim P_I(U)$ on $U^*$ by \eqref{moderate}, summing and
using \eqref{double} and \eqref{sixhyp} gives
\begin{equation}\label{cU}
 s^5\sum c_U^2\lesssim H^2 e(F),\qquad
 s^5\sum c_U^6/P_I(U)^2\lesssim\Lambda H^{-1}e(F).
\end{equation}
On $U^*$ we have $W_I\le H^{3/2}P_I\lesssim H^{3/2}P_I(U)$.
Applying \eqref{crude} to the derivatives defining $c_U$ gives
\[
 c_U^2\lesssim H^{-3}(1+H/s)^3 H^{3/2}P_I(U),
 \qquad H^{3/2}c_U^2/P_I(U)\lesssim D^3 .
\]
Split the latter ratios into dyadic classes of size $B'\ge1$,
including all smaller ratios in the first class. On each class
\[
 s^5\sum c_U^2\lesssim H^2 e(F)\min(1,\Lambda (B')^{-2}).
\]

Indeed, for $B'>1$ we have
$(B')^2H^{-3}c_U^2\lesssim c_U^6/P_I(U)^2$ and use the second
bound in \eqref{cU}. The first bound suffices when $B'=1$.

Expand the two transverse coordinates of each normalized profile in a
Fourier series on a fixed enlarged square. The carrier is independent
of these coordinates. For each mode $m\in\Z^2$, extract the common
factor $\br m^{-10}$ by taking enough derivatives. What remains is a
one-dimensional sum as in Lemma~\ref{lem:frame}, with coefficients
$c_U$. The frequency and spatial grids give the required multiplicity.
Time is measured from the centre of its interval. The projected
measure $s^{-2}\pi_\#(\nu|_{\rm block})$ satisfies the hypotheses
of that lemma. Indeed $O((s/r)^2)$ balls of radius $O(r)$ suffice
over a planar $r$-ball for $1\le r\le s$, and at radius one we use
the second part of \eqref{localmu}.

If $P(z)\le b$, the square envelope of the one-dimensional sum at
$\pi z$ is bounded in square by $CB'H^{-3/2}b$. For each $I$ this
follows by summing the translates in the first coordinate using
\eqref{moderate} with $P_1>B+10$, then summing over $I$. Whenever
the original sum is large, some mode is large after division by the
summable mode weights. On a single
class take the threshold $c\lambda\br m^4$ for the sums with
$\br m^{-10}$ removed. Lemma~\ref{lem:frame} permits summation over
$m$ since $\sum_m\br m^{-24}<\infty$. Restoring $s^2$ and adding the
disjoint spatial and temporal blocks gives for that class
\[
 T^{-9/10}s^5(B')^2H^{-3}b^2\sum c_U^2
 \lesssim T^{-9/10}H^{-1}b^2 e(F)\min((B')^2,\Lambda).
\]
Use the equivalent weak $L^6$ norm
$\sup_{0<\nu(Y)<\infty}\nu(Y)^{-5/6}\int_Y|\cdot|\dd\nu$
on $X\cap\{P\le b\}$. Each class costs the sixth root of the last
bound. There are
$O(1+\log(2D))$ classes. Raising to the sixth power proves
\eqref{lift}. For groups, take the union of their exceptional sets.
\end{proof}

\section{Weighted decoupling}\label{sec:dec}
We construct the weights in Lemma~\ref{lem:lift}. We shall use
the local plane condition that at each point of $X$ the incident
frequencies lie within $E/H$ of an affine plane. The plane may
vary with the point. No algebraic assumption is needed in this section.

The fourth power estimate uses the local plane, while the sixth
power estimate uses the local line formed by the largest children
of a frequency cube. The contribution of the other children is
recorded in the weight $P_I$. In this way we need only one family of
weights and one additional sum $S$ to keep track of the triples.

\subsection{The frequency tree}
Fix $\eps>0$. In each root subdivide cubes into $K^3$ equal children.
Use the same $s=H/D$ and $K$ for all groups, allowing different
orientations of their grids. At a node $I$ of side $1/u$, put
$h=H/u$, so $u=sK^j$ and $h=D/K^j$. Stop when
\begin{equation}\label{stop}
 h\le K^4(1+E)D^{4\eta},
\end{equation}
where $0<\eta\ll\eps$. Empty cubes are omitted. Let
\[
 \chi_I(z)=(1+\dist_{d_I}(z,X)/K^2)^{-B_0},
 \qquad
 \calA_I G(z)=\sup_{z'}\frac{|G(z')|}
             {(1+d_I(z,z')/K^2)^{B_1}} .
\]
Here $B_0$ is large in terms of $\eta$, and $B_1$ is sufficiently
large in terms of $B_0,P_0$ and the absolute exponent in
Lemma~\ref{lem:saving} below. For a child $J$,
\begin{equation}\label{metricchild}
 d_J(z,z')\le (C/K)d_I(z,z'),\qquad \chi_I\le\chi_J.
\end{equation}
At an internal node, normalize frequencies by $\xi\mapsto u(\xi-\xi_I)$.
Denote by $\mathcal T(I)$ the triples of distinct children which
cannot all be covered by a neighbourhood of radius $C_0/K$ of a
line in these coordinates. Here $C_0$ is a large fixed constant
depending only on the separation and frequency region.

For each root take the finite list of derivatives in \eqref{sixhyp}.
Pass these same fields down its tree by restricting the packet
indices, without further differentiation. Denote this list at $J$
by $\mathcal F_J$. For $\beta=(J_1,J_2,J_3)\in\mathcal T(I)$ set
\begin{equation}\label{beta}
 b_\beta=\min_{j\le3}\ \max_{G\in\mathcal F_{J_j}}\calA_I G,\qquad
 w_\beta=\min_{j\le3} W_{J_j}.
\end{equation}
Define positive functions from the leaves up by
\begin{equation}\label{defPI}
 P_I=
 \begin{cases}
 H^{-3/2}W_I &\text{at a leaf},\\[2pt]
 \displaystyle\sum_{J\text{ child of }I}P_J+
        \sum_{\beta\in\mathcal T(I)}\sqrt{w_\beta}\,b_\beta
                                      &\text{otherwise}.
 \end{cases}
\end{equation}
Let $P$ denote the sum over roots and set
\begin{equation}\label{Sdef}
 S=\sum_{I}\sum_{\beta\in\mathcal T(I)}u b_\beta^4/w_\beta .
\end{equation}
If the incident frequencies are within $E/H$ of a line at every
point, we will also use the simpler choice $P_I=H^{-3/2}W_I$, $S=0$.

\begin{lemma}\label{lem:dec}
With the choices above, \eqref{moderate} and \eqref{sixhyp} hold
with $\Lambda=C_\eps(1+E)^{C_\eps}D^\eps$. Moreover,
\begin{equation}\label{Sest}
 \int_X S\dd\nu\lesssim_\eps (1+E)^{C_\eps}D^\eps H^{-1}e(F).
\end{equation}
The same assertions hold for the simpler choice under the local
line condition.
\end{lemma}

The following observation isolates the constant paid at each step
of the tree. All cubes in the next lemma are in the coordinates of
one internal node $I$.

\begin{lemma}[Summation of the local inequalities]\label{lem:weightedsum}
Tile these coordinates by cubes $Q$ of side $K^2$ and centres $z_Q$.
Put $w_Q(z)=(1+d_I(z,z_Q)/K^2)^{-B_2}$. Suppose $V_I\ge\sum_J V_J$
for positive weights indexed by the children of $I$, with
\[
 V_J(z)\le C(1+d_I(z,z')/K^2)^B V_J(z')
\]
uniformly in $K$. Let $r=4$ or $6$ and $B_2>B_0+2B+5$.
For each $Q$ in any subcollection, choose a set $\mathcal J_Q$
of children for which the fields $\wt G_J$ satisfy \eqref{bd}
below with a common constant. Then
\begin{equation}\label{eq:localweights}
 \sum_Q \frac{\chi_I(z_Q)}{V_I(z_Q)^{r/2-1}}
 \int_Q\left|\sum_{J\in\mathcal J_Q}\wt G_J\right|^r
 \lesssim_{\delta,B,B_2} K^{r\delta}
 \sum_J\int \chi_J\frac{|\wt G_J|^r}{V_J^{r/2-1}} .
\end{equation}
The implied constant is independent of the choices of $\mathcal J_Q$,
the depth and $K$.
\end{lemma}

\begin{proof}
Set $a_J=\norm{\wt G_J}_{L^r(w_Q)}$ and $b=r/2-1$.
By H\"older's inequality,
\[
 \frac{(\sum_{J\in\mathcal J_Q}a_J^2)^{r/2}}{V_I(z_Q)^b}
 \le \sum_{J\in\mathcal J_Q}\frac{a_J^r}{V_J(z_Q)^b}.
\]
After applying \eqref{bd}, enlarge the sum for each fixed child
to all cubes. By \eqref{metricchild} and the ratio hypothesis,
\[
 \sum_Q \frac{\chi_I(z_Q)w_Q(z)}{V_J(z_Q)^b}
 \le C\frac{\chi_J(z)}{V_J(z)^b}
 \sum_Q (1+d_I(z,z_Q)/K^2)^{-B_2+B_0+bB}.
\]
The last sum is uniformly bounded on the rescaled four-dimensional
lattice. Integration gives \eqref{eq:localweights}.
\end{proof}

\begin{proof}[Proof of Lemma~\ref{lem:dec}]
We verify the weight bounds first and then choose $\mathcal J_Q$
separately for the two exponents.

\smallskip
\noindent\emph{Variation of the weights.}
If $I$ is internal and $\xi_\ell\in I$, the change in the spatial
argument of $w_\ell$ between two points is at most $C d_I(z,z')/h$.
The change of its time argument is at most $d_I(z,z')/h^2$.
Thus for any descendant $J$ the ratios of $W_J$ at two points
are at most $C(1+d_I(z,z')/K^2)^{P_0}$. The same estimate with
exponent $B_1$ holds for $\calA_J G$ by the triangle inequality and
\eqref{metricchild}. Minimum, maximum and addition preserve a common
ratio bound. Expanding \eqref{defPI} as a sum over descendants gives
\begin{equation}\label{compar}
 P_J(z')\le C(1+d_I(z,z')/K^2)^{B_1+P_0}P_J(z)
\end{equation}
also for $J=I$. The constant is independent of $K$ and the depth.
For a root that is a leaf, \eqref{moderate} follows directly from
\eqref{weight} with $d_I$ in place of $d_I/K^2$.

In particular, the ratio estimate is applied to each leaf weight
and each term $\sqrt{w_\beta}b_\beta$ directly in the coordinates
of $I$. No comparability constants are multiplied along a branch.

\smallskip
\noindent\emph{Localization of the Fourier support.}
Tile the coordinates of $I$ by cubes $Q$ of side $K^2$. Those with
$d_I(Q,X)>K^2D^\eta$ cost at most
$C D^{9-\eta B_0}H^{-1}e_I$ in either of the normalized integrals
$\int\chi_I |G|^4/W_I$ and $\int\chi_I |G|^6/P_I^2$.
This follows from \eqref{crude}, \eqref{single} and the lower bound
$P_I\ge H^{-3/2}W_I$. Take $\eta B_0>40$. On a remaining cube
call a child active if some original packet of that child has
support meeting $Q$. Choose one point of $X$ within
$2K^2(1+D^\eta)$ of $Q$ in the metric $d_I$. At this point every
packet meeting $Q$ is incident. Indeed, after subtraction of the
central velocity the extra displacement is at most $C|t-t'|/u$,
so the change in displacement in units of $H$ is bounded by
$C K^2(1+D^\eta)/h$. This is small by \eqref{stop} at an internal
node. The normalized plane has thickness $E/h$, hence every active
child lies within $C/K$ of that plane. The same argument applies
to the local line condition.

Truncate the Fourier transform of each profile in its own variables
to radius $2D^\eta$ with a smooth cutoff equal to one on the ball
of radius $D^\eta$. For any prescribed $A_0$ the discarded part is
bounded by $C D^{-A_0}(1+|y|+|s'|)^{-2P_0}$ at profile coordinates
$(y,s')$, by taking enough derivatives of the original profile.
For a sum over $J\subset I$, Cauchy--Schwarz with weights $w_\ell$
bounds the error by
\[
 C D^{-A_0}H^{-3/2}(1+h)^{3/2}\sqrt{W_J}.
\]
To see this uniformly in time, group $H\xi_\ell$ in unit cubes.
For each such cube the sum over $b_\ell/H$ costs at most
$C(1+|t|/H^2)^3$ before using the time decay. This also proves the
bound away from the compact time support. The normalized fourth and
sixth powers of the errors are integrable by \eqref{single}.

For example the sixth power divided by $P_I^2$ is bounded by
$C D^{-6A_0}H^{-6}(1+h)^9W_I$, since
$P_I\ge H^{-3/2}W_I$. Its integral is at most
$C D^{-6A_0}(1+h)^9H^{-1}e_I$. The fourth power divided by
$W_I$ gives the corresponding power $D^{-4A_0}(1+h)^6$.
Since $h\le D$, choosing $A_0$ large gives the required
$D^{-20}$ errors. The total error at a generation is controlled
by its total energy, without a factor counting the nodes.
After the change of coordinates at $I$ the retained frequencies are
within $O(D^\eta/h)$ of their centres and the modulation is
$O((D^{2\eta}+D^\eta)/h^2)$. These quantities are at most $C/K$ and
$C/K^2$, respectively.

\smallskip
\noindent\emph{The local inequalities.}
For children within $C/K$ of an affine $m$-plane, $m=1,2$, put
$r=2(m+2)/m$. On $Q$ one has
\begin{equation}\label{bd}
 \left\|\sum_J G_J\right\|_{L^r(Q)}
 \lesssim_{\delta,B_2}K^\delta
 \left(\sum_J\norm{G_J}_{L^r(w_Q)}^2\right)^{1/2}
\end{equation}
for the truncated fields, where
$w_Q=(1+d_I(\cdot,z_Q)/K^2)^{-B_2}$ and $z_Q$ is the centre.
We give the details of the reduction to \cite[Theorem 1.1]{BD},
since the constant in \eqref{bd} occurs at every generation.
In the coordinates of $I$, remove the affine offset by a bounded
Galilean transformation and rotate the plane to $\R^m\times\{0\}$.
Write $(\zeta,\rho)$ for the spatial frequency in these coordinates.
On the truncated supports,
\[
 |\rho|\lesssim K^{-1},\qquad
 \bigl|\tau+|\zeta|^2\bigr|
 \le \bigl|\tau+|\zeta|^2+|\rho|^2\bigr|+|\rho|^2
                  \lesssim K^{-2}.
\]
The projections onto the $\zeta$-space have diameter $O(K^{-1})$.
Those meeting a given cube of side $K^{-1}$ come from children
whose centres lie in a ball of radius $O(K^{-1})$, by the bound
in the normal directions. There are $O(1)$ such children, uniformly
in the plane and the orientation of the grid.

Choose a Schwartz function $\phi_Q$ bounded below in modulus on $Q$,
with Fourier support in a ball of radius $cK^{-2}$ and
$|\phi_Q|^r\lesssim_{B_2} w_Q$, by translation and dilation of
a fixed function. The preceding support bounds hold also for
$\phi_QG_J$. Using finitely many translates of a grid of side
$C/K$, with $C$ fixed and sufficiently large, assign each projected
support to a cube containing it in its middle half. For each grid
split the children into $O(1)$ classes so that no two in a class
are assigned to the same cube. On fixing the transverse spatial
variables we can therefore apply decoupling in $m+1$ variables
to each class, as in \cite[Lemma 9.3]{Guth}. Taking the $L^r$ norm
in the remaining variables and using Minkowski's inequality gives
\[
 \left\|\sum_J\phi_QG_J\right\|_r
 \lesssim_\delta K^\delta
 \left(\sum_J\norm{\phi_QG_J}_r^2\right)^{1/2}.
\]
This proves \eqref{bd}. We take $B_2>10(B_0+B_1+P_0+10)$.

For $r=4$ take $\mathcal J_Q$ to be all active children.
For $r=6$ under the local line hypothesis use the same set.
In the plane case put $b=\max_{\beta\in\mathcal T(I)}b_\beta(z_Q)$,
with the empty maximum equal to zero. Take the active children with
$\max_{G\in\mathcal F_J}\calA_I G(z_Q)>b$. They contain no triple
from $\mathcal T(I)$ and lie within $C/K$ of a line. To see this,
use two centres at maximal distance. The altitude from any third
centre to their line is the minimum width of the triangle, hence is
at most $2C_0/K$ up to the diameters of the children. With fewer
than two centres the assertion is immediate.

The remaining active fields have sum at most $CK^3 b$ on $Q$.
If $b>0$, choose a maximizing triple. Since
$P_I(z_Q)\ge\sqrt{w_\beta(z_Q)}b$, their sixth power divided by
$P_I^2$ is at most $CK^{18}b_\beta^4/w_\beta$ on $Q$ by local
comparability. This accounts for the additional term below.

Make these choices before Fourier truncation. On $Q$ inactive
original fields vanish. Replace only the selected fields by their
truncations $\wt G_J$ and apply Lemma~\ref{lem:weightedsum} with
$V_J=W_J$ for $r=4$ and $V_J=P_J$ for $r=6$, using the corresponding
parent weight. By \eqref{compar} the parent weight and $\chi_I$
are comparable to their central values on $Q$. The truncated
fields can extend outside the original supports, but the lemma
uses their full weighted norms on the right. Restore the original
fields there as well. On the left the tail bound above applies to
any selected union of children, with $W_I$ as envelope. On the
right sum the error bounds using $\sum_J e_J=e_I$. Taking $A_0$
large absorbs all fixed polynomial costs in $K$ into the additive
error. Together with the distant cubes this gives
\begin{align}
 \int\chi_I\frac{|G_I|^4}{W_I}
 &\le C_\delta K^{4\delta}
   \sum_J\int\chi_J\frac{|G_J|^4}{W_J}+\mathcal R_I,\label{fourrec}\\
 \int\chi_I\frac{|G_I|^6}{P_I^2}
 &\le C_\delta K^{6\delta}
   \sum_J\int\chi_J\frac{|G_J|^6}{P_J^2}
   +C K^{18}\sum_{\beta\in\mathcal T(I)}
       \int\chi_I\frac{b_\beta^4}{w_\beta}
   +\mathcal R_I .\label{sixrec}
\end{align}
Here integrals without a specified measure are over space-time,
$\mathcal R_I\lesssim_K D^{-20}H^{-1}e_I$, and the middle term
of \eqref{sixrec} is absent for the simpler weights. Each recurrence
is for a single field passed down the tree. The same list of
normalized derivatives suffices at every generation.

\smallskip
\noindent\emph{Summation.}
By \eqref{crude}, at a leaf the two left sides are bounded by
$C(1+h)^9H^{-1}e_I$. Iterate \eqref{fourrec} first.
For each $z$ choose $J_0\in\beta$ with $W_{J_0}(z)=w_\beta(z)$.
By \eqref{beta}, at that point
\[
 \frac{b_\beta^4}{w_\beta}
 \le \frac{\max_{G\in\mathcal F_{J_0}}(\calA_I G)^4}{W_{J_0}}
 \le \sum_{J\in\beta}\sum_{G\in\mathcal F_J}
          \frac{(\calA_I G)^4}{W_J}.
\]
Apply local Sobolev after removal of the central phase on boxes of
$d_I$-diameter one. Summing over translates of these boxes bounds
the $\chi_I$-integral of the left side by $C_K$ times the sum of
the corresponding $\chi_J$-integrals of $|G_J'|^4/W_J$, where
$G_J'$ ranges over a fixed number of normalized derivatives.
Indeed the translate at distance $l$ costs at most
$C_K(1+l)^{-4B_1+B_0+P_0+4}$, a summable sequence. The new fields
have bounded profiles and \eqref{fourrec} applies starting at $J$.
Consequently, at each generation,
\begin{equation}\label{fourend}
 \sum_{I,\beta}\int\chi_I\, b_\beta^4/w_\beta
 \lesssim_{\eps}(1+E)^{C_\eps}D^{\eps/3}H^{-1}e(F).
\end{equation}
We specify the order of the choices. The exponent $\gamma$ in
Section~\ref{sec:trans} depends only on the fixed frequency region.
Choose $40\eta<\eps/10$, then $B_0,B_1,B_2$ as above, with
$B_1>P_0+10/\gamma$. Taking $P_1>B_1+P_0+10$ in the frame
estimate fixes the number of root derivatives in Lemma~\ref{lem:lift}.
Allow in addition the orders needed for the local Sobolev estimate,
the Fourier truncation and the Fourier series in
Section~\ref{sec:trans}. In passing from \eqref{sixrec} to
\eqref{fourrec} we take the extra Sobolev derivatives just once.
Thereafter we restrict the resulting fields to descendants.

Finally choose $20\delta<\eps/10$ and take $K$ so large that the
homogeneous constants $C_\delta$ in both recurrences are at most
$K^\delta$. This is possible by \eqref{bd} and
Lemma~\ref{lem:weightedsum}. The leaf bound is at most
$CK^{36}(1+E)^9D^{36\eta}H^{-1}e_I$. Along any branch the
homogeneous coefficients in either recurrence have product at most
$C_KD^{7\delta}$. These bounds give \eqref{fourend} by the fourth
power recurrence, including the fixed number of extra derivatives
for Sobolev. In the sixth power recurrence, each term from
\eqref{fourend} is multiplied by $K^{18}$ once and by the
homogeneous coefficients of its ancestors. Summing over at most
$1+\log_K D$ generations and then over the root derivatives gives
\eqref{sixhyp} with the stated $D^\eps$ loss.

A box of $d_I$-diameter one has volume comparable to $u^5$ and
$\nu$-mass $O(u^4)$ by covering it by $O(u)$ balls of radius $Cu$.
For a box meeting $X$, $\chi_I$ is bounded below, and $b_\beta,w_\beta$
are comparable throughout that box. Hence \eqref{fourend} also bounds
$\sum_{I,\beta}\int_X u b_\beta^4/w_\beta\dd\nu$ at that generation.
This proves \eqref{Sest}.
\end{proof}

In what follows $\coef_\eps$ denotes a quantity bounded by
$C_\eps(1+d+E)^{C_\eps}D^\eps$. When finitely many such estimates are
combined we start with a correspondingly smaller $\eps$.
Lemmas~\ref{lem:lift} and~\ref{lem:dec} give, for the groups in
\eqref{groups} of total energy at most one,
\begin{equation}\label{levelP}
 \lambda^6\nu\{z\in X:V_i\ge\lambda,\ P_i\le b\}
 \lesssim \coef_\eps T^{-9/10}H^{-1}b^2,\qquad
 \int_X S_i\dd\nu\lesssim\coef_\eps H^{-1}.
\end{equation}
Here $P_i,S_i$ are summed over the groups. For the simpler weights
we have in particular
\begin{equation}\label{levelline}
 \lambda^6\nu\{z\in X:V_i\ge\lambda,\ W_i\le b\}
 \lesssim \coef_\eps T^{-9/10}H^{-4}b^2 .
\end{equation}

\section{Three noncollinear frequency blocks}\label{sec:trans}
\noindent\emph{Planar counting estimate \cite[Proposition 3.1]{Planar}.}
For a fixed bounded frequency region there is $c>0$ such that, for
large $R$, the following is impossible. In a ball of radius $R^2$
there are at least $R^{4-c}$ unit lattice cubes, at most $R^c r^2$
meeting each $r$-ball for $r\ge1$, and three planar extensions with
$\norm{g_j}_2\le1$ such that
\[
 \sup_Q|\opE_2g_j|\ge R^{-4/3-c}\quad(j=1,2,3)
\]
on every selected cube, with
$|\det(n_{\zeta_1},n_{\zeta_2},n_{\zeta_3})|\ge R^{-c}$ for every
choice $\zeta_j\in\supp g_j$. Here $n_\zeta=(2\zeta,1)/|(2\zeta,1)|$.
The suprema may be attained at different points of the same cube.
We decrease $c$ so that $c<1/10$ and fix $\gamma=c/2000$.
In particular $\gamma$ does not depend on $K$ or $\eps$.

We will apply this statement only where the three packet envelopes
are comparable up to $h^\gamma$. The complementary case can be
estimated directly using the imbalance of the envelopes.
This distinction is needed in Section~\ref{sec:kak}.

\begin{lemma}\label{lem:round}
If $\rho(B_r)\le C r^2$ for $r\ge1$ and $Y\subset\R^3$ is bounded,
one can select at least $c_C\rho(Y)-1$ distinct unit lattice cubes
meeting $Y$ such that $O_C(r^2)$ selected cubes meet any $r$-ball,
$r\ge1$.
\end{lemma}
\begin{proof}
Order the unit cubes of a large dyadic subdivision containing $Y$
by visiting all descendants of one child before proceeding to the
next child. The outer cube may be an integer translate of a dyadic
cube. Give the $j$th unit cube mass $a_j=c_C\rho(Y\cap Q_j)\le1$
using half-open cubes. Select it if the integer part of the cumulative
sum increases. On every dyadic subcube the count differs from the
sum by at most one, since its descendants are consecutive. A ball is
covered by a bounded number of cubes of side comparable to its radius,
with the outer cube alone sufficient at larger scales.
\end{proof}

For each internal $I$ tile space-time by boxes $Z$ of dimensions
$H\times H\times H\times uH$ in the coordinates
$(x-v_{\xi_I}t,t)$. For $\beta\in\mathcal T(I)$ define
\[
 Y_\beta=\{b_\beta\ge H^{-3/2}h^{1/3-\gamma}\sqrt{w_\beta}\}.
\]

\begin{lemma}\label{lem:saving}
Under the local plane condition of Section~\ref{sec:dec},
\begin{equation}\label{saving}
 \nu\bigl(X\cap Z\cap Y_\beta\cap
   \{\max_{J\in\beta} W_J\le h^\gamma w_\beta\}\bigr)
 \lesssim_K(1+E)^C uH^3h^{-c_0}
\end{equation}
for an absolute $c_0>0$. The constant may also depend on the fixed
profile bounds.
\end{lemma}
\begin{proof}
Fix $N_1>10+2/\gamma$ and reserve the profile derivatives required
for the Fourier coefficients in \eqref{Gm}. With this order fixed,
choose $C'_K,C'$ so that when $h>C'_K(1+E)^{C'}$ the constants
$C_{K,N_1}(1+E)^{C_{N_1}}$ below are bounded by $h^\gamma$.
For smaller $h$, the bound $\nu(Z)\lesssim uH^3$ implies
\eqref{saving} after enlargement of its polynomial factor.
In the remaining case write $Y$ for the set on the left, assume
it is nonempty and fix $z_0\in Y$. Put $w=w_\beta(z_0)$.
Every $W_J$ for $J\in\beta$ is comparable to its
value at $z_0$ throughout $Z$. The same assertion holds on a fixed
enlargement. By \eqref{crude}, a witness in $\calA_I$ at distance
$l=d_I(z,z')$ contributes at most
\[
 C H^{-3/2}h^{3/2+\gamma/2}\sqrt w\,
 (1+l/h)^{P_0/2}(1+l/K^2)^{-B_1}.
\]
Taking $B_1>P_0+10/\gamma$ shows that each witness can be chosen
with $l\le h^\gamma$, allowing a factor two in the threshold.

Every packet involved at any such witness passes within $C H$ of
$z_0$ at the time of $z_0$. To see this, transport the witness
to that time at the central velocity and use the relative velocity
bound. If necessary, subdivide the box and its witness region into
a bounded number of smaller boxes before choosing $z_0$ in each
nonempty part. The incidence constant is taken to dominate the
resulting fixed enlargement. Indeed, the relative velocities in $I$ are
$O(1/u)$ and the time span is $O(uH)$. Retain just the indices
meeting this enlarged box. For each child their total energy is at
most $Ch^\gamma w$ by \eqref{weight}.

\smallskip
\noindent\emph{Coordinates and measure.}
Apply \eqref{scaling} with $\theta=1/u$ and centre $\xi_I$.
Translate the image of $z_0$ to the origin. A rotation and a
bounded Galilean transformation put the common frequency plane
parallel to the first two coordinates and at height zero.
All these changes have bounded distortion after the parabolic
scaling. The frequencies now have the form
$\eta_\ell=(\zeta_\ell,\rho_\ell)$ with $|\rho_\ell|\lesssim E/h$.
Write $(y',y_3,s')$ for the new coordinates. The box and witnesses
lie in a ball of radius $Ch$. The measure $\nu'$ given by $u^{-4}$
times the pushforward satisfies $\nu'(B_r)\lesssim r^3$ up to $h$.
For the projection $\pi(y',y_3,s')=(y',s')$ put
$\rho=h^{-1}\pi_\#(\nu'|_{\Phi(Y)})$, where $\Phi$ includes the
bounded transformations. For $1\le r\le h$ the part of $\Phi(Y)$
over an $r$-ball is covered by $O(h/r)$ balls of radius $Cr$.
Hence $\rho(B_r)\lesssim h^{-1}(h/r)r^3=r^2$. For $r>h$ use
$\rho(\R^3)\lesssim h^2$, since $\Phi(Y)$ lies in a ball of radius
$Ch$. Thus
\begin{equation}\label{projgrowth}
 \rho(B_r)\lesssim r^2\quad(r\ge1),\qquad
 \rho(\R^3)=h^{-1}u^{-4}\nu(Y).
\end{equation}

\smallskip
\noindent\emph{Exact planar waves.}
Multiply the fields by $H^{3/2}h^{-1}w^{-1/2}$ and ignore a common
unimodular phase. Each of the finitely many fields has the form
\begin{equation}\label{projected}
 V=h^{-1}\sum_\ell a_\ell
   e^{i(y'\cdot\zeta_\ell-s'|\zeta_\ell|^2)}
   A_\ell(y',y_3,s'),\qquad \sum|a_\ell|^2\lesssim h^\gamma .
\end{equation}
Each of the three children has a witness of size
$\gtrsim h^{-2/3-\gamma}$ in one of these fields. The amplitudes
$A_\ell$ include the factor $e^{i(y_3\rho_\ell-s'\rho_\ell^2)}$.
On the ball of radius $Ch$ their derivatives of order $j$ are
bounded by $C_j(1+E)^{2j}h^{-j}$. Translation of the time origin
changes the spatial packet centres by a shear of bounded norm in
the normalized phase coordinates. The retained centres at the new
time zero lie in a ball of radius $O(h)$. Hence every disc of
radius $1/h$ in the $\zeta$-plane contains at most $C(1+E)$
projected frequencies, counting repetitions. This follows by
covering the interval $|\rho_\ell|\lesssim E/h$ by $O(1+E)$
intervals of length $1/h$ and using the original multiplicity.

Take a smooth nonnegative function $\varphi$ of integral one
supported on the unit disc, and a small fixed $\delta_0>0$. Put
\[
 g_\ell(\zeta)=h\delta_0^{-2}
       \varphi\big(h(\zeta-\zeta_\ell)/\delta_0\big).
\]
Then $\norm{g_\ell}_2\lesssim_{\delta_0}1$ and
\[
 \opE_2g_\ell=h^{-1}e^{i(y'\cdot\zeta_\ell-s'|\zeta_\ell|^2)}
  B_\ell(y',s'),\qquad
 B_\ell=\int\varphi(\omega)
 e^{i\delta_0(y'-2s'\zeta_\ell)\cdot\omega/h
       -is'\delta_0^2|\omega|^2/h^2}\dd\omega .
\]
Choosing $\delta_0$ small ensures $|B_\ell|\ge1/2$ on a slightly
larger ball.

Indeed there $|y'-2s'\zeta_\ell|\lesssim h$ and $|s'|\lesssim h$.
Thus $|B_\ell-1|\lesssim\delta_0+\delta_0^2/h$. The derivatives
of the reciprocal in the normalized coordinates of that ball are
bounded to any required fixed order. The identity that follows
therefore preserves both the carrier phase and the support of the
data. Expand the quotient $A_\ell/B_\ell$, with a cutoff
equal to one on the required ball, in a Fourier series in
$Y'=(y',y_3,s')/h$ on a fixed torus. We obtain on this ball the
identity
\begin{equation}\label{exact}
 V=\sum_{m\in\Z^4}e^{i c' m\cdot Y'}\opE_2 G_m(y',s'),
 \qquad G_m=\sum_\ell a_\ell b_{\ell,m}g_\ell .
\end{equation}
For any prescribed finite $N_1$ the coefficient bound is
$|b_{\ell,m}|\lesssim_{N_1}(1+E)^{C_{N_1}}\br m^{-N_1}$.
The multiplicity estimate therefore gives
\begin{equation}\label{Gm}
 \norm{G_m}_2\lesssim_{N_1}
 (1+E)^{C_{N_1}}h^{\gamma/2}\br m^{-N_1}.
\end{equation}
All $G_m$ have support in the union of the discs
$B(\zeta_\ell,\delta_0/h)$ for that child. The factors outside the
extensions in \eqref{exact} do not change these supports.
The noncollinearity of the original triples is stable under
perturbations of size $O((1+E)/h)$ in the new coordinates.
Consequently the determinant of the three planar unit directions is
bounded below by a positive constant depending on $K$, uniformly
in the modes.
More explicitly, for the three projected points one has
\[
 |\det(n_{\zeta_1},n_{\zeta_2},n_{\zeta_3})|
 =\frac{4|\det(\zeta_2-\zeta_1,\zeta_3-\zeta_1)|}
 {\prod_{j=1}^3(1+4|\zeta_j|^2)^{1/2}}.
\]
If the longest side or the altitude relative to it were too small,
the three children, allowing for their diameters and the projection
error $O((1+E)/h)$, would lie in the forbidden strip of width $C_0/K$.
Both quantities are therefore bounded below in terms of $K$.

\smallskip
\noindent\emph{Counting.}
By \eqref{Gm} and Cauchy--Schwarz on the fixed frequency region,
the sum of the modes with $|m|>h^\gamma$ is bounded in modulus by
$C h^{3\gamma/2+(4-N_1)\gamma}=o(h^{-2/3-\gamma})$.
Since $\sum_m\norm{G_m}_2\lesssim h^{3\gamma/2}$, some mode
of norm one after normalization has a witness of size at least
$c' h^{-2/3-3\gamma}$. Select a triple of modes and the three
derivative labels. Each projected witness is at distance $O(h^\gamma)$
from the original projected point. Partition also by the differences
of the lattice cube indices of these points and their witnesses.
Translation by the chosen integer vectors multiplies the Fourier
data by phases, preserving norms and supports. Thus in each class
all three suprema hold on the same unit cube.

For a measurable selection, take the first admissible mode and
derivative label and then the first witness in a
countable dense set allowing a fixed factor in its threshold.
The finite labels and integer displacements then give a measurable
partition. The three suprema may occur at different points of the
same cube, as allowed by the stated planar result.

There are $O(h^{12\gamma+9\gamma})$ classes. If
$\rho(\R^3)>h^{2-c/8}$, one class has mass
$\gtrsim h^{2-c/8-21\gamma}$. Apply Lemma~\ref{lem:round} to its
projected measure, which is dominated by $\rho$. For $R=(C'h)^{1/2}$
with $C'$ fixed and sufficiently large, the number and growth of
the selected cubes, the three suprema and the determinants satisfy
the forbidden conditions of \cite[Proposition 3.1]{Planar}.

In detail, $c/8+21\gamma<c/2$ gives the count
$\gtrsim h^{2-c/8-21\gamma}>R^{4-c}$, and $3\gamma<c/2$
gives the required threshold $R^{-4/3-c}$. For fixed $K$ the
determinant lower bound exceeds $R^{-c}$ once $h$ is large.
The local count is $O(r^2)$ by \eqref{projgrowth}. This proves
the contradiction. Returning to the original measure, we obtain
\[
 \nu(Y)=hu^4\rho(\R^3)\lesssim u^4h^{3-c/8}
       =uH^3h^{-c/8},
\]
as required in \eqref{saving}.
\end{proof}

\section{Summation over pairs of scales}\label{sec:kak}

The previous section gives a gain in the thickness parameter $h$ for
one noncollinear triple. We now combine such gains across the two
families. The moving coordinates of a parent cube keep its
children transverse to the opposite family even when
the frequency cube is small.
At a common internal scale $u$ let the sums below run over all
parents and triples in all groups of one family. Define
\[
 M_u=\sum_{I,\beta}u^{-1/3}w_\beta,\qquad
 M_u^*=h^{-\gamma} M_u+
        \sum_{I,\beta}u^{-1/3}w_\beta\ind_{Y_\beta}.
\]
Include one additional scale $u=H$ by putting
$M_H^*=M_H=H^{-1/3}W$, regardless of where subdivision stopped.
Write $M^*=\sum_u M_u^*$ and $\wt M=\sum_u h^\kappa M_u^*$.
By \eqref{defPI} and H\"older,
\begin{equation}\label{PM}
 P\le H^{-7/6}M^*+(M^*)^{3/4}S^{1/4}.
\end{equation}
Indeed off $Y_\beta$ the contribution is at most
$H^{-7/6}h^{-\gamma}u^{-1/3}w_\beta$, whereas on $Y_\beta$ it equals
\[
 (u^{-1/3}w_\beta)^{3/4}(u b_\beta^4/w_\beta)^{1/4}.
\]

\begin{lemma}\label{lem:M}
Let $\nu$ satisfy \eqref{localmu}. Suppose that the two families
are separated, each has energy at most one and each satisfies
the local plane condition of Section~\ref{sec:dec} on $X$.
Then there exists an absolute $\kappa>0$ such that
\begin{equation}\label{Mint}
 \int_X(\wt M_1\wt M_2)^{3/4}\dd\nu
 \lesssim_K(1+E)^C H^3 .
\end{equation}
\end{lemma}
\begin{proof}
We use the weighted form of the endpoint multilinear Kakeya inequality
of Guth \cite{Kakeya}, stated in \cite[Proposition 2.2]{Higher}.
We describe the discrete version needed here. Let $U_j$ be sums of
weighted tubes of radius $H$ about infinite lines in $\R^4$, with
nonnegative weights of total mass $e_j$. Suppose there is an orthogonal
projection $\pi$ onto a three-dimensional subspace such that
$|\det(\pi v_1,\pi v_2,\pi v_3)|\ge\sigma>0$ whenever $v_j$ is a unit
direction vector of a tube in the $j$th family. On a lattice of mesh $H$
one has
\begin{equation}\label{kak}
 \sum_Q\prod_{j=1}^3(\sup_Q U_j)^{1/2}
 \lesssim_\sigma (e_1e_2e_3)^{1/2}.
\end{equation}
To verify this, use coordinates adapted to the projection, changing
the lattice at a bounded cost. For each projected cube sum first
along its fibre, using
$\sum_l\sqrt{a_lb_lc_l}\le(\sum a_l\sum b_l\sum c_l)^{1/2}$.
Indeed, $|\pi v_j|\ge\sigma$. The part of an axis projecting into
a fixed enlargement of a projected cube has length $O_\sigma(H)$,
so the tube meets only $O_\sigma(1)$ lattice cubes over it.
The sum along the fibre for each family is thus bounded by the
corresponding sum of projected tube weights with radii enlarged
by a fixed factor. The three-dimensional inequality gives \eqref{kak}.

For the weights $(1+\dist(z,\ell)/H)^{-P_0/2}$ expand in dyadic
dilates of the tubes. If the largest radius is $2^jH$, enlarge
all three radii to $2^jH$ and use the preceding bound at mesh
$2^jH$. Returning to mesh $H$ costs $O(2^{4j})$, summable against
the factor $2^{-jP_0/4}$ from the largest dilate. Finally, if the
three-volume of every triple is bounded below, subdivide the
direction sets into sufficiently small caps and project onto the
span of one triple in each nonempty combination of caps. By
continuity a fixed fraction of the lower bound persists throughout
that combination.

Let $u,v$ be the scales of the first and second families, and put
$h=H/u$, $k=H/v$. We claim, with $c_1=\min(c_0,\gamma)/2$, that
\begin{equation}\label{oneside}
 \int_X M_{1,u}^*\sqrt{M_{2,v}}\dd\nu
 \lesssim_K (1+E)^C H^3 (u/v)^{1/6}h^{-c_1}.
\end{equation}
We have $M_{2,v}\lesssim_K v^{-1/3}W_2$. Fix a parent $I$ of the
first family. In coordinates
\[
 (x,t)\longmapsto (x-v_{\xi_I}t,t/u)
\]
the boxes $Z$ of Section~\ref{sec:trans} become cubes of side $H$.
Let $W_2^\#(Z)$ be the sum of the weights $|c_\ell|^2$ of the
second family multiplied by
$(1+\dist(z_Z,\ell^\#)/H)^{-P_0/2}$, where $z_Z$ is the transformed
centre and $\ell^\#$ the transformed axis. Then
\begin{equation}\label{opp}
 \int_Z W_2\dd\nu\lesssim H^3 W_2^\#(Z).
\end{equation}
In fact for $u$ larger than a fixed constant the second velocities
are separated from $v_{\xi_I}$. A tube of radius $2^lH$ from that
family meets $Z$ for a time $O(2^lH)$, and the part in $Z$ is
covered by $O(2^{4l})$ balls of radius $H$. Such contact requires
distance $O(2^lH)$ in the transformed coordinates. Sum the tails.
For bounded $u$ the whole box has mass $O(H^3)$ and the same
argument applies.

On the balanced part of $Y_\beta$, Cauchy--Schwarz, \eqref{saving}
and \eqref{opp} give
\[
 \int_{X\cap Z\cap Y_\beta\cap\{\max W_J\le h^\gamma w_\beta\}}
       \sqrt{W_2}\dd\nu
 \lesssim_K (1+E)^C u^{1/2}H^3 h^{-c_0/2}
                       \sqrt{W_2^\#(Z)} .
\]
Without the saving we have the same bound over $X\cap Z$.
The envelope $w_\beta$ is comparable on $Z$. On the unbalanced
part, for a child $J$ where the maximum is attained and any other
child $J'$ in the triple,
\[
 w_\beta\le h^{-\gamma/2}\sqrt{W_JW_{J'}}.
\]
For $h^{-\gamma}M_{1,u}$ the saving is already present.

We verify the transversality needed in \eqref{kak}. In the new
coordinates write
\[
 a=u(v_\xi-v_{\xi_I}),\qquad b=u(v_{\xi'}-v_{\xi_I}),\qquad
 d(a)=(a,1),\qquad \widehat d(a)=d(a)/|d(a)|,
\]
where $\xi$ belongs to the parent $I$ and $\xi'$ to the opposite
family. We have $|a|\lesssim1$ and $|b-a|\gtrsim u$, while
$|d(b)|\lesssim u$. For a second velocity $a'$ from $I$, the
minors involving the last coordinate give
\[
 |\widehat d(a)\wedge\widehat d(a')\wedge\widehat d(b)|
 \ge \frac{|(a'-a)\wedge(b-a)|}{|d(a)|\,|d(a')|\,|d(b)|}
 \gtrsim \dist(a',a+\R(b-a)).
\]

Partition the opposite unit directions into caps of diameter at
most $1/K$. Fix an occupied cap and a prescribed $J\in\beta$.
Choose one direction $\widehat d(b)$ in the cap and one velocity
$a$ from $J$. At least one of the other two children, say $J'$,
has a velocity $a'$ at distance at least $C_1'/K$ from
$a+\R(b-a)$. Otherwise, since the velocity diameters are $O(1/K)$
and $a=2u(\xi-\xi_I)$, the three children in the normalized
frequency coordinates would lie within $C_0/K$ of a line.
Here we take $C_1'$ sufficiently large in terms of the separation
and the child diameters, and then $C_0$ sufficiently large in
terms of $C_1'$. Varying the three unit directions within $J,J'$
and the cap changes their exterior product by $O(1/K)$.
Thus the same $J'$ gives a lower bound $\gtrsim 1/K$ for all
these triples, uniformly in $u$.

Split $W_2^\#$ according to the caps, using subadditivity of the
square root. On the unbalanced part split also according to a
maximizing child $J$. On the balanced part and in the term
$h^{-\gamma}M_{1,u}$ one may fix any $J$ and use
$w_\beta\le\sqrt{W_JW_{J'}}$. The spatial weights of the first
family are bounded by tube weights in the transformed coordinates.
Writing $W_{2,\omega}^\#$ for the contribution of one cap, we get
from \eqref{kak}
\[
 \sum_Z\sqrt{W_J(Z)W_{J'}(Z)W_{2,\omega}^\#(Z)}
 \lesssim_K\sqrt{e_Je_{J'}e(F_2)},
\]
where the first two weights denote suprema on $Z$. At a fixed
scale the sum of $\sqrt{e_Je_{J'}}$ over parents, triples, caps
and groups is at most $C_K e(F_1)$ by the arithmetic-geometric
mean inequality and disjointness of the groups.
Multiplication by $u^{-1/3}v^{-1/6}$ now gives \eqref{oneside}.

The factors in this calculation are $u^{1/2}$ from Cauchy--Schwarz
over $Z$, $u^{-1/3}$ from the first weight and $v^{-1/6}$ from the
square root of the second. Their product is $(u/v)^{1/6}$.
The gain $h^{-c_1}$ follows either from the planar saving on the
balanced part or from the factor $h^{-\gamma/2}$ on the
unbalanced part. At the extra scale there is no saving required
because $h=1$.
For the extra scale $u=H$, use
$\int W_1\sqrt{W_2}\dd\nu\lesssim H^{7/2}$ from
\eqref{single}--\eqref{double}.

Exchange the families in \eqref{oneside}. Taking the geometric mean
by Cauchy--Schwarz and using $M_u^*\le2M_u$ gives
\[
 \int_X(M_{1,u}^* M_{2,v}^*)^{3/4}\dd\nu
 \lesssim_K (1+E)^C H^3(hk)^{-c_1/2}.
\]
The powers of $u/v$ have cancelled.

In fact the integrand is the geometric mean of
$M_{1,u}^*(M_{2,v}^*)^{1/2}$ and
$M_{2,v}^*(M_{1,u}^*)^{1/2}$, up to the harmless factors from
$M_u^*\le2M_u$. The reverse estimate has the factor
$(v/u)^{1/6}k^{-c_1}$, so Cauchy--Schwarz gives $(hk)^{-c_1/2}$.
This symmetric estimate is the one which can be summed over all
pairs of scales. Take $0<\kappa<2c_1/3$.
Subadditivity with exponent $3/4$ and the convergent geometric
series in $(hk)^{3\kappa/4-c_1/2}$ prove \eqref{Mint}.
\end{proof}

\section{Small level sets and redistribution of energy}\label{sec:small}
We need a bound for small $A/H^5$. It is here that we use the
algebraic hypothesis. The argument is related to the estimates for
packets tangent to varieties in \cite{DLWZ,DL}.

\begin{proposition}\label{prop:small}
For every sufficiently small $\eps>0$ there exists $2.99<r<3$
such that under Definition~\ref{def:tangent} a single family of
width $D/H$ satisfies
\begin{equation}\label{small}
 \norm F_{L^r(X,d\nu)}
 \lesssim_\eps (1+d+E)^{C_\eps}D^\eps H^{5/r-11/6}\sqrt{e(F)}.
\end{equation}
\end{proposition}

\subsection{Frequencies near a line at each point}
Assume (i) and normalize the energy to one. We may take $T=1$.
For a single field, \eqref{levelline} and \eqref{single} give
\[
 \nu\{|F|\ge\lambda\}\lesssim
 \coef_\eps H^{-4}m^2\lambda^{-6}+H^4/m
\]
on $X$. For the minimum of two separated fields with energies at
most one, the second term is replaced by $H^3/m^2$ by \eqref{double},
since at least one of the envelopes is at most $m$ off their common
exceptional set. Choose $m=H^{8/3}\lambda^2$ in the single-field estimate and
$m=H^{7/4}\lambda^{3/2}$ in the separated estimate. In each case
the two powers of $H$ and $\lambda$ agree, so
\begin{align}
 \lambda^2\nu\{z\in X:|F|\ge\lambda\}&\lesssim\coef_\eps H^{4/3},
 \label{weak2}\\
 \lambda^3\nu\{z\in X:\mathcal B(F_1,F_2)\ge\lambda\}
      &\lesssim\coef_\eps H^{-1/2}.\label{weak3}
\end{align}

The two bounds cross at $\lambda_0=H^{-11/6}$. By the
layer-cake formula, for $2<r<3$,
\[
 \begin{split}
 \int_X\mathcal B(F_1,F_2)^r\dd\nu
 &\lesssim_r\coef_\eps\left(
 H^{4/3}\int_0^{\lambda_0}\lambda^{r-3}\dd\lambda+
 H^{-1/2}\int_{\lambda_0}^\infty\lambda^{r-4}\dd\lambda
 \right)\\
 &\lesssim_r\coef_\eps H^{5-11r/6}.
 \end{split}
\]
This proves \eqref{small} for the minimum, with the larger energy
on the right by homogeneity. To obtain the linear estimate apply
Lemma~\ref{lem:tree} and \eqref{scaling} down to $\theta H\sim1$.
At scale $\theta$ the width parameter is at most $C D$, capped by
the new packet scale. Taking the maximum in $\ell^r$ costs bounded
energy since $r>2$. The power of $\theta$ is
\[
 3/2-4/r+5/r-11/6=1/r-1/3>0.
\]
The terminal term is bounded by $CH^{-3/2}\sqrt{W_F}$ by
\eqref{crude}, with norm $O(H^{4/r-3/2})$ by \eqref{single}.
This proves (i). In particular if $D$ is bounded by a polynomial
in $1+d+E$, the same argument applies using the original fixed
line with local thickness $CD/H$.

\subsection{Packets on a shorter interval}
We state the redistribution estimate with the dependence on the two
scales explicit. The original packet centres will be evaluated at the
centre $t_0$ of the short interval.
\begin{lemma}\label{lem:layer}
Assume (ii). Restrict to a time interval $|t-t_0|\le h^2$ with
$1\le h\le H/(C E)$. Divide $X$ into layers $X_j$ according to
$jh\le a(z)<(j+1)h$. On each layer the restriction of $F$ agrees
with an $h$-packet sum satisfying (ii) for a translate of the same
hypersurface, with the same $E$, and width parameter at most
$Dh/H+C$. If $e_j$ are the energies of these sums, then
\begin{equation}\label{layer}
 \sum_j e_j\lesssim (1+d)^C e(F),\qquad
 \sup_j e_j\lesssim(1+d+E)^C(h/H)e(F).
\end{equation}
The construction preserves a fixed profile order $N$ once $N$
is sufficiently large.
\end{lemma}

\begin{figure}[!htbp]
\centering
\begin{tikzpicture}[paper diagram]
  \node[panel heading] at (110,188) {(a) Restriction in time};
  \node[panel heading] at (344,188) {(b) A layer at fixed time};
  \draw[diagram divider] (224,1)--(224,193);

  % One coarse tube and a row of short packets in a space--time slice.
  \fill[figGrey!7] (27,18)--(147,18)--(195,162)--(75,162)--cycle;
  \draw[figGrey!80,line width=.8pt] (27,18)--(75,162)--(195,162)
                                      --(147,18)--cycle;
  \draw[diagram guide] (87,18)--(135,162);
  \foreach \a in {41,61,81,101,121,141}{
    \filldraw[fill=figTint,draw=figTeal!60,line width=.55pt]
      (\a,60)--++(20,0)--++(20,60)--++(-20,0)--cycle;
  }
  \filldraw[fill=figRust!12,draw=figRust,line width=1pt]
      (101,60)--(121,60)--(141,120)--(121,120)--cycle;
  \draw[figRust,densely dashed] (111,60)--(131,120);
  \draw[diagram guide] (36,60)--(41,60) (36,120)--(61,120)
                       (36,90)--(181,90);
  \draw[diagram boundary] (41,60)--(161,60) (61,120)--(181,120);
  \node[anchor=east] at (35,120) {$t_0+h^2$};
  \node[anchor=east] at (35,90) {$t_0$};
  \node[anchor=east] at (35,60) {$t_0-h^2$};
  \draw[diagram axis] (10,137)--(10,166) node[right=3pt] {$t$};
  \draw[figGrey] (87,18)--(87,5) (147,18)--(147,5);
  \draw[<->,figInk] (87,9)--(147,9) node[midway,fill=white] {$H$};
  \draw[figRust,line width=.45pt] (131,121)--(131,134) (141,121)--(141,134);
  \draw[<->,figRust] (131,130)--(141,130);
  \node[text=figRust] at (136,141) {$h$};
  \node[diagram note,text=figGrey] at (98,150) {Old tube};

  % The two boundaries of the strip are exact translates of the same graph.
  \fill[figTint] (257,95) .. controls (317,89.667) and (377,89.667) .. (437,95)
      --(437,122) .. controls (377,116.667) and (317,116.667) .. (257,122)--cycle;
  \draw[figGrey,line width=.85pt]
      (257,41) .. controls (317,35.667) and (377,35.667) .. (437,41);
  \draw[diagram boundary]
      (257,95) .. controls (317,89.667) and (377,89.667) .. (437,95);
  \draw[figTeal,dashed,line width=.75pt]
      (257,122) .. controls (317,116.667) and (377,116.667) .. (437,122);
  \node[anchor=east] at (437,30) {$Z(P)$};
  \node[anchor=east,text=figTeal] at (437,83) {$Z_j$};
  \node[anchor=east,text=figTeal] at (437,133) {$Z_{j+1}$};
  \draw[diagram axis] (265,134)--(265,162) node[right=3pt] {$e$};
  \draw[figInk,->] (347,37)--(347,89);
  \draw[figRust,line width=1.1pt] (347,91)--(347,107);
  \fill[figInk] (347,37) circle (1.9pt);
  \fill[figTeal] (347,91) circle (2pt);
  \fill[figRust] (347,107) circle (2.15pt);
  \node[anchor=north] at (347,34) {$z_0$};
  \node[anchor=east] at (344,63) {$jh$};
  \node[anchor=north west,text=figTeal] at (349,89) {$z_j$};
  \node[anchor=west,text=figRust] at (351,107) {$z\in X_j$};
  \draw[<->,figTeal] (289,93)--(289,119.5);
  \node[text=figTeal,fill=figTint] at (289,106) {$h$};
  \node at (352,153) {$Z_j=Z(P)+(jh e,0)$};
  \node at (347,9) {$z-z_j=((a(z)-jh)e,0)$};
\end{tikzpicture}
\caption{\small Redistribution in Lemma~\ref{lem:layer}. In (a) the short
time interval is enlarged to show the new packets. In (b) the translated
anchor $z_j=z_0+(jh e,0)$ lies within $h$ of $z$. The bound
$O(d^4h)$ for the lengths of normal sections of the selected centre set
$Y_j$ gives the factor $h/H$ in \eqref{layer}.}
\label{fig:layers}
\end{figure}
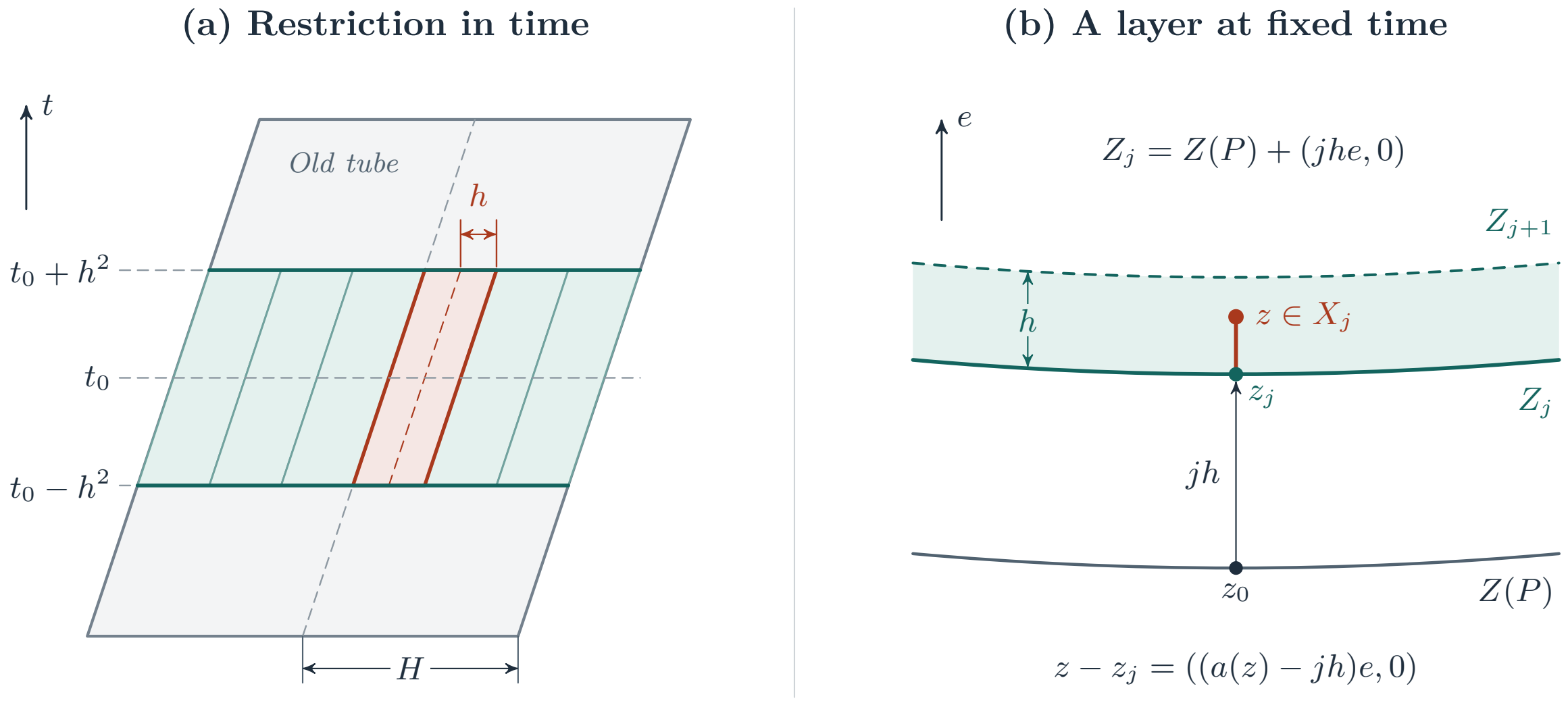

Figure~\ref{fig:layers} illustrates the two localizations in the proof.
Time is restricted to an interval of length $2h^2$, while the layers
are defined by spatial displacement along $e$.

% Figure 2. The short time interval is enlarged for visibility.

\begin{proof}
\emph{Construction of the new packets.}
Put $\delta=h/H\le1/4$. Group frequencies into cubes $I$ of side $1/h$
and choose one packet frequency $\xi_I$ in each occupied cube. Set
$y_\ell=b_\ell+v_{\xi_\ell}t_0$. Partition space smoothly at spacing
$h$ in the coordinates $x-v_{\xi_I}(t-t_0)$, with centres
$y\in h\Z^3$. For each $(I,y)$ form the function
\[
 A_{I,y}(u,s')=h^{3/2}
 e^{-i(x\cdot\xi_I-t|\xi_I|^2)}
 F_I(x,t)\chi(u)\chi_0(s'),\quad
 t=t_0+h^2s',\quad x=y+v_{\xi_I}h^2s'+hu ,
\]
where $\chi$ gives the partition and $\chi_0=1$ on $[-1,1]$.
Take $c'_{I,y}=\norm{A_{I,y}}_{C^N}$ and normalize the nonzero
profiles by this number. Absorb constant phases on changing the
time origin. Write $R$ for a common spatial support radius of the
old profiles and the new cutoffs, and let $B$ bound $|s'|$ on
$\supp\chi_0$. Both constants are fixed independently of $C_*$.
For a term to contribute to $A_{I,y}$ we must have
\[
 |y_\ell-y|\le RH+(R+2\sqrt3 B)h\le C_a H,
 \qquad C_a=2R+2\sqrt3 B.
\]
For layer $j$ keep a nonzero new packet if its closed support
tube $|x-y-v_{\xi_I}(t-t_0)|\le Rh$ meets $X_j$ in the short
interval. The partition of unity gives equality there.

\emph{Incidence at a common observation point.}
Tile the space of $y$ by cubes $Q$ of side $H$ and set
$Q^+=\{y':\dist(y',Q)\le C_aH\}$. Fix $I,Q$. Whenever $y\in Q$
and $z\in X_j$ is incident to the new tube at $y$, every old
packet with $\xi_\ell\in I$ and $y_\ell\in Q^+$ satisfies
\[
 |x-b_\ell-v_{\xi_\ell}t|
 \le (C_a+\sqrt3)H+(C_*+2\sqrt3)h\le C_*H .
\]
The last inequality holds, for example, for
$C_*\ge4(C_a+3\sqrt3+R)$. In particular it holds at a point
witnessing retention of the tube. The estimate applies to the
whole enlarged cube, even to constituents whose profiles vanish
at $z$. Comparing $\xi_I$ with any constituent gives the tangency
bound $E/H+2\sqrt3/h\le E/h$ for $E_*$ large enough.
The new anchor is $z_0+(jh e,0)$ on the translated surface and
lies within $h$ of $z$. The frequency displacement is at most
$\sqrt3/h$, which gives the stated width bound.

\emph{Counting layers and measuring normal sections.}
We use
\cite[Lemma 5.7]{Guth}, which places the points of a nonsingular
degree $d$ hypersurface in a cylinder of radius $r_0$ making angle
at least $\alpha$ with its axis (angle of tangent space and axis)
in $O(d^4)$ balls of radius $O(r_0/\alpha)$ in $\R^4$.
In the moving coordinates $(u,s')$ the polynomial
$\wt P=P(y+v_{\xi_I}h^2s'+hu,t_0+h^2s')$ satisfies at the anchors
\[
 |\partial_{s'}\wt P|\le C|\nabla_u\wt P|,\qquad
 |\partial_e\wt P|\gtrsim|\nabla_{u,s'}\wt P|.
\]
The anchors associated with a fixed tube lie in a cylinder of
bounded radius parallel to $(e,0)$, with axial coordinate
$-a(z)/h+O(1)$. The cited lemma gives $O(d^4)$ possible layers.

Now fix $I,Q$ with at least one selected centre. Choose one
witness $z$ and its anchor $z_0$. Let $n_0$ be the unit spatial
normal there with sign chosen close to $e$. Apply \eqref{tangent}
at this one anchor to every old index in $I,Q^+$. Subtracting the
inequality for a fixed such frequency $\xi_*$ gives
\begin{equation}\label{normfreq}
 |(\xi_\ell-\xi_*)\cdot n_0|\lesssim E/H .
\end{equation}
For fixed $I,Q$ let $\mathcal Y_j$ be the set of centres in
$Q\cap h\Z^3$ selected for layer $j$, and $Y_j$ the union of
the enlarged $h$-cubes about these centres. Every line in direction
$n_0$ meets $Y_j$ in a set of length $O(d^4 h)$. Indeed take a
base point $\bar y$ on that line and use the moving coordinates
above with base point $\bar y-jh e$. The relevant anchors lie
within bounded distance of the axis $(n_0,0)$, since
$|a(z)-jh|\le h$. All spatial normals are close to $e$ up to sign,
so $|\partial_{n_0}\wt P|\gtrsim|\nabla_{u,s'}\wt P|$ there.
The same cylinder lemma gives the asserted length, including a
fixed enlargement of the selected cubes.

The first count controls how often a coefficient is used. The
second gives the gain $h/H$ on a single layer.

\emph{Bounds for the coefficients.}
Write $e_{I,Q}$ for the old energy in $I,Q^+$. For
$\Phi_\xi=x\cdot\xi-t|\xi|^2$, in the coordinates of $A_{I,y}$,
\[
 \nabla_u(\Phi_{\xi_\ell}-\Phi_{\xi_I})=h(\xi_\ell-\xi_I),
 \qquad
 \partial_{s'}(\Phi_{\xi_\ell}-\Phi_{\xi_I})
       =-h^2|\xi_\ell-\xi_I|^2 .
\]
Both are bounded independently of $y$. A derivative falling on
an old profile gains $O(\delta)$, since
$h^2|\xi_\ell-\xi_I|/H\lesssim\delta$ and $h^2/H^2=\delta^2$.
The change from $b_\ell/H$ to $y_\ell/H$ is a shear in
$(b_\ell/H,H\xi_\ell)$ with bounded inverse, since
$|t_0|\lesssim H^2$. Covering the transformed region by unit
balls gives $O(\delta^{-3})$ old indices.
For terms with at least four derivatives on the old profile,
Cauchy--Schwarz bounds the contribution at one centre by
$C_N\delta^{3/2}\delta^4\delta^{-3/2}\sqrt{e_{I,Q}}$.
There are $O(\delta^{-3})$ new centres in $Q$, so their squared
contributions sum to at most $C_N\delta^5 e_{I,Q}$.

For each of the remaining terms in Leibniz's rule apply
$W^{3,2}\subset L^\infty$ in $(u,s')$. At most six derivatives
now fall on an old profile, irrespective of $N$. The cutoffs
and their derivatives are bounded by a constant times the
indicator of a fixed box in $(u,s')$. After removing these
factors, each term has the form
$h^{3/2}e^{-i\Phi_{\xi_I}}G(x,t)$, where
\[
 G(x,t)=H^{-3/2}
 \sum_{\substack{\xi_\ell\in I\\ y_\ell\in Q^+}}
 c_\ell a_\ell e^{i\Phi_{\xi_\ell}}
 (\partial^\alpha\psi_\ell)
 \left(\frac{x-b_\ell-v_{\xi_\ell}t}{H},\frac{t}{H^2}\right),
 \qquad |\alpha|\le6 .
\]
Indeed the coefficients $a_\ell$ are products of the phase
derivatives above and entries of the linear part of the change
of profile variables. They are bounded in terms of $N$ and
independent of $y$. All contributing old indices belong to
$I,Q^+$ by the choice of $C_a$. Thus the same finite list of
fields $G$ works for every centre in $Q$ and every layer.

Fixed-time spatial almost orthogonality gives
$\int |G(x,t)|^2\dd x\lesssim_N e_{I,Q}$. Applying it also after
differentiation in direction $n_0$, using \eqref{normfreq}, gives
\[
 \int_{\R^3}\left(|G|^2+
  H^2|\partial_{n_0}(e^{-ix\cdot\xi_*}G)|^2\right)\dd x
 \lesssim_N (1+E)^2 e_{I,Q}.
\]
Only a fixed number of further spatial derivatives is needed
here. By Sobolev on a line, a set $J$ of length $O(d^4h)$ satisfies
\[
 \int_J |g|^2\lesssim d^4(h/H)
     \int_{\R}(|g|^2+H^2|g'|^2).
\]

This follows by multiplying
$\norm g_\infty^2\le2\norm g_2\norm{g'}_2
\le H^{-1}\norm g_2^2+H\norm{g'}_2^2$ by $|J|$.

We first sum the squared bounds over $y\in\mathcal Y_j$ at fixed
$j$. The change of variables contributes $h^3h^{-5}=h^{-2}$.
By bounded overlap of the translated boxes at each time and the
estimate for the terms with at least four profile derivatives,
\[
 \sum_{y\in\mathcal Y_j}|c'_{I,y}|^2
 \lesssim_N \delta^5 e_{I,Q}
   + h^{-2}\sum_G\int_{|t-t_0|\le C h^2}
       \int_{Y_j+v_{\xi_I}(t-t_0)} |G(x,t)|^2\dd x\dd t .
\]
The sections of the translated set parallel to $n_0$ have length
$O(d^4h)$. Applying the preceding one-dimensional inequality to
$e^{-ix\cdot\xi_*}G$ on these lines and integrating in the other
two variables bounds the inner integral by
$C_Nd^4(1+E)^2\delta e_{I,Q}$. The time integration cancels
$h^{-2}$. This gives the asserted gain on one layer.

For the sum over all layers, apply the same box estimate to
all $y\in Q\cap h\Z^3$ and extend the spatial integral to $\R^3$.
The undifferentiated $L^2$ estimate for $G$ gives a bound
$C_Ne_{I,Q}$. Since each centre is selected for at most $O(d^4)$
layers and its coefficient is independent of the layer,
\[
 \sum_j\sum_{y\in\mathcal Y_j}|c'_{I,y}|^2
 \lesssim d^4\sum_{y\in Q\cap h\Z^3}|c'_{I,y}|^2
 \lesssim_N d^4 e_{I,Q}.
\]
Summing both estimates over $I,Q$ and using bounded overlap of
the $Q^+$ proves \eqref{layer}.
\end{proof}

In particular, for any $r>2$, the estimate we use in the induction
is
\[
 \sum_j e_j^{r/2}
 \le(\sup_j e_j)^{r/2-1}\sum_j e_j
 \lesssim (1+d+E)^C(h/H)^{r/2-1}e(F)^{r/2}.
\]

\medskip
We record the partition and counting argument used here and in
Sections~\ref{sec:finish} and~\ref{sec:limit}. Write $\pi$ for the
identity on $\R^4$ or the orthogonal projection along $(e,0)$,
and identify its range with $\R^k$, where $k=4$ or $3$.
In both cases the last coordinate is time.

\begin{lemma}[Partitions and transverse tubes]\label{lem:projected}
Let $\omega$ be a finite positive Borel measure, $d_0\ge2$, and
$C_w$ a fixed constant larger than the spatial support radius of
the packets. There are smooth hypersurfaces $Z(P_a)$ in $\R^k$
with $\sum_a\deg P_a\le d_0$ and $O(d_0^k)$ sign cells. Set
\[
 \mathcal W=\{z:\dist(\pi z,\textstyle\bigcup_a Z(P_a))\le C_wH\}.
\]
Each inverse image of a sign cell outside $\mathcal W$ has
$\omega$-mass at most $C d_0^{-k}\omega(\R^4)$. The sum of the
energies of the packets meeting these parts of the cells, counted
once per cell, is $O(d_0 e(F))$.

Let $B_j$ be balls in $\R^4$ of common radius $\rho\gg H$ and
bounded overlap. In $B_j$ first retain only the packets whose
support tubes meet $B_j$. For a retained packet let $\ell$ be
its space--time axis. Call it transverse in $B_j$ if for some $a$
there is a point $w$ such that
\[
 w\in Z(P_a)\cap 2\pi(B_j),\qquad
 \dist(w,\pi\ell)\le C_1H,\qquad
 \angle(\pi\ell,T_w Z(P_a))>H/\rho ,
\]
where $C_1>C_w+C_*$ is fixed. Call the other retained packets
tangential. The resulting sums satisfy
\begin{equation}\label{eq:projectedcount}
 F=F_j^{\rm tr}+F_j^{\rm tan}\quad\text{on }B_j,\qquad
 \sum_j e(F_j^{\rm tr})\lesssim d_0^k e(F).
\end{equation}
\end{lemma}

\begin{proof}
The case $\omega=0$ is immediate. Otherwise convolve
$\pi_\#\omega$ with a nonnegative smooth probability
density supported in $B(0,C_wH/4)$. Apply the polynomial partition
theorem \cite[Theorem 5.5]{Guth} to this integrable density, with
the degree parameter reduced by a fixed factor if necessary. The
successive bisections may be perturbed to have nonsingular factors,
allowing a fixed factor in the mass bound. Indeed the integrals on
the finitely many sign regions vary continuously under small
constant perturbations, and regular values are dense. Bounded
degrees can be handled by enlarging the absolute constant.
For each $z$ off the wall the entire translate of the smoothing
kernel at $\pi z$ has the signs of $\pi z$. Integration in $z$
proves the asserted upper bound for the original measure. This
argument leaves the observation points and their anchors fixed.

At a contact off the wall the projected axis at the contact time
has the same signs as the projected point. Along the axis there
are at most $d_0$ zeros in all, unless a factor vanishes identically
there, in which case no such contact is possible. This proves the
cell energy bound.

Fix one original axis $\ell(t)=(b+vt,t)$. By the cylinder estimate
\cite[Lemma 5.7]{Guth}, all its transverse witnesses in the range
of $\pi$ are covered by $O(\sum_a(\deg P_a)^k)=O(d_0^k)$ balls of
radius $O(\rho)$. Fix one such ball, with centre time $t_c$. For
each $B_j$ with a witness in this ball, the time of its centre
differs from $t_c$ by $O(\rho)$, since $\pi$ preserves time.
By retention there is also a point in $B_j$ within $O(H)$ of
$\ell(t_j)$ at its own time $t_j$. Thus $|t_j-t_c|\lesssim\rho$.
Since $|v|\lesssim1$, the centre of $B_j$ belongs to a ball of
radius $O(\rho)$ about $\ell(t_c)$ in the original space.
Bounded overlap and equality of the radii give $O(1)$ such $j$.
Multiplying the count by the squared coefficient and summing proves
\eqref{eq:projectedcount}. The identity follows from the support
condition.
\end{proof}

\subsection{Induction on the width}
\begin{proof}[Proof of Proposition~\ref{prop:small}]
We have proved (i). In case (ii) fix $r$ with $2.99<r<3$ and
\begin{equation}\label{rchoice}
 1-r/3-r\eps/2<0.
\end{equation}
Normalize $e(F)=1$ and induct on dyadic upper bounds for $D$ with
$d,E$ fixed. We may partition space into cubes of side $H^2$ and
retain the tubes meeting each cube during $|t|\lesssim H^2$.
These subfamilies have bounded total energy. Since $r>2$, proving
the estimate on one such space-time box suffices at a fixed constant
cost. The induction constant is taken for arbitrary $X$ so that this
cost is paid on the right side of the recurrence.

Apply Lemma~\ref{lem:projected} to $\omega=\ind_X |F|^r\dd\nu$
with projection along $(e,0)$ and degree $d_0$ to be fixed.
Here $k=3$, and the wall is the inverse image of the
$C_wH$-neighbourhood of the projected zero sets.

Suppose first that $\omega(X\setminus\mathcal W)\ge\omega(X)/2$.
Intersect the part of $X$ in the inverse image of each sign cell
off the wall with the boxes of a grid of side $h^2=H^2/d_0$.
Denote by $e_j$ the energy of the old tubes meeting the $j$th
piece. Then $\sum_j e_j\lesssim d_0$. Indeed the projected axis crosses the
polynomial zero sets at most $d_0$ times unless it lies in one
of them, in which case it contributes to no piece off the wall.
The grid contributes $O(d_0)$ further crossings, with bounded
multiplicity for neighbouring grid boxes since $h^2\gg H$.
Off the wall the projected axis and the point of contact have the
same signs. There are at most $Cd_0^3/C'$ pieces with
$e_j>C'd_0^{-2}$. Their union is contained in the inverse images
of at most this many sign cells, each of $\omega$-mass at most
$Cd_0^{-3}\omega(X)$ off the wall. Choosing $C'$ large enough,
we discard these pieces at a cost of at most $\omega(X)/4$.
For the remaining pieces,
\[
 \sum_j e_j^{r/2}\le (C'd_0^{-2})^{r/2-1}\sum_j e_j
 \lesssim d_0^{3-r}.
\]
Apply Lemma~\ref{lem:layer} on each piece. The sum of the $r/2$
powers of the new energies is at most
$C(1+d+E)^C(h/H)^{r/2-1}e_j^{r/2}$ on that piece. The new width
parameter is at most $C D/\sqrt{d_0}$. Relative to the $r$th power
of \eqref{small}, induction therefore costs at most
\begin{equation}\label{cellgain}
 \begin{split}
 C_\eps(1+d+E)^C d_0^{3-r}
 d_0^{-(5-11r/6)/2}d_0^{-(r/2-1)/2}d_0^{-r\eps/2}
 =C_\eps(1+d+E)^C d_0^{1-r/3-r\eps/2}.
 \end{split}
\end{equation}
Choose $d_0$ a sufficiently large fixed power of $C_\eps(1+d+E)$
so that this factor is small and the new width is at most $D/2$.

Suppose instead that the wall carries at least half the integral.
Let $\rho=H^2D^{-\sigma}$ with $0<\sigma<1/4$, and cover the
original box by $O(D^{4\sigma})$ balls $B_j$ of radius $\rho$
with bounded overlap. In each ball use the two retained families
of Lemma~\ref{lem:projected}. The transverse energies sum to
$O(d_0^3)$ by \eqref{eq:projectedcount}. Each retained subfamily
inherits (ii) at the original anchors. Apply Lemma~\ref{lem:layer}
to the transverse sums with $h=\sqrt{\rho}$. The analogue of
\eqref{cellgain} is at most
\[
 C_\eps(1+d+E+d_0)^C
 D^{-\sigma(4-4r/3+r\eps)/2}.
\]

For this assertion $h/H=D^{-\sigma/2}$. The sum of the powers
of transverse energies before the layer decomposition is bounded
by a polynomial in $d_0$, since each energy is at most one.
The three scale factors in the $r$th power are respectively
$(h/H)^{5-11r/6}$, $(h/H)^{r/2-1}$ and
$(h/H)^{r\eps}$. Adding their exponents gives $4-4r/3+r\eps>0$.
This is small for $D$ sufficiently large in terms of $d,E,\eps$.

For $z\in B_j\cap X\cap\mathcal W$ fix one projected factor
and $w$ on it with $|w-\pi z|\le C_wH$. Then $w\in 2\pi(B_j)$.
Every packet of $F_j^{\rm tan}$ incident to $z$ has projected axis
within $(C_*+C_w)H$ of this same $w$. Its angle with the lifted
tangent space is therefore $O(H/\rho)$. This holds also for
incident packets with zero value at $z$. The lifted unit normal has
spatial part perpendicular to $e$ and of length bounded below
when an incident tube exists, since the velocities are bounded
and $H/\rho$ is small. The original normal has spatial direction
close to $e$. The two conditions put the incident frequencies
within $C(E+D^\sigma)/H$ of an affine line. Apply (i) on the ball
with exponent loss $\eps/4$. Even summing over all the balls costs
at most $C_\eps(1+d+E)^{C_\eps}D^{\eps/4+C_\eps\sigma}$
in the norm. Fix $\sigma$ small enough that this power is below $\eps$.
For all the preceding uses of the layer lemma, the conditions on
$h$ and on the new width follow once $D$ exceeds a sufficiently
large fixed power of $C_\eps(1+d+E+d_0)$. Below this threshold use
the fixed line as in (i). Choosing the induction constant to dominate
these last bounds closes the induction. All dependence on $d,E$
is polynomial.
\end{proof}

\section{Proof of the width estimate}\label{sec:relative}
\begin{proof}[Proof of Proposition~\ref{prop:relative}]
Use \eqref{levelP} for each family and the aggregate weights.
Chebyshev's inequality and \eqref{Mint} give a point of $X$ at
which, for both $i$,
\begin{align}
 P_i&\gtrsim \coef_\eps^{-1}
       \lambda^3 A^{1/2} H^{1/2} T^{9/20},&
 S_i&\lesssim\coef_\eps H^{-1}A^{-1},\label{point}\\
 (m_1m_2)^{1/2}&\lesssim_K (1+E)^C y^{-2/3},&
 m_i&=H^{4/3}\wt M_i .\label{pointm}
\end{align}
For the first assertion take $b$ in \eqref{levelP} so that the
exceptional measure is less than $A/10$.

For example, in the sixth power inequality choose $b$ to be a
small constant times
\[
 \coef_\eps^{-1}\lambda^3 A^{1/2}H^{1/2}T^{9/20}.
\]
For the integral bound \eqref{Mint}, note that
$H^{4/3}(H^3/A)^{2/3}=y^{-2/3}$. The first and second
families each exclude two sets, and the product estimate excludes
one set. Their total measure is less than $A/2$, so the bounds
hold simultaneously. For the others increase
the constants so each exceptional measure is less than $A/10$.
Set $m_i'=H^{4/3} M_i^*\le m_i$. From \eqref{PM} we obtain
\begin{equation}\label{pointuse}
 (\lambda A^{1/p}T^{3/20})^3
 \lesssim\coef_\eps y^{3/5}
       \big(m_i'+(m_i')^{3/4}y^{-1/4}\big).
\end{equation}
Choosing the smaller $m_i$ yields
\begin{equation}\label{largeA}
 \lambda A^{1/p}\lesssim\coef_\eps T^{-3/20}
               (y^{-1/45}+y^{-1/20}).
\end{equation}
Here the two powers of $y$ before taking the cube root in
\eqref{pointuse} are $3/5-2/3=-1/15$ and
$3/5-1/2-1/4=-3/20$. In deriving \eqref{pointuse}, the two terms
in \eqref{PM} become $H^{-5/2}m_i'$ and
$H^{-5/2}(m_i')^{3/4}y^{-1/4}$ after insertion of \eqref{point}.
Dividing by the lower bound for $P_i$ and using
$3/p-1/2=3/5$ gives the displayed normalization.

By \eqref{small} applied to the groups of one family,
$\lambda A^{1/p}\lesssim\coef_\eps y^{1/p-1/r}$ since
$\sum_j e(F_{i,j})^{r/2}\le1$. For $y<1$ take the geometric
mean of \eqref{largeA} and this last bound with powers $3/10$ and
$7/10$. The resulting power of $y$ is bounded below uniformly
in $\eps$, since for $r>2.99$,
\[
 \frac7{10}\left(\frac1p-\frac1r\right)-\frac3{200}
 >\frac7{10}\left(\frac{11}{30}-\frac{100}{299}\right)
      -\frac3{200}>\frac1{200}.
\]
For $y\ge1$ we use \eqref{largeA} alone. Thus in all cases
\begin{equation}\label{twosides}
 \lambda A^{1/p}\lesssim\coef_\eps T^{-9/200}
              \min(y^{1/200},y^{-1/45}).
\end{equation}

Fix $0<\delta<\min(\kappa,1)/1000$. By \eqref{twosides} it
remains to treat $L^{-\delta}\le y\le L^\delta$, $L>1$.
Equation \eqref{L} implies $H\min(a_1,a_2)\lesssim L^{-1/2+\delta}$.

To verify this, write the three ratios in \eqref{L} as
\[
 \frac{1}{yHa_1},\qquad\frac{1}{yHa_2},\qquad
 \frac{1}{y(Ha_1)(Ha_2)}.
\] If one of the first two attains the maximum,
the smaller of $Ha_i$ is at most $L^{-1+\delta}$. If the third
attains it, the product is at most $L^{-1+\delta}$ and its smaller
factor is at most $L^{-1/2+\delta/2}$.
Suppose $a_1$ is smaller. Since $M_{1,u}^*\lesssim_K u^{-1/3}W_1$,
the scales $h\le L^{1/2}$ contribute at most
$C_K H a_1 L^{1/6}$ to $m_1'$, including the base term. Therefore
\[
 m_1'\lesssim_K L^{-1/3+\delta}+L^{-\kappa/2}m_1 .
\]
If $\min m_i\le L^{-\kappa/8}$, use \eqref{pointuse} at that index.
Otherwise \eqref{pointm} implies
$m_1\lesssim_K(1+E)^C L^{\kappa/8+4\delta/3}$.
For the first case, $y\le L^\delta$ and $y^{-1/4}\le L^{\delta/4}$
in \eqref{pointuse} give powers $3\delta/5-\kappa/8$ and
$17\delta/20-3\kappa/32$. Both are negative. In the second case,
the bound for $m_1$ gives
$m_1'\lesssim (1+E)^C(L^{-1/3+\delta}+L^{-3\kappa/8+4\delta/3})$.
Substituting this into \eqref{pointuse} again gives negative
powers. The saving $c_0$ in Lemma~\ref{lem:saving} and hence
$\kappa$ in Lemma~\ref{lem:M} are independent of $\eps$.
We may therefore fix $\kappa<1$ and $0<\delta<\kappa/1000$
independently of $\eps$. The preceding bounds and \eqref{twosides}
give \eqref{relative} with $c_*=\delta/400$.
\end{proof}

\section{Localization to affine planes}\label{sec:planes}
We prove Proposition~\ref{prop:tangent}. The point of the next argument
is that a loss depending on $D$ in Proposition~\ref{prop:relative}
can be made to depend only on $L$ and $T$. No algebraic structure
is used in the selection of the planes.

\subsection{A restricted constant}
Fix a frequency cube centred at zero and a lower separation bound
$c_{\rm sep}>0$, small compared with its side. Fix $d,E$ and any
upper bound $H_0$ on the packet scale. Take
$0<c'<\min(c_*/4,1/100)$ and $\beta_0=1/25$. Let $\mathcal C\ge1$
be the least constant, uniform for degrees at most $d$ and for
these frequency and separation bounds, in
\begin{equation}\label{restricted}
 \lambda A^{1/p}\le \mathcal C T^{-\beta_0} L^{-c'}
\end{equation}
when $H\le H_0$, $X$ is contained in a box of side $C H^2$,
\eqref{level} holds with one group on each side, and the assumptions
of Proposition~\ref{prop:tangent} hold. This constant is finite.
Indeed $a_i\gtrsim\lambda^2$ by \eqref{crude}, $\lambda\lesssim1$,
$A\lesssim_{H_0}T^{-1}$ and $L\lesssim_{H_0}1+A^{-1}\lambda^{-4}$.
The choice of $c'$ gives $1/p-c'>\beta_0$ and $1-4c'>0$.

In particular $\lambda A^{1/p}T^{\beta_0}L^{c'}$ is bounded by
a constant depending on $H_0$ times
\[
 T^{\beta_0}
 \big(\lambda A^{1/p}+\lambda^{1-4c'}A^{1/p-c'}\big).
\]
Both terms are bounded uniformly in $T,\lambda,A$ by the preceding
inequalities. This finiteness allows us to absorb small multiples
of $\mathcal C$ without assuming any a priori bound independent
of $H_0$.

We will need a linear consequence of this definition. First,
\eqref{restricted} implies the strong estimate with right side
$C\mathcal C T^{-\beta_0}$ on one box. Decompose by dyadic values
of both envelopes and of the minimum. For each resulting set record
the dyadic sizes of
\[
 i=Aa_1/H^4,\qquad j=Aa_2/H^4,\qquad k=Aa_1a_2/H^3 .
\]
All three are bounded by \eqref{single}--\eqref{double}. Their sizes
determine $A/H^5=ij/k$, $Ha_1=k/j$, $Ha_2=k/i$ up to fixed factors.

For given dyadic sizes of $i,j,k$, the values of $a_1,a_2$
therefore range over only boundedly many of their dyadic classes.
The measure of a level subset in that class is comparable to the
fixed value of $A$. If $\lambda$ is the dyadic lower endpoint
of its level, \eqref{restricted} bounds it by
$\mathcal C T^{-\beta_0}L^{-c'}A^{-1/p}$ up to constants.
Summing $\lambda^p A$ over all smaller dyadic levels gives a
constant times $\mathcal C^pT^{-p\beta_0}L^{-pc'}$.
The three sizes each range from a constant times $2^{-l}$
to a fixed constant when $L\sim2^l$, so the remaining series is
bounded by $\sum_{l\ge0}(1+l)^3 2^{-lpc'}$.

To remove the spatial restriction, tile by boxes of side $C H^2$,
retaining in each the packets whose supports meet it. Each packet
is used a bounded number of times. Renormalize both families by the
larger square root of the two local energies and sum using $p>2$.

We check that rescaling in the frequency sum uses this same
$\mathcal C$. If $I\leftrightarrow J$ have relative side $\theta$,
their union fits in a translate of the original cube dilated by
$\kappa=\min(1,4\theta)$. When $\kappa=1$ use the original cube.
Under $\xi\mapsto(\xi-\xi_0)/\kappa$ the two supports have a
fixed positive separation, at least $c_{\rm sep}$ by our choice.
When $\theta H\ge1$ the new scale satisfies
$1\le\kappa H\le H_0$. The intercept becomes $\kappa b_\ell$,
so the normalized phase points change only by translation in
frequency. The profiles, multiplicity and $C_*$ are unchanged.
The tangency ratio is divided by $\kappa$ and the degree is
unchanged, as in Section~\ref{sec:packets}. Thus $E,d$ stay fixed.
The measure $\kappa^4\Phi_\#\nu$ satisfies \eqref{localmu} at
$T=1$ up to an absolute constant. In the covering following
\eqref{scaling}, any ball of radius between $H$ and $CH$ can be
covered by a bounded number of $H$-balls. We normalize by that
constant and use the strong bound just proved, which allows
arbitrary spatial extent.

Consequently Lemma~\ref{lem:tree} and \eqref{capexp} give at $T=1$
\begin{equation}\label{linearC}
 \norm F_{L^p(X,d\nu)}\lesssim\mathcal C\sqrt{e(F)},\qquad
 \left\|\max_{\ell(I)=\theta}|F_I|\right\|_{L^p(X,d\nu)}
 \lesssim\mathcal C\theta^{1/30}\sqrt{e(F)}
\end{equation}
for $\theta H\ge1$. Here $\ell(I)$ is relative side. For the
first inequality sum the separated maxima after rescaling the
pairs, using $\sum e_I^{p/2}\le e(F)^{p/2}$. The terminal part
is bounded by \eqref{single} and \eqref{crude}, since
$4/p-3/2<0$. For the second, rescale each cube and apply the
first. Both estimates are valid for $\nu$ as in \eqref{localmu}
with any $T\ge1$ by ignoring the extra unit mass bound. Constants
outside $\mathcal C$ here are independent of $d,E,H_0$.

Put $M=M_0LT$ for a sufficiently large absolute $M_0$.
Choose $\eps$ with $10000\eps<\min(c_*/4,1/200)$.
If $H\le M^{10000}$, \eqref{relative} with $D=H$ gives
\eqref{restricted} with constant $C(1+d+E)^C$.
Henceforth $H>M^{10000}$. Translate the spatial box and divide
space and time by $H^2$ when discussing geometry. In these coordinates
a tube has axis $x=b_U+v_Ut$ and radius $C/H$. We use $b_U$ for
the rescaled intercept in this section only. All integrals remain
in the original variables. In particular
\begin{equation}\label{bands}
 (CL)^{-1}\le H a_i\le C L,\quad
 A a_i\ge H^4/L,\quad A a_1a_2\ge H^3/L .
\end{equation}
The first two-sided bound follows by dividing the bounds on the
three quantities $i,j,k$ above.

\subsection{Choosing representative lines}
Call a packet $V$ of the second family useful if
$\int_X w_V\dd\nu\ge M^{-6}H^4$. Denote the sum of their weighted
envelopes by $W_{2,g}$. Call a packet $U$ of the first family good if
\begin{equation}\label{useful}
 \int_Xw_U W_{2,g}\dd\nu\ge M^{-4}H^3 .
\end{equation}
A contact of $U,V$ is a point of $X$ at which both spatial
distances from their axes are at most $M^{10}H$ in the original
variables. We measure contact times and the parameters $(b_V,v_V)$
in the rescaled coordinates.

\begin{lemma}[Selection of representative lines]\label{lem:replines}
Outside a subset of $X$ of measure $O(LM^{-2})A$, the envelope of
the first packets that are not good is at most $M^{-2}a_1$.
There is a list of at most $\lceil M^{16}\rceil$ triples of useful
second packets with the following property. Except for good first
packets of total energy at most $e^{-cM}$, every good $U$ has
contacts with the three members of one triple, with times pairwise
at least $4M^{-10}$ apart and parameters pairwise at least $M^{-25}$
apart. The assertions also hold with the families interchanged.
\end{lemma}

\begin{proof}
The discarded second envelope has integral at most $M^{-6}H^4$,
so $W_{2,g}\ge a_2/2$ except on a set of measure $O(LM^{-6})A$
by \eqref{bands}. The integral of the first envelope failing
\eqref{useful} against $W_{2,g}$ is at most $M^{-4}H^3$.
Where $W_{2,g}\ge a_2/2$, Chebyshev's inequality bounds the further
exceptional proportion by $CM^{-2}H^3/(Aa_1a_2)\lesssim LM^{-2}$.

For a good $U$ assign to each useful $V$ the number
\[
 b_U(V)=H^{-3}|c_V|^2
   \int_X w_U w_V\,\ind_{\{\text{both spatial distances}\le M^{10}H\}}
    \dd\nu .
\]
The distances in this formula are in the original variables and
measured at time $t$. By the proof of \eqref{double}, tails removed
here cost $O(M^{-20})$ in the sum. Thus
$\sum_V b_U(V)\gtrsim M^{-4}$ and $b_U(V)\lesssim |c_V|^2$.
For each positive term choose a time of contact in the rescaled
coordinates. All possible contact times for that pair differ by
$O(M^{10}/H)$ by separation. The sum for times in any interval
of length $10M^{-10}$ is at most $C M^{-10} H a_2\lesssim M^{-9}$.
Indeed a segment of a packet of rescaled time length $r\ge1/H$
has envelope integral at most $Cr H^4$, by the proof of \eqref{single}.

There is also a bound for concentration in the parameters $(b_V,v_V)$.
In any ball of radius $10M^{-25}$ in these parameters the useful
packets of the second family have total energy $O(M^{-17})$.
If the ball contains a useful packet $V_0$, every other packet
under consideration has parameters within $20M^{-25}$ of those
of $V_0$. Let $\mathcal N$ be the $CM^{-25}$-neighbourhood of
the axis of $V_0$ over the bounded time interval, with $C$
sufficiently large. Outside $\mathcal N$ each of their envelope
integrals is $o(M^{-6}H^4)$ by $H>M^{10000}$. Since $V_0$ belongs
to the second family, every first tube spends time $O(M^{-25})$
in $\mathcal N$, up to its summable tails. Thus
\[
 \int_{X\cap\mathcal N} W_2\dd\nu
 \le (2a_2/a_1)\int_{X\cap\mathcal N}W_1\dd\nu
 \lesssim L^2M^{-25}H^4.
\]
Divide by $M^{-6}H^4/2$ to obtain the assertion.

Draw three second packets independently with probabilities
$|c_V|^2$, assigning unused probability to a null symbol. For a
fixed good $U$, at each draw the forbidden times and parameters
exclude at most $O(M^{-9}+M^{-17})$ of the $b_U$ mass. Since
$b_U(V)\lesssim |c_V|^2$, the conditional probability of a suitable
contact is at least $cM^{-4}$. A triple succeeds with probability
at least $cM^{-12}\ge cM^{-15}$. Draw $\lceil M^{16}\rceil$
independent triples. Summing the failure probabilities against
$|c_U|^2$ bounds the expected energy missed by
$(1-cM^{-15})^{\lceil M^{16}\rceil}\le e^{-cM}$.
Choose a realization attaining this bound, discarding unused
triples. The same argument applies in the opposite direction.
\end{proof}

Call a good packet with a successful triple covered. Fix one
successful triple and its three contact times for each covered
packet. All the chosen representatives meet a fixed enlargement
of the observation box.

\subsection{Planes and narrow directions}
We use the distance between affine planes given by the norm of the
difference of their orthogonal projections onto their direction
spaces plus the distance between their points closest to the origin.
For planes meeting a bounded region these parameters lie in a
bounded subset of a fixed-dimensional Euclidean space.

At a point $q$ of a covered first tube, at least two of its three
contact times have distance $\ge M^{-10}$ from $q_t$. Suppose
$U,U'$ pass through $q$ up to $C/H$, have velocity separation
$\ge M^{-1000}$ and use the same two distant representatives $V,V'$.
Let $\Pi$ be the plane through $q$ spanned by $(v_U,1),(v_{U'},1)$.
For either representative its two contact times with $U$ and $U'$
differ by at least $cM^{-1010}$. At the first such time the two axes
are separated by at least $M^{-1010}-O(1/H)$ and the velocities
are bounded. Each contact is within $C M^{10}/H$ of $\Pi$.
Interpolation along the representative line puts its entire bounded
time segment within $C M^{1020}/H$ of $\Pi$.

To check the quantitative bound, at a contact time $t$ with $U$
one has
\[
 |v_U-v_{U'}|\,|t-q_t|
 \le C|t-t'|+CM^{10}/H,
\]
where $t'$ is the contact time with $U'$. The left side is at
least $M^{-1010}$ and the error is smaller by $H>M^{10000}$.
An arbitrary point at bounded time on the representative is an
affine combination of its two contact points with coefficients
whose absolute values sum to $O(1+|t-t'|^{-1})$. Applying the
orthogonal projection to the normal space of $\Pi$ thus amplifies
the contact errors by at most $O(M^{1010})$.

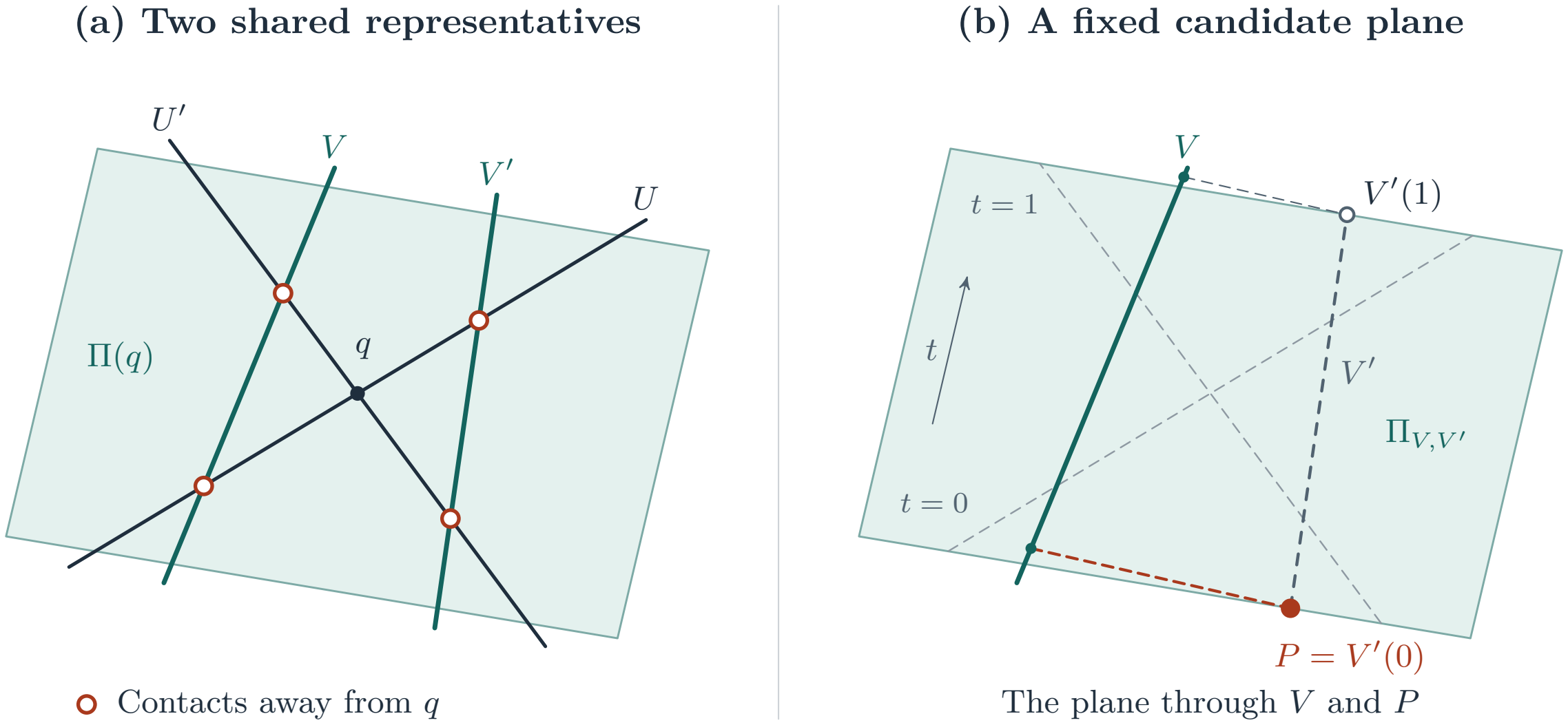
\begin{figure}[!htbp]
\centering
\begin{tikzpicture}[paper diagram]
  \node[panel heading] at (109,191) {(a) Two shared representatives};
  \node[panel heading] at (342,191) {(b) A fixed candidate plane};
  \draw[diagram divider] (224,1)--(224,196);
  \begin{scope}[shift={(109,90)},x={(174pt,-29pt)},y={(25pt,106pt)}]
    \filldraw[fill=figTint,draw=figTeal!55,line width=.55pt]
      (-.48,-.5)--(.48,-.5)--(.48,.5)--(-.48,.5)--cycle;
    \draw[figInk,line width=.95pt] (-.374,-.55)--(.374,.55) node[above=1.5pt] {$U$}
                     (.374,-.55)--(-.374,.55) node[above=1.5pt] {$U'$};
    \draw[figTeal,line width=1.3pt]
      (-.225,-.55)--(-.115,.55) node[above=1.5pt,text=figTeal] {$V$}
      (.20025,-.55)--(.13975,.55) node[above=1.5pt,text=figTeal] {$V'$};
    \foreach \a/\b in {-.19931/-.29310,-.14821/.21795,.15728/.23129,.18496/-.272}{
       \draw[figRust,fill=white,line width=1pt] (\a,\b) circle (2.3pt);
    }
    \fill[figInk] (0,0) circle (2pt);
    \node[above=1.5pt] at (0,.063) {$q$};
    \node[text=figTeal] at (-.37,-.01) {$\Pi(q)$};
  \end{scope}
  \draw[figRust,fill=white,line width=1pt] (35,5) circle (2.3pt);
  \node[anchor=west] at (42,5) {Contacts away from $q$};

  \begin{scope}[shift={(342,90)},x={(174pt,-29pt)},y={(25pt,106pt)}]
    \filldraw[fill=figTint,draw=figTeal!55,line width=.55pt]
      (-.48,-.5)--(.48,-.5)--(.48,.5)--(-.48,.5)--cycle;
    \draw[diagram guide] (-.34,-.5)--(.34,.5) (.34,-.5)--(-.34,.5);
    \draw[figTeal,line width=1.3pt] (-.225,-.55)--(-.115,.55)
      node[above=1.5pt,text=figTeal] {$V$};
    \draw[figGrey,dashed,line width=.85pt] (.1975,-.5)--(.1425,.5)
      node[pos=.605,right=3pt] {$V'$};
    \draw[figGrey,densely dashed] (-.117401,.52599)--(.1425,.5);
    \draw[figRust,densely dashed,line width=.8pt] (-.215866,-.458663)--(.1975,-.5);
    \fill[figTeal] (-.215866,-.458663) circle (1.5pt) (-.117401,.52599) circle (1.5pt);
    \draw[figGrey,fill=white,line width=.8pt] (.1425,.5) circle (1.9pt);
    \fill[figRust] (.1975,-.5) circle (2.65pt);
    \node[above right] at (.16,.5) {$V'(1)$};
    \node[below right,text=figRust] at (.175,-.577) {$P=V'(0)$};
    \node[text=figTeal] at (.343,-.015) {$\Pi_{V,V'}$};
    \draw[->,figGrey] (-.409,-.19)--(-.409,.19) node[midway,left=2pt] {$t$};
    \node[text=figGrey,font=\scriptsize] at (-.378,.385) {$t=1$};
    \node[text=figGrey,font=\scriptsize] at (-.378,-.385) {$t=0$};
  \end{scope}
  \node at (342,5) {The plane through $V$ and $P$};
\end{tikzpicture}
\caption{\small The geometry of the representative lines, drawn for exact
intersections. In (a) two distinct contacts place each of $V,V'$ in the
plane $\Pi(q)$ of $U,U'$. In (b) the farther of $V'(0)$ and $V'(1)$ from
$V$ is $P=V'(0)$. The plane determined by $V$ and $P$ is independent
of $q$. The proof estimates the error when the axes only pass near
one another.}
\label{fig:planes}
\end{figure}

A pair $V,V'$ determines a fixed candidate plane to the required
accuracy. Take the line of $V$ and the point on $V'$ at time $0$
or $1$ farther from that line. One of those distances is at least
$c M^{-25}$, since the transverse distance of two points at equal
time is comparable to their spatial separation for bounded velocities.
The plane they span differs from $\Pi$ by at most
$C M^{1045}/H$ in the above parameters.
Figure~\ref{fig:planes} illustrates why this choice of plane depends
only on the representative pair.

% Figure 3. In the model plane use coordinates (s,t-1/2).
% U,U' have slopes +/- .68 and V,V' have slopes .10 and -.055.

The first direction is within $O(M^{1020}/H)$ of the direction
space of $\Pi$, by comparing representative points at times zero
and one. The component of the second chosen point orthogonal to
the first direction has length at least $cM^{-25}$. Dividing by
its length in forming a second unit direction costs only
$O(M^{25})$. The intercept is controlled by the same error since
the points lie in a bounded region. This follows by subtracting
the component along the first line and normalizing the remaining
vector of length at least $cM^{-25}$. Thus both $U,U'$ lie within
$M^{1100}/H$ of this candidate throughout a fixed interval containing
the time box and $[0,1]$.

Form candidates from the three pairs in each triple selected by
Lemma~\ref{lem:replines}.
There are $O(M^{16})$ candidates in each family. Fix an ordering
and assign a covered tube to the first candidate within
$M^{1100}/H$ of its axis throughout the full time interval.
This defines a fixed subfamily $\mathcal U$ of covered tubes that
receive no assignment.

At $q$ consider just the members of $\mathcal U$ nonzero there.
For counting purposes choose two distant representatives for each
such tube. Two tubes with the same pair must have velocity
difference less than $M^{-1000}$, since otherwise the preceding
construction would have assigned both. Thus on a fixed dyadic
grid of relative side $\theta\sim M^{-1000}$ each pair meets only
$O(1)$ frequency cubes at $q$. The field at $q$ is the sum of the
whole cap sums of $\mathcal U$ over these occupied cubes. Its
modulus is at most $CM^{16}\max_I|F_{\mathcal U,I}(q)|$. The
choice of pair at $q$ has no effect on the coefficients in any
of these sums. Applying \eqref{linearC} to $\mathcal U$ bounds
its $L^p$ norm by
\begin{equation}\label{narrowgeom}
 C\mathcal C M^{16-1000/30}.
\end{equation}

\subsection{Overlap of plane groups}
\begin{lemma}\label{lem:planeintersection}
Let two affine two-planes in $\R^4$ be at distance at least
$\Delta$ in the metric of the preceding subsection, with
$0<\Delta\le1$. Inside a fixed bounded box the intersection of
their $r$-neighbourhoods, $0<r\le\Delta/4$, is empty or lies in
a $C r/\Delta$-neighbourhood of an affine line.
\end{lemma}
\begin{proof}
Let $P,P'$ be the direction projections and $a,a'$ the points of
the planes nearest the origin. If $q$ is in the intersection,
then $|(1-P)q-a|\le r$ and likewise for the other plane. Hence
\[
 \Delta\le \|P-P'\|+|a-a'|
 \le (1+|q|)\|P-P'\|+2r.
\]
In particular $\|P-P'\|\gtrsim\Delta$. The map $(1-P')P$ has
a singular value $\gtrsim\Delta$, since the squared Frobenius
norm of $P-P'$ is twice that of $(1-P')P$, by taking traces.
Project the intersection onto the first plane. Its image lies
within $2r$ of the second plane. The coordinate along a right
singular vector for this singular value therefore ranges over
an interval of length $O(r/\Delta)$. The other coordinate on
the first plane is free. Returning to the original points adds
at most $r$ to the distance from the resulting line.
\end{proof}

Take a maximal $\Delta$-separated subcollection of the candidate
planes, $\Delta=M^{1300}/H$, and assign each candidate to a
nearest member. To estimate overlaps apply
Lemma~\ref{lem:planeintersection} to the \emph{original} candidates
at distance greater than $\Delta$, with $r=CM^{1100}/H$. The
resulting line neighbourhoods have width $O(M^{-200})$.

For any line, all tube directions of at least one family make a
fixed positive angle with it by separation. The integral of that
family's envelope over the indicated neighbourhood is $O(M^{-200}H^4)$,
by summing along each tube. By \eqref{bands} the cost in measure
on $X$ is at most $C L M^{-200}A$ for a pair. Discarding these
sets for all $O(M^{32})$ pairs costs $o(A)$. The remaining active
candidates in each family are mutually within $M^{1300}/H$. Their
assigned centres have bounded multiplicity by Euclidean packing.
All tubes in a group are within $C M^{1300}/H$ of its centre plane.
The direction space of that plane contains a vector with time
component bounded away from zero whenever the group is nonempty.
Intersecting with the hyperplane of time component one shows that
the frequencies lie within $C M^{1300}/H$ of an affine line.
We may use $D=M^{1400}$ simultaneously for all groups.

\subsection{Closing the restricted estimate}
On the surviving set the original field is the sum of four parts,
namely the packets failing \eqref{useful}, the uncovered good packets,
the unassigned tubes and the plane groups. If the first part of
family one reaches $\lambda/4$ on a fixed fraction of $X$, divide
that subset according to dyadic values
$a'\sim 2^{-l}M^{-2}a_1$, $l\ge0$, of its envelope. The second
original field has size at least $\lambda$ throughout. For a piece
of measure $A'$ the parameter in \eqref{restricted} satisfies
$L'\gtrsim 2^lM^2 A/A'$ by \eqref{single}. Apply the definition of
$\mathcal C$ to the subfamily and the other original field,
then sum the $p$th powers over $l$. This gives
$\lambda A^{1/p}\lesssim\mathcal C T^{-\beta_0}M^{-2c'}$.

Indeed $A'a'\lesssim 2^{-l}M^{-2}(A'/A)Aa_1\lesssim
2^{-l}M^{-2}(A'/A)H^4$, so
$L'\gtrsim 2^lM^2 A/A'$. Thus
$\lambda^p A'\lesssim\mathcal C^pT^{-p\beta_0}
2^{-lpc'}M^{-2pc'}(A'/A)^{pc'}$.
Dropping the last factor and summing the geometric series proves
the bound, since the selected subsets have total mass comparable
to $A$.
The argument for the other family is identical. The second and
third parts cost at most
$C\mathcal C(e^{-cM/2}+M^{16-1000/30})$ by \eqref{linearC}
and \eqref{narrowgeom}.

Otherwise on a fixed fraction of $X$ some group on each side has
size $\gtrsim\lambda$, by the bounded overlap just proved.
Place each remaining packet outside the plane groups in a
singleton group. This leaves the maximum at least as large and
restores the original envelopes $W_i$ pointwise. All groups have
width at most $D/H$. Since the retained set has measure comparable
to $A$, its parameter in \eqref{L} is comparable to $L$.
Proposition~\ref{prop:relative} now gives
\[
 \lambda A^{1/p}\lesssim_\eps
 (1+d+E)^{C_\eps}M^{1400\eps}T^{-9/200}L^{-c_*}.
\]
Our choice of $\eps$ absorbs these powers of $L,T$, also for
$H\le M^{10000}$.

For example after division by $T^{-1/25}L^{-c'}$ the factor on
the right is
\[
 M_0^{1400\eps} T^{1400\eps-1/200}L^{1400\eps-c_*+c'}.
\]
The two exponents of $T$ and $L$ are negative. In the small-scale
case the same calculation uses $10000\eps$ in place of
$1400\eps$. The remaining terms yield factors bounded by a
constant times
\[
 L^{c'}M^{-2c'},\qquad
 T^{1/25}L^{c'}(e^{-cM/2}+M^{16-1000/30}).
\]
Each tends uniformly to zero as $M_0$ increases because $T,L\ge1$.
The other contributions, divided by
$T^{-\beta_0}L^{-c'}$, are at most $\mathcal C/2$ in total once
$M_0$ is fixed sufficiently large. This proves
$\mathcal C\lesssim(1+d+E)^C$ uniformly in $H_0$.
Summing the level sets as at the beginning of the section proves
Proposition~\ref{prop:tangent}. We record the estimate before
summation for use in Section~\ref{sec:limit}.

\begin{corollary}\label{cor:restricted}
Under the hypotheses of Proposition~\ref{prop:tangent}, suppose
that $X$ lies in a box of side $O(H^2)$ and that \eqref{level}
holds with one group in each family. Then, with $L$ as in
\eqref{L}, there is an absolute $c'>0$ such that
\[
 \lambda \nu(X)^{1/p}\lesssim (1+d+E)^C T^{-1/25}L^{-c'} .
\]
The constants are uniform in $H,T$ and the coefficients of $P$.
\end{corollary}

\section{Localization of dispersed mass}\label{sec:global}

We pass from the tangential estimate to a global estimate for exact
extensions. The first task is to find a ball in which the normalized
mass is sufficiently large and does not concentrate on balls at a
prescribed smaller radius. We use frequency localization of the
adjoint extension operator to control the mass lost in finding
such a ball.

Fix $0<\beta<1/30$ and put $\sigma_0=1/30-\beta$. For a fixed
frequency cube of side $s_0$, take $c_{\rm sep}>0$ no larger
than $s_0/4$ and the separation in Theorem~\ref{th:sep}.
Let $C_R\ge1$ be the least constant in \eqref{sep} for all pairs
in this cube with separation at least $c_{\rm sep}$ and all
absolutely continuous measures satisfying \eqref{admiss} supported
in a ball of radius $R\ge1$. This choice includes the rescaled
pairs $I\leftrightarrow J$ in \eqref{tree}. Indeed, dilating
frequencies by $1/\min(1,4\theta)$ after translation puts the
pair in the fixed cube with separation at least $s_0/4$.
The constant is finite since $\mu(B_R)\lesssim R^4/T$ and the
extensions are bounded. A change
of $R$ by a fixed factor costs only a fixed constant by covering.

Lemma~\ref{lem:tree} and \eqref{scaling} give
\begin{align}
 \norm{\opE g}_{L^p(d\mu)}&\lesssim_\beta C_R T^{-\beta}\norm g_2,
     \label{linearR}\\
 \left\|\max_\omega|\opE(\chi_\omega g)|\right\|_{L^p(d\mu)}
       &\lesssim_\beta C_R\theta^{\sigma_0}T^{-\beta}\norm g_2 .\label{capR}
\end{align}
In \eqref{capR} the smooth cutoffs of size $\theta$ have bounded
overlap and uniformly bounded magnitude. Indeed, for \eqref{linearR}
take the maximum in $\ell^p$ at each scale and sum
$\theta^{1/30}(1+\theta T)^{-\beta}\le T^{-\beta}\theta^{\sigma_0}$.
Then use \eqref{linearR} with parameter $\max(1,\theta T)$ on
the rescaled caps for \eqref{capR}. A fixed enlargement of the
frequency region costs a constant by scaling. For a unit cube at
distance $l$ from the origin the first estimate holds with a fixed
polynomial loss in $1+l$. The Galilean shear enlarges a ball of
radius $r$ to a set covered by $O((1+l)^4)$ balls of that radius,
both for \eqref{admiss} and for the domain of integration.

Assume $C_R$ is larger than a fixed constant, to be chosen, and
choose a pair of near maximizers with $\norm{g_i}_2\le1$. Write
\begin{equation}\label{prob}
 G=\mathcal B(\opE g_1,\opE g_2),\qquad
 A_0=\norm G_{L^p(d\mu)}\ge\tfrac12 C_R T^{-\beta},\qquad
 \dd\sigma=A_0^{-p}G^p\dd\mu .
\end{equation}
Here $\sigma$ is a probability measure. For this section choose
\[
 a=100,\qquad b=10^5,\qquad
 D_0=\lceil 100(b+1)/\sigma_0\rceil,\qquad L_0=40D_0+2 .
\]
We take $M$ sufficiently large in terms of $\beta$ only.
In particular $M$ does not depend on $T$ or $R$.

\begin{lemma}\label{lem:orth}
Let $X_i\subset B_i=B(z_i,r_i)$ be disjoint sets with $r_i\ge1$
and $m_i=\sigma(X_i)\ge M^{-b}$. Suppose that for $j>i$,
$\dist(B_i,X_j)\ge(M^{D_0}-1)r_i$. Then
\begin{equation}\label{orth}
 \sum_i m_i^{2/p}\lesssim_\beta 1 .
\end{equation}
\end{lemma}
\begin{proof}
Let $\chi$ be a real smooth frequency cutoff equal to one on the
original cube, and put
\[
 a_i=\frac{\ind_{X_i}G^{p-1}\exp(i\arg\opE g_1)}
               {(A_0^pm_i)^{1/p'}},\qquad
 v_i=\chi\opE^*(a_i\mu).
\]
Then $\norm{a_i}_{L^{p'}(d\mu)}=1$,
$|\langle g_1,v_i\rangle|\ge A_0 m_i^{1/p}$, and
$\norm{v_i}_2\lesssim_\beta C_R T^{-\beta}$ by \eqref{linearR}.

The pairing has the required lower bound because
$G\le|\opE g_1|$ and
\[
 \frac{\int_{X_i}G^p\dd\mu}{(A_0^pm_i)^{1/p'}}
 =(A_0^pm_i)^{1/p}=A_0m_i^{1/p}.
\]
It is therefore enough to bound the Gram matrix of the normalized
vectors $v_i/A_0$.

For $z\in X_j$, $j>i$, let $r=\dist(z,B_i)$ and
$\theta=M^{-D_0/10}$. Consider the kernel with phase
$(x-y)\cdot\xi-(t-s)|\xi|^2$ for $(y,s)\in B_i$.
If $|t-(z_i)_t|$ is smaller than a sufficiently small multiple of $r$,
the frequency gradient has size $\gtrsim r$ throughout $\supp\chi$.
Otherwise the stationary points $(x-y)/(2(t-s))$ near that support
lie in a ball of radius $O(r_i/r)$ about the one computed at $z_i$.
Choose a smooth cutoff from a bounded-overlap grid of $\theta$-caps
equal to one on a $\theta$-neighbourhood of these points. The choice
may depend on $z$, but is made for all $(y,s)\in B_i$ at once.
The near part of $\opE(\chi v_i)(z)$ is dominated by the maximum
in \eqref{capR} applied to $\chi v_i$ and therefore has
$L^p(X_j,d\mu)$ norm at most
$C_\beta C_R^2 T^{-2\beta}\theta^{\sigma_0}$.

The essential point here is that although the cap can vary with
$z$, the data $\chi v_i$ do not. If $|t-s|\gtrsim r$, the difference
between the stationary point computed at $(y,s)$ and at the ball
centre is bounded by $Cr_i/r$, by subtraction of the two ratios.
Thus the same cap handles the full integral defining $v_i$ at
that observation point. The first term of the Gram bound follows
from the $L^p$ estimate for the maximum over caps.

On the complement, integration by parts $N$ times gives a kernel
bound $C_N\theta^{-2N}r^{-N}$. Use here the second bound in
\eqref{admiss} on a covering by unit balls, so that
$\mu(B_s)\lesssim s^4/T$ for $s\ge1$. Thus
$\norm{a_i}_{L^1(d\mu)}\lesssim r_i^{4/p} T^{-1/p}$.
Summing over annuli about $B_i$ bounds the far part in $L^p(X_j,d\mu)$
by
\[
 C_N T^{-2/p}\theta^{-2N}r_i^{4/p}(M^{D_0}r_i)^{4/p-N}
 \lesssim_N T^{-2/p}M^{-D_0(4N/5-4/p)}
\]
for $N\ge 10$. By duality against $a_j$, division by $A_0^2$ gives
\[
 \frac{|\langle v_i,v_j\rangle|}{A_0^2}
 \lesssim_\beta M^{-D_0\sigma_0/10}+M^{-2D_0}.
\]
The diagonal of the Gram matrix of $v_i/A_0$ is bounded by
$C_\beta$, and there are at most $M^b$ sets. Schur's test followed
by Bessel's inequality proves \eqref{orth}.

In more detail, the sum of the off-diagonal absolute values in
any row is at most
\[
 C_\beta M^b(M^{-D_0\sigma_0/10}+M^{-2D_0}),
\]
which is bounded by the choice of $D_0$. The analysis operator
$g\mapsto(\langle g,v_i/A_0\rangle)_i$ has uniformly bounded
norm from $L^2$ to $\ell^2$. Apply it to $g_1$ and use the lower
bound on its pairings.
\end{proof}

\begin{lemma}\label{lem:ball}
If $C_R$ is sufficiently large in terms of $\beta,M$, there are
a ball $B$ of radius $H^2$ and $Y\subset B$ such that
\begin{equation}\label{ball}
 \sigma(Y)\ge M^{-a},\qquad
 \sup_z\sigma(Y\cap B(z,M^{-L_0}H^2))\le M^{-b}.
\end{equation}
We may require $H$ to exceed any prescribed constant depending
on $\beta,M$ by increasing the lower bound for $C_R$.
\end{lemma}
\begin{proof}
For each fixed $s\ge1$,
$\sigma(B_s)\lesssim C_R^{-p}s^4 T^{p\beta-1}$ by
\eqref{prob} and the uniform bound for $G$. Hence all balls of
a prescribed bounded radius have mass less than $M^{-b}$ if
$C_R$ is large. Start with the whole support and at each step
restrict $\sigma$ to the set $\Omega$ left over. If the remaining
mass is less than $M^{-b}$ stop. Otherwise choose a ball of least
radius $r_0$ carrying mass at least $M^{-b}$ for the restricted
measure. This is possible by compactness and absolute continuity.

Dilate concentrically by $M^{D_0}$ at each step. Write $m$ for the
current mass and $m'$ for the next mass, always in $\Omega$.
If $m\ge M^{-a}$ we have \eqref{ball} with $Y=\Omega\cap B$,
provided there were at most forty dilations, by the minimality
of $r_0$. While $m<M^{-a}$ continue if $m'\ge m^{4/5}$. Forty
such increases suffice since $b(4/5)^{40}<a$.

More precisely an iteration with $m_0\ge M^{-b}$ gives
$m_j\ge M^{-b(4/5)^j}$. The final radius is at most
$M^{40D_0}r_0$, so $M^{-L_0}$ times that radius is less than
$r_0$. Minimality of $r_0$ gives the required small-ball bound
on the set remaining at the start of this iteration. In the other case
record $X_i=\Omega\cap B_i$ for the current ball and delete its
dilate from $\Omega$. Restart with the remaining set. For $j>i$
it is $X_j$ that stays outside the deleted dilate, even if $B_j$
meets $B_i$. Thus the hypothesis of Lemma~\ref{lem:orth} holds.
If the process ends without \eqref{ball}, then
\[
 1-M^{-b}\le\sum_i m_i^{4/5}
 \le M^{-a/15}\sum_i m_i^{11/15}
 \lesssim_\beta M^{-a/15},
\]
a contradiction for our choice of $M$.
\end{proof}

\section{From packets to the global estimate}\label{sec:finish}

The previous localization has been made for exact solutions.
The polynomial partition is most conveniently performed on compact
packet sums, since the sets of packets can then be restricted to
cells and wall balls. We need bounds in both directions of this
change of representation, with the energy and the restricted
constant explicitly accounted for.

\subsection{Localization for exact extensions}
We give both directions of the localization used in the proof.
If $F$ is any packet sum \eqref{packets}, including an arbitrary
subfamily, then
\begin{equation}\label{transferlin}
 \norm F_{L^p(d\mu)}\lesssim_\beta C_R T^{-\beta}\sqrt{e(F)}
\end{equation}
for $\mu$ as above. Indeed Fourier inversion of a profile, with
constant factors absorbed in the transform, gives
\[
 \psi_\ell(y,s)=\iint e^{i(y\cdot\eta+s(\omega-|\eta|^2))}
  \widehat\psi_\ell(\eta,\omega-|\eta|^2)\dd\eta\dd\omega .
\]
Split $\eta$ by smooth translates of a unit partition indexed by
$k\in\Z^3$. The change $\xi=\xi_\ell+\eta/H$ gives
\[
 F=\sum_k\int e^{it\omega/H^2}\opE g_{k,\omega}\dd\omega ,
\quad
 g_{k,\omega}(\xi)=H^{3/2}\sum_\ell c_\ell
 e^{-ib_\ell\cdot(\xi-\xi_\ell)}
 A_{\ell,k,\omega}(H(\xi-\xi_\ell)),
\]
where $A_{\ell,k,\omega}(\eta)$ is the cut-off transform in the
preceding display.

The phase identity used here, in the packet coordinates, is
\[
 \begin{split}
 &x\cdot\xi_\ell-t|\xi_\ell|^2
 +\frac{x-b_\ell-2t\xi_\ell}{H}\cdot\eta
 +\frac{t}{H^2}(\omega-|\eta|^2)\\
 &\hspace{20mm}=x\cdot(\xi_\ell+\eta/H)
 -t|\xi_\ell+\eta/H|^2-b_\ell\cdot\eta/H+t\omega/H^2 .
 \end{split}
\]
Thus the two fields are related by an exact formula on the domain
of the representation, and no error in the \Sch{} phase is
introduced. The prefactor $H^{3/2}$ in the data comes from
$H^{-3/2}\dd\eta=H^{3/2}\dd\xi$. For any fixed large $N'$ its needed derivatives
are $O_{N'}(\br k^{-N'}\br\omega^{-N'})$ with sufficiently many
profile derivatives, since $|\omega|\le|\omega-|\eta|^2|+|\eta|^2$.
In the squared norm of $g_{k,\omega}$ only pairs with
$H|\xi_\ell-\xi_j|\lesssim1$ contribute. Integration by parts in
$\eta$ gains $(1+|b_\ell-b_j|/H)^{-6}$. Bounded multiplicity and
Schur's test give
\[
 \int\norm{g_{k,\omega}}_2\dd\omega
      \lesssim_{N'}\br k^{-N'}\sqrt{e(F)}.
\]
Use \eqref{linearR} on the translated frequency cube as explained
after that estimate and sum in $k$. This proves \eqref{transferlin}.

Conversely, on $|t|\le H^2$ we have, for any fixed large $N'$,
\begin{equation}\label{exactpkt}
 \opE g=\sum_{k\in\Z^3}\br k^{-N'} F_k,\qquad
 e(F_k)\le C_{N'}\norm g_2^2 .
\end{equation}
To see this, partition the frequency cube smoothly into cubes of
side $1/H$, centred at $\xi_\theta$. On a fixed larger cube in
$\eta=H(\xi-\xi_\theta)$ expand the rescaled data, normalized by
$H^{-3/2}$, in a Fourier series. Multiply by a fixed smooth cutoff
equal to one on the support. Parseval gives total squared coefficient
sum $O(\norm g_2^2)$. Each term after extension is an $H$-packet
centred at a spatial lattice translate of spacing comparable to $H$.
Its profile is the extension of the fixed cutoff in $(y,s)$ with
$|s|\le1$, hence rapidly decreasing in $y$ together with all the
required derivatives. Insert a fixed time cutoff and partition $y$
into translates by $k\in\Z^3$ of a compactly supported bump. Moving
the spatial centre by $Hk$ gives \eqref{exactpkt}. The centres
$\xi_\theta$ lie within $C/H$ of $\supp g$. Finite partial sums
suffice by Parseval and \eqref{transferlin}, or by uniform convergence
on compact sets after frequency approximation. Translation of the
space-time ball only modulates the data.

\subsection{Partitioning the selected ball}
\begin{proof}[Proof of Theorem~\ref{th:sep}]
We may suppose that $C_R$ is arbitrarily large in terms of the fixed
parameters. Take the ball in Lemma~\ref{lem:ball}, recenter it, and put
$\rho=M^{-L_0}H^2$. Require $H$ so large that $\rho\gg H$ and the
frequency separation in \eqref{exactpkt} is preserved up to a factor
two. Apply \eqref{exactpkt} to both waves with $|k|\le M$.
The tails have $L^p(d\mu)$ norm at most
$C_{\beta,N'}M^{3-N'}A_0$ by \eqref{transferlin}. Fix $N'$ sufficiently
large, then $M$ sufficiently large. The subset of $Y$ where a tail
exceeds $G/2$ has $\sigma$-mass $o(M^{-a})$. The same holds for
errors of finite approximation. There are $O(M^6)$ pairs of remaining
sums. Selecting a pair and normalizing its energies, we find
$Y'\subset Y$ and compact packet sums $F_i$ with
\begin{equation}\label{selected}
 \sigma(Y')\ge cM^{-106},\qquad
 |F_i|\ge c M^{-3}G\ \text{on }Y',\qquad e(F_i)\le1.
\end{equation}
All constants in this display can be fixed before $M$.

For the selection, after removing the tails each family is
represented by $O(M^3)$ terms. Since its extension is at least
$G$ in modulus, some retained field is at least $cM^{-3}G$.
There are at most $C M^6$ possibilities for the two labels.
Selecting one pair from a set of mass comparable to $M^{-100}$
gives $\sigma(Y')\gtrsim M^{-106}$. The packet energies are
controlled by \eqref{exactpkt}. Dividing by a fixed bound for
their square roots only changes the constant in the threshold.

Apply Lemma~\ref{lem:projected} to $\ind_{Y'}\dd\sigma$ with
$\pi$ the identity and degree $d=\lceil M^{3000}\rceil$.
For each sign cell off the wall retain the packets meeting this
part of the cell. Their combined energy $e_j$ satisfies
$\sum_j e_j\lesssim d$.
Cells with $e_j>C'd^{-3}$ have total mass at most $\sigma(Y')/10$
for sufficiently large $C'$, by the partition bound. On the other
cells \eqref{transferlin} and \eqref{selected} give total mass at most
\begin{equation}\label{globalcell}
 C_\beta M^{3p}\sum_j e_j^{p/2}
 \lesssim_\beta M^{3p}d^{4-3p/2}
 = O_\beta(M^{3p-3000/11}).
\end{equation}
Here the normalization by $A_0^p$ cancels $C_R^p T^{-p\beta}$.

The power of $d$ is obtained by bounding
$\sum_j e_j^{p/2}$ by
$(C'd^{-3})^{p/2-1}\sum_j e_j\lesssim d^{4-3p/2}=d^{-1/11}$.
The latter exponent is negative at $p=30/11$. Thus polynomial
partitioning in four dimensions yields a cellular saving even
at the limiting spatial exponent.
The last bound is $o(M^{-106})$.

Cover the wall in the ball by $O(M^{4L_0})$ balls $B_j$ of radius
$\rho$ with bounded overlap. Retain the packets meeting each ball
and use the transverse and tangential sums of
Lemma~\ref{lem:projected} for both waves. With $e_j^{\rm tr}$ the
combined transverse energy in $B_j$, \eqref{eq:projectedcount}
gives $\sum_j e_j^{\rm tr}\lesssim d^4$.
Where either transverse sum has size at least $cM^{-3}G/2$, the
mass in $Y'\cap B_j$ is bounded by
\[
 \min\{M^{-b},C_\beta M^{3p}(e_j^{\rm tr})^{p/2}\}.
\]
The first bound is \eqref{ball}. Taking powers $1-2/p$ and $2/p$
respectively and summing gives at most
\begin{equation}\label{globaltrans}
 C_\beta M^{-b(1-2/p)+6}d^4=o(M^{-106}).
\end{equation}
Indeed $1-2/p=4/15$.

For the displayed estimate, use
$\min(a,b)\le a^{1-2/p}b^{2/p}$.
In the second factor $(M^{3p})^{2/p}=M^6$ and the energy
appears to power one, so the bound $\sum_j e_j^{\rm tr}\lesssim
d^4$ applies. The exponent of $M$ is at most
$-10^5(4/15)+6+12000$, which is much less than $-106$.

\subsection{Tangential contributions}
At each remaining point $z$ of the wall both tangential sums are
at least $cM^{-3}G/2$ in modulus. At every point of every smooth
factor within $C_2 H$ of $z$, all incident tangential tubes make
angle $O(H/\rho)$ with the corresponding tangent space. Here
$C_2$ is a sufficiently large multiple of the wall width and
$C_1>C_*+C_2$. Such points belong to $2B_j$ when $H$ is large.
The spatial part of each unit normal is bounded below by a positive
constant, by the bounded velocities and existence of a nonzero
summand. If two of the spatial unit normal directions differ by
a fixed small angle up to sign, the two affine frequency conditions
place all incident frequencies within $O(H/\rho)$ of a line.
This is Definition~\ref{def:tangent}(i).

Otherwise all spatial normals in this neighbourhood lie, up to sign,
in a fixed small cone about a vector $e$ from a finite net. Choose a
factor having a point within the wall width of $z$. Near that point
the factor is a graph along $(e,0)$ with bounded gradient, since its
unit normal has component along $(e,0)$ bounded below. Continue its
graph along the straight segment to the projection of $z$. The
length of the lift is at most a fixed multiple of $H$, so for the
chosen $C_2$ it stays in the neighbourhood. Continuation follows by
closedness and the implicit function theorem at a limiting point.
This gives an anchor within $C_*H$ of $z$, taking $C_*$ large at
the outset compared with the support and wall widths.

In this continuation the projection is along $(e,0)$, so the
time coordinate of the endpoint is exactly that of $z$.
The normal and slope bounds persist on the entire lifted segment
as long as it remains in the enlarged neighbourhood. Choosing
that neighbourhood large enough in terms of the fixed wall width
ensures this from the bound on the length of the segment. The
incident packets at $z$ consequently satisfy \eqref{tangent}
at this common anchor. Thus (ii)
holds after division according to the factor and the net direction.
The number of pieces is $O(1+d)$. In both cases we can use
$E=C H^2/\rho=C M^{L_0}$.

Proposition~\ref{prop:tangent} in each ball, \eqref{selected}, and
the number of balls and pieces show that the remaining
$\sigma$-mass is bounded by
\[
 C_\beta M^{C_\beta} A_0^{-p} T^{-p/25}
 \lesssim_\beta M^{C_\beta} C_R^{-p}T^{-p(1/25-\beta)} .
\]
Since $\beta<1/30<1/25$ and $M$ is fixed independently of $R,T$,
this is smaller than $cM^{-106}/4$ if $C_R$ is large enough.
Together with \eqref{globalcell} and \eqref{globaltrans} this
contradicts \eqref{selected}. We have proved a bound for $C_R$
depending only on $\beta$ and the fixed geometric parameters.
Letting $R$ tend to infinity proves \eqref{sep} for measures with
densities. For a general positive Borel measure $\mu$ satisfying
\eqref{admiss}, convolve $\mu$ with a smooth, compactly supported
approximate identity of nonnegative functions of integral one.
Averaging over translates preserves both bounds in \eqref{admiss}.
Since $G$ is continuous, the integrals of $\eta G^p$ against the
regularized measures converge to the integral against $\mu$ for
every continuous compactly supported $0\le\eta\le1$. Taking
$\eta\uparrow1$ proves Theorem~\ref{th:sep}.
\end{proof}

\section{The corner estimate}\label{sec:limit}

In this section all occurrences of $\sigma$ refer to the probability
measure constructed from the original separated pair. Later we retain
subsets for which a single wave still dominates that pair's minimum.
Keeping the original measure fixed is necessary for applying the
fine-radius exclusion to those subsets.
We now prove a strict improvement for separated waves. The linear
cap estimate alone cannot give this improvement. We use the
factor $L^{-c'}$ in Corollary~\ref{cor:restricted} to show that a
tangential wave at a sufficiently large scale has little mass
in any short time interval. We use two different radii for the wall decomposition.
At the finer radius the original pair rules out dispersed mass.
At the coarser radius this excludes tangency even for a single wave.
We can then follow one wave through successive partitions.

\subsection{A short time estimate}
Write $\alpha=1/30$ and $h=p/2=15/11$. For one family the
tangency hypotheses will mean the same geometric conditions on
all incident packets of that family.
\begin{lemma}\label{lem:shortcorner}
Suppose $H\ge T^{11/10}$ and $F$ is an $H$-packet sum satisfying
one of the tangency hypotheses on $X\subset B_{H^2}$, in coordinates
centred at the ball. If $J$ is a time interval of length at most
$fH^2$, $0<f\le1$, then for globally admissible $\mu$,
\begin{equation}\label{shortcorner}
 \|F\|_{L^p(X\cap\{t\in J\},d\mu)}
 \lesssim (1+d+E)^C T^{-\alpha}
 (f^\gamma+T^{-\gamma/10})\sqrt{e(F)}
\end{equation}
for some absolute $\gamma>0$.
\end{lemma}
\begin{proof}
First consider a separated tangential pair of energy at most one per family at scale $S$,
with parameter $U$ in \eqref{localmu}, on a box of side $O(S^2)$.
On a time interval $J_S$ of length $f S^2$ we have
\[
 \int_{\{t\in J_S\}} W_i\dd\nu\lesssim(f+S^{-1})S^4.
\]
Indeed, the relevant portion of a moving tube can be covered by
$O(1+fS)$ balls of radius $S$, each of mass at most $S^3$.
Summing the translates with the decaying weights in \eqref{weight}
gives the asserted estimate. On each level set of measure $A$
in the time interval we thus have
\[
 L^{-1}\le Aa_i/S^4\lesssim f+S^{-1}.
\]
In Corollary~\ref{cor:restricted} bound one factor $L^{-c'/2}$
by $C(f+S^{-1})^{c'/2}$ and sum the level sets with the remaining
factor $L^{-c'/2}$ as in Section~\ref{sec:planes}. This gives
the separated bound
\[
 C(1+d+E)^C U^{-1/25}(f+S^{-1})^{c'/2}.
\]
This bound holds also across spatial boxes on the same interval,
by the bounded reuse of packets as in that summation.

Apply Lemma~\ref{lem:tree} to $F$ down to side comparable to $H^{-1}$.
For a pair at side $\theta$, the change \eqref{scaling} gives
$S\sim\theta H$, $U\sim\max(1,\theta T)$ and the same relative
time length. Fixed factors in the scaling are harmless. In particular
the rescaled set may extend across many spatial boxes, which is why
we used the preceding spatial summation. The tangency hypotheses
are inherited as noted after Definition~\ref{def:tangent}.
Taking the maximum in $\ell^p$ and summing the local energies
at each scale gives, apart from the polynomial and energy factors,
\[
 \sum_{\theta\gtrsim H^{-1}}\theta^\alpha
 \max(1,\theta T)^{-1/25}
 \big(f^\gamma+(\theta H)^{-\gamma}\big)
 \lesssim T^{-\alpha}\big(f^\gamma+(T/H)^\gamma\big)
\]
for $0<\gamma<\min(c'/2,\alpha)$.

For clarity put $z'=\theta T$ in this scale sum. The terms with
$f^\gamma$ have an overall factor $T^{-\alpha}f^\gamma$ and
a kernel $(z')^\alpha\max(1,z')^{-1/25}$.
For the other terms the corresponding factors are
$T^{-\alpha}(T/H)^\gamma$ and
$(z')^{\alpha-\gamma}\max(1,z')^{-1/25}$.
The powers at zero are positive and those at infinity are negative,
since $\alpha<1/25$. Both dyadic sums are uniformly bounded.
The terminal term is $O(H^{-\alpha})$ by \eqref{single} and
\eqref{crude}. Since $T/H\le T^{-1/10}$ this proves the lemma.
\end{proof}

\subsection{Normalization and exclusion of dispersed mass}
Throughout the following three subsections we argue by contradiction. We may take $T$ arbitrarily large, data of norm at most one and
a compactly supported measure with density. Suppose
\[
 A=\|G\|_{L^p(d\mu)}\ge T^{-\alpha-\tau},\qquad
 G=\mathcal B(\opE g_1,\opE g_2),\qquad
 \dd\sigma=A^{-p}G^p\dd\mu .
\]
The small positive parameters will be specified below. For any
$v>0$, taking $\tau<v/(4p)$ and using Theorem~\ref{th:sep} with
$\beta$ sufficiently close to $\alpha$, the tree summation
\eqref{linearR} and packet transfer \eqref{transferlin} give
\begin{equation}\label{budgetcorner}
 A^{-p}\int |F|^p\dd\mu\le T^v e^h .
\end{equation}
Here $F$ may be any packet sum of energy $e$ with the fixed profile
bounds, or an exact extension with squared data norm $e$, in a fixed
enlargement of the frequency cube. For translated cubes there is an
additional fixed polynomial in the translation. All implicit constants
can be absorbed by initially using a smaller exponent in this argument.

Specifically the preceding global bounds give
$A^{-p}\norm F_{L^p(d\mu)}^p\lesssim_\beta
T^{p(\alpha+\tau-\beta)}e^h$ for the fixed frequency region.
Choose $\alpha-\beta<v/(4p)$ and $\tau<v/(4p)$, and take $T$
large in terms of the resulting constant. This proves
\eqref{budgetcorner} with exponent $v$.
By \eqref{taoweight} with $r=301/100$ and H\"older,
\begin{equation}\label{tinycorner}
 \sigma(B_{T^{11/5}})\lesssim
 T^{p(\alpha+\tau-1/r)+(33/5)(1-p/r)}\le T^{-1/10}
\end{equation}
for small $\tau$ and large $T$. The ball has mass at most
$T^{33/5}$ by the large-ball growth.
H\"older between the $r$-norm of the original minimum and this
mass gives
$\sigma(B)\lesssim A^{-p}T^{-p/r}(T^{33/5})^{1-p/r}$.
At $\tau=0$ the exponent equals $-3232/16555<-0.19$.
This small-ball estimate concerns the original pair, regardless
of the wave retained in the later iteration.

We use Lemma~\ref{lem:projected} with $\pi$ the identity for both
one and two families. For a ball of radius $H^2$, a partition of
degree $d$, and wall balls of radius $H^2 T^{-l}\gg H$, the
transverse energies sum to $O(d^4 e)$.
On each ball the tangential sum, wherever nonzero on the wall,
satisfies the tangency hypotheses on $O(1+d)$ pieces with
$E=O(T^l)$. Indeed the normal and graph argument there only requires
one nonzero summand. With two sums use their union wherever both
are nonzero. The cell energy sum is $O(de)$, and each sign cell
off the wall has at most $C d^{-4}$ times the mass being partitioned.

\begin{lemma}\label{lem:nodisp}
There exist constants $0<w\ll l<1/10$ such that, for $v,\tau$
sufficiently small, no $Y\subset B_{H^2}$ with $H\ge T^{11/10}$
satisfies
\[
 \sigma(Y)\ge T^{-w},\qquad
 \sup_z\sigma(Y\cap B(z,H^2T^{-l}))\le T^{-10000w}.
\]
We can require $10000w<p\gamma l/4$.
\end{lemma}
\begin{proof}
Fix $l$ small, then $w$ sufficiently small compared with $l$.
Use \eqref{exactpkt} on the two original waves keeping $|k|\le T^w$.
By \eqref{budgetcorner} and rapid decay the omitted tails exceed
$G/2$ on a set of $\sigma$-mass $o(T^{-w})$, taking $v<w$.
Finite approximations can be made with the same error.
Selecting a pair as in \eqref{selected} gives mass $\gtrsim T^{-7w}$
on which both packet sums of bounded energy exceed $cT^{-3w}G$
in modulus. Use $d=\lceil T^{300w}\rceil$. As in \eqref{globalcell},
discard cells with energy above $C'd^{-3}$ at a cost of at most
one tenth of the selected mass. The remaining off-wall mass is
\[
 \lesssim T^{3pw+v}d^{4-3h}=o(T^{-7w}).
\]

Since $4-3h=-1/11$ and $d\sim T^{300w}$, the exponent is
$3pw+v-300w/11=-210w/11+v<-7w$ if $v$ is small relative to
$w$.
Use the wall balls with exponent $l$. As in \eqref{globaltrans},
the mass where either transverse sum reaches half the threshold is
\[
 \lesssim T^{-10000w(1-1/h)+6w+v/h}d^4 .
\]
This too is $o(T^{-7w})$.

The exponent here after insertion of $d^4$ is
$-10000w(4/15)+6w+1200w+v/h$, again less than $-7w$.
For the tangential term below the fixed gain is
$1/25-\alpha=1/150$. The polynomial dependence of the tangential
bound and the number of wall balls and pieces are absorbed into
$T^{C(l+300w)}$. Proposition~\ref{prop:tangent} therefore bounds
the remaining mass by
\[
 C T^{C(l+300w)+3pw-p(1/25-\alpha-\tau)}=o(T^{-7w})
\]
by the order of choice, including the cost of all balls and pieces.
This is impossible.
\end{proof}

\subsection{Localization over a long range of radii}
Fix $u>0$ sufficiently small compared with $w$, and $v<u/100$.
There is a ball $B$ of radius $R_0$ and $X\subset B$ with
\begin{equation}\label{longcorner}
 \sigma(X)\ge T^{-u/4},\qquad
 \sup_z\sigma(X\cap B(z,T^{-601}R_0))\le T^{-10000u}.
\end{equation}
To see this, repeat the deletion argument of Lemma~\ref{lem:ball}
with starting mass $T^{-10000u}$, target $T^{-u/4}$ and dilation
$T^{10}$. Sixty increases $m'\ge m^{4/5}$ suffice since
$10000(4/5)^{60}<1/4$. The initial radii exceed one by
\eqref{tinycorner}. For clarity, the orthogonality estimate used
for the recorded sets is now
\[
 \sum_i m_i^{1/h}\lesssim T^{2v/p}.
\]
In the proof of Lemma~\ref{lem:orth} use the same dual vectors
(with $A$ replacing $A_0$). Their norms are $O(AT^{v/p})$
by \eqref{budgetcorner}. Use stationary caps of side $T^{-2}$.
By rescaling and the global linear estimate at parameter one, the
maximum of extensions of these caps has operator norm
$O(T^{-2\alpha})$ from $L^2$ to $L^p(d\mu)$, using bounded overlap.
Thus the normalized off-diagonal inner products are
$O(T^{-\alpha+\tau+v/p}+T^{-2})$, the second term by the same
integration by parts with distance at least $(T^{10}-1)r_i$
and derivative cost $T^{4N}$. There are at most $T^{10000u}$
terms per row, so Schur's test gives the asserted estimate if
$10000u<\alpha/2$. Failure of selection would imply
\[
 1-T^{-10000u}\lesssim T^{-u/60+2v/p},
\]
a contradiction. This proves \eqref{longcorner}.

In the deletion argument the power difference is
$4/5-1/h=1/15$. For recorded sets of mass below $T^{-u/4}$,
one has $m_i^{4/5}\le T^{-u/60}m_i^{1/h}$. The Gram bound
therefore makes the sum of the removed masses smaller than
$T^{-u/60+2v/p}$ up to a constant, and this tends to zero by
$v<u/100$. The proof of the small-ball assertion is the same
minimal-radius argument as in Lemma~\ref{lem:ball}: after at most
sixty dilations the radius is at most $T^{600}$ times the
starting radius.

\subsection{Iteration of cells and wall balls}
We use the exponent $\varsigma=27/20$. The inequalities
$4/3<\varsigma<h$ serve two purposes. In a cell, the gain from
energy of order $d_1^{-3}$ outweighs the cost of retaining mass
of order $d_1^{-4}$. On the other hand, \eqref{budgetcorner}
will bound the energy from below throughout the iteration.

\smallskip\noindent
\emph{Order of the parameters.}
Fix a profile order $N_0$ sufficient for
Proposition~\ref{prop:tangent}, Corollary~\ref{cor:restricted}
and \eqref{transferlin}. Fix the constants in \eqref{shortcorner}
and in the proof of Lemma~\ref{lem:nodisp} for these profile
bounds. With $C$ dominating the fixed exponents there, choose
$0<l<1/10$ and then $w>0$ so small that
\[
 C(l+300w)+3pw-p(1/25-\alpha)<-8w,\qquad
 10000w<p\gamma l/4 .
\]
This is possible since $1/25-\alpha=1/150$. Choose the coarse
exponent $0<b<l$ and the number of decreases $K$ by
\[
 4b<w/4,\qquad Cpb<p\gamma l/4,\qquad K=\lceil601/b\rceil .
\]
Next choose $u,\eta,v,\tau>0$, in this order, with
\[
 10000u<\min(w/10,\alpha/2),\quad
 \eta<\frac{u}{1000(K+1)},\quad v<\frac{u}{100},\quad
 \tau<\min\{v/(4p),u/100\}.
\]
In particular the first strict inequality above still holds with
$-7w$ on the right when $p\tau$ is added on the left.
All thresholds for $T$ may depend on these choices.

\begin{lemma}[Change of representation]\label{lem:conversion}
Use coordinates centred at a ball $B$ of radius $H^2$, with
$H\ge T^{11/10}$. Let $F$ be an exact extension or an $H$-packet
sum of energy $e\le T^{u/\varsigma}$ in the fixed frequency
region. In the latter case assume sufficiently many fixed profile
derivatives. On $B$ one may write
\begin{equation}\label{eq:conversion}
 F=\sum_{|a|\le T^\eta}\omega_a(t) F_a+\mathcal R,\qquad
 |\omega_a(t)|=1,\qquad \norm{\mathcal R}_{L^p(B,d\mu)}\le AT^{-2}.
\end{equation}
Here a maximum norm is used on the index lattice. The $F_a$ are
packet sums for exact $F$, and exact extensions for packet $F$.
There are $O(T^{4\eta})$ terms. For any sufficiently large fixed
$N$, with the derivative order chosen accordingly,
\[
 e(F_a)\le C_N\br a^{-2N}e .
\]
Their packet frequencies or Fourier supports lie within
$C(1+|a|)/H$ of the original frequency set.

If $Z\subset B$ has mass $m=\sigma(Z)\ge T^{-200u}$ and
$|F|\ge G$ on $Z$, a scalar multiple of one $F_a$ dominates
$G$ in modulus on a subset $Z'\subset Z$. Its energy $e'$ and
the retained mass $m'=\sigma(Z')$ satisfy
\begin{equation}\label{eq:conversioncost}
 m'\gtrsim T^{-4\eta}m,\qquad e'\lesssim T^{8\eta}e,\qquad
 \frac{m'}{(e')^\varsigma}\ge T^{-20\eta}\frac{m}{e^\varsigma}.
\end{equation}
\end{lemma}

\begin{proof}
For an exact extension use \eqref{exactpkt} with $a=k\in\Z^3$
and $\omega_k(t)=1$, including $\br k^{-N}$ in the packet
coefficients. In the other direction we discretize the Fourier
inversion in \eqref{transferlin}.
In the packet variables $(y,s')$ take the spatial Fourier transform
of the profile, multiply by $e^{is'|\zeta|^2}$, and expand in a
Fourier series in $s'$ on a fixed interval containing both the time
support and $[-1,1]$ in its interior. Use a smooth partition of
$\zeta$ into translates of a fixed cube by $k\in\Z^3$. The phase
identity in Section~\ref{sec:finish} gives, for $|t|\le H^2$,
\[
 F=\sum_{k\in\Z^3,\,n\in\Z}e^{icnt/H^2}\opE g_{k,n},\qquad
 \norm{g_{k,n}}_2\lesssim_N\br k^{-N}\br n^{-N}\sqrt e.
\]
Indeed, integration by parts in $s'$ produces polynomial factors
in $\zeta$, absorbed by taking further spatial derivatives of the
profile. The same bounds hold after six $\zeta$ derivatives on
the cut-off amplitudes. The Schur estimate in the proof of
\eqref{transferlin} gives the displayed norm. The support bound
follows from $\xi=\xi_\ell+\zeta/H$. Thus for $a=(k,n)$ we have
$F_a=\opE g_{k,n}$ and $\omega_a(t)=e^{icnt/H^2}$.

In both directions Minkowski's inequality and \eqref{budgetcorner}
bound the discarded tail, divided by $A$, by
\[
 C_N T^{v/p+u/(2\varsigma)}
          T^{-\eta(N-C-4)} .
\]
Here $C$ accounts for the polynomial loss on translated frequency
cubes and there are at most four integer indices. With $\eta$
fixed, choose $N$ so that
\[
 \eta(N-C-4)>2+v/p+u/(2\varsigma).
\]
The last bound for the tail is then at most $T^{-2}/2$ for large
$T$. Take the profile order in \eqref{exactpkt} at least $N_0$
and large enough for the reverse expansion with this $N$.
The profiles normalized at this higher order still have $C^{N_0}$
norm at most one, also on passing to a subfamily. Thus the
constants used to choose $l,w$ are unchanged. In the forward
direction we may approximate by finite sums within the remaining
error allowance, without increasing the energies.

By \eqref{eq:conversion} and the definition of $\sigma$, the subset of $Z$ where
$|\mathcal R|>G/2$ has mass at most $2^pT^{-2p}<m/2$. At every
remaining point some $|F_a|\gtrsim T^{-4\eta}G$, since
$|\omega_a(t)|=1$. Fix an index for which this holds on a subset
of mass $\gtrsim T^{-4\eta}m$ and retain $CT^{4\eta}F_a$ there.
In particular in the reverse expansion the retained wave is an
exact extension, with the time factor discarded. This gives the
first two bounds in \eqref{eq:conversioncost}.
The last follows from $4+8\varsigma=74/5<20$ for large $T$.
\end{proof}

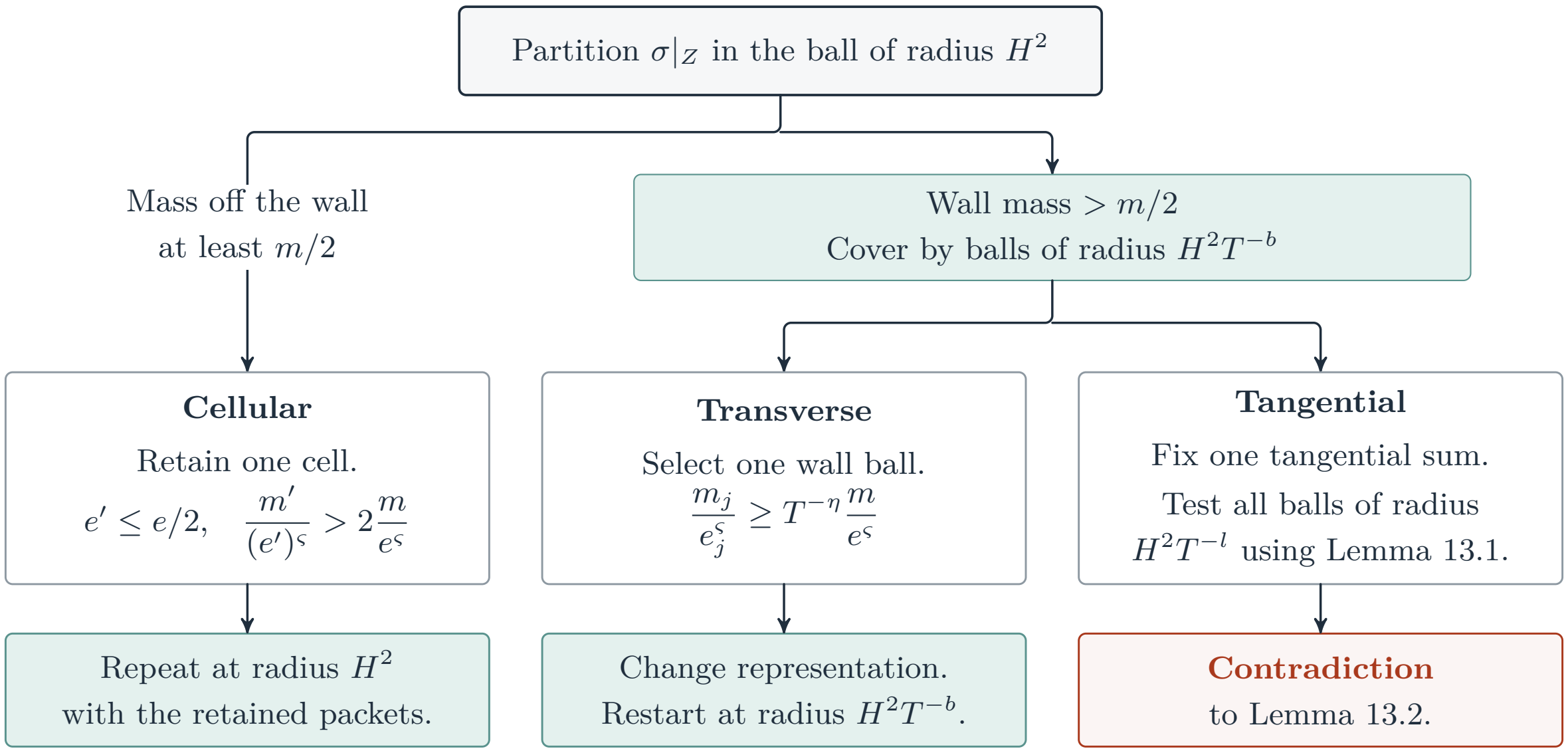
\begin{figure}[!htbp]
\centering
\begin{tikzpicture}[paper diagram,
  branch/.style={draw=figGrey!65,fill=white,rectangle,rounded corners=2pt,
    align=center,minimum width=137pt,minimum height=60pt,line width=.55pt},
  outcome/.style={branch,minimum height=32pt,draw=figTeal!70,fill=figTint},
  route/.style={diagram arrow,rounded corners=2pt}]
  \node[draw=figInk,line width=.7pt,rounded corners=2pt,minimum width=182pt,
    minimum height=25pt,fill=figGrey!5] (root) at (224,190)
    {Partition $\sigma|_Z$ in the ball of radius $H^2$};
  \draw[route] (root.south)--(224,167)--(73,167)--(73,99);
  \node[align=center,fill=white] at (73,140)
    {Mass off the wall\\[2pt]at least $m/2$};
  \draw[route] (224,167)--(301,167)--(301,155);
  \node[draw=figTeal!70,fill=figTint,rounded corners=2pt,
    minimum width=237pt,minimum height=30pt,align=center] (wall) at (301,140)
    {Wall mass $>m/2$\\[2pt]Cover by balls of radius $H^2T^{-b}$};
  \draw[route] (wall.south)--(301,113)--(225,113)--(225,99);
  \draw[route] (301,113)--(377,113)--(377,99);
  \node[branch] (cell) at (73,69)
    {\textbf{Cellular}\\[4pt]Retain one cell.\\[3pt]
     $e'\le e/2$,\quad $\displaystyle\frac{m'}{(e')^\varsigma}>
                           2\frac{m}{e^\varsigma}$};
  \node[branch] (trans) at (225,69)
    {\textbf{Transverse}\\[4pt]Select one wall ball.\\[3pt]
     $\displaystyle\frac{m_j}{e_j^\varsigma}\ge
                   T^{-\eta}\frac{m}{e^\varsigma}$};
  \node[branch] (tan) at (377,69)
    {\textbf{Tangential}\\[4pt]Fix one tangential sum.\\[3pt]
     Test all balls of radius\\[2pt]$H^2T^{-l}$ using Lemma~\ref{lem:shortcorner}.};
  \node[outcome] (same) at (73,9)
    {Repeat at radius $H^2$\\[2pt]with the retained packets.};
  \node[outcome] (smaller) at (225,9)
    {Change representation.\\[2pt]Restart at radius $H^2T^{-b}$.};
  \node[outcome,draw=figRust,fill=figRust!5] (stop) at (377,9)
    {\textcolor{figRust}{\textbf{Contradiction}}\\[2pt]to Lemma~\ref{lem:nodisp}.};
  \draw[diagram arrow] (cell.south)--(same.north);
  \draw[diagram arrow] (trans.south)--(smaller.north);
  \draw[diagram arrow] (tan.south)--(stop.north);
\end{tikzpicture}
\caption{\small One step of the iteration for Theorem~\ref{th:corner}.
The coarse radius $H^2T^{-b}$ determines the wall balls. If the
tangential sums account for mass at least $m/4$, the short-time
estimate forces dispersal at the finer radius $H^2T^{-l}$, with $l>b$.
Lemma~\ref{lem:nodisp} rules this out for the original measure $\sigma$.
The transverse branch then retains a smaller ball.}
\label{fig:iteration}
\end{figure}

Figure~\ref{fig:iteration} summarizes the alternatives in one step of
the proof and the role of the two wall radii.

% Figure 4. The two wall radii in the proof of the corner estimate.

\begin{proof}[Proof of Theorem~\ref{th:corner}]
Throughout the proof $G$ and $\sigma$ are those of the original
pair. All sets are measured in the original space--time variables,
even when a wave is written in translated coordinates.

A step of the iteration retains a subset $Z\subset X$ of mass
$m=\sigma(Z)$ in a ball of radius $H^2$ and a wave $F$ of energy
$e$ with $|F|\ge G$ on $Z$. For an exact extension $e$ denotes the
squared data norm. All scalar multipliers are included in $e$.
Start with $X$ and the ball in \eqref{longcorner}, and take the
first original extension. If $n_c$ changes of representation and
$n_r$ decreases of radius have been made, we maintain
\begin{equation}\label{invariantcorner}
 \frac{m}{e^\varsigma}\ge
 T^{-u/4-(20n_c+n_r)\eta}\ge T^{-u}.
\end{equation}
The initial assertion follows from $\sigma(X)\ge T^{-u/4}$ and
$e\le1$. We stop after $K$ decreases, so that $n_r\le K$ and
$n_c\le2K+1$. In particular $(41K+20)\eta<3u/4$.

Since $m\le1$ and $m\le T^v e^h$ by \eqref{budgetcorner},
\eqref{invariantcorner} implies
\begin{equation}\label{floorcorner}
 e\le T^{u/\varsigma},\qquad
 e\ge T^{-(u+v)/(h-\varsigma)},\qquad
 m\ge T^{-u-\varsigma(u+v)/(h-\varsigma)}\ge T^{-200u}.
\end{equation}
Indeed $h-\varsigma=3/220$, so the exponent in the lower
bound for $m$ is $-100u-99v$, with $v<u/100$.
By \eqref{tinycorner} any ball containing $Z$ has radius greater than $T^{11/5}$.
Consequently $H>T^{11/10}$ whenever a change of representation
is required.

At the start of a radius use Lemma~\ref{lem:conversion} to pass
from the exact extension to a packet sum. Its last inequality
preserves \eqref{invariantcorner} with $n_c$ increased by one.
The total frequency enlargement over the entire argument is
$O((2K+1)T^{\eta-11/10})$, within the fixed enlargement allowed
in \eqref{budgetcorner}.

\smallskip\noindent
\emph{Partition at a fixed radius.}
Fix a sufficiently large integer $d_1$ and apply
Lemma~\ref{lem:projected} with $\pi$ the identity to $\sigma|_Z$.
If at least half the mass lies off the wall, the cells with energy
above $C'd_1^{-3}e$ cost at most a quarter of $m$. Indeed there
are at most $C d_1^4/C'$ such cells, each of mass at most
$C d_1^{-4}m$ off the wall. Fix $C'$ large. Some remaining cell
has mass at least $c d_1^{-4}m$ off the wall and energy at most
$C'd_1^{-3}e$. Retain this subset and only the packets meeting it.
The sum is unchanged there. The ratio in \eqref{invariantcorner}
increases by a factor at least $c(C')^{-\varsigma}d_1^{3\varsigma-4}$.
Since $3\varsigma-4=1/20$, choose $d_1$ once so this factor
exceeds two and the energy is at least halved. Repeat at the same
radius, with the same degree and no change of representation.
The lower energy bound in \eqref{floorcorner} forces the procedure
to reach the wall case after finitely many repetitions.

\smallskip\noindent
\emph{Excluding the tangential alternative.}
Cover the wall in the parent ball by $O(T^{4b})$ balls $B_j$
of radius $H^2T^{-b}$ with bounded overlap, and assign each point
of $Z$ on the wall to the first ball containing it. In each ball
fix the two packet subfamilies given by Lemma~\ref{lem:projected}.
Suppose the tangential sum has modulus at least $G/2$ on assigned
sets of combined mass at least $m/4$. Choose one ball and one of
its $O(1+d_1)$ tangency pieces, obtaining a subset $Y\subset Z$
with $\sigma(Y)\gtrsim T^{-4b}m\ge T^{-w}$, since $4b+200u<w$.

Fix this ball, this piece and its tangential subfamily for the
rest of the argument. For \emph{every} $z$ the time projection
of $B(z,H^2T^{-l})$ has length at most $2H^2T^{-l}$. Apply
Lemma~\ref{lem:shortcorner} to that same subfamily on $Y$ in the
parent coordinates, with only the short time interval varying.
Its energy is at most $e$, its degree is bounded in terms of
$d_1$, and $E\lesssim T^b$. As $l<1/10$, division by $A^p$ gives
\[
 \sigma(Y\cap B(z,H^2T^{-l}))
 \lesssim T^{p\tau+Cpb+hu/\varsigma-p\gamma l}
 \le T^{-10000w}.
\]
Here $10000w$ and $Cpb$ are each less than $p\gamma l/4$, and
$p\tau+hu/\varsigma<p\gamma l/4$. This contradicts
Lemma~\ref{lem:nodisp} applied to $Y$ in the parent ball. The
lemma uses the original separated extensions and the original
measure $\sigma$, which have remained fixed.

\smallskip\noindent
\emph{Decreasing the radius.}
The assigned wall sets where the transverse sum has modulus at
least $G/2$ therefore have combined mass at least $m/4$. Denote
them by $Z_j\subset Z\cap B_j$, write $m_j=\sigma(Z_j)$, and let
$e_j$ be the energy of twice the corresponding transverse sum.
By \eqref{eq:projectedcount}, $\sum_j e_j\le C_{d_1}e$. Since
$\sum_j e_j^\varsigma\le(\sum_j e_j)^\varsigma$, some index with
$m_j>0$ satisfies
\[
 \frac{m_j}{e_j^\varsigma}\ge
 \frac{1}{4C_{d_1}^\varsigma}\frac{m}{e^\varsigma}
 \ge T^{-\eta}\frac{m}{e^\varsigma}.
\]
Charge this loss to one decrease of radius. The doubled packet
sum dominates $G$ on $Z_j$, so \eqref{floorcorner} already holds
for $m_j,e_j$. On $Z_j$ apply Lemma~\ref{lem:conversion} in the
\emph{parent} coordinates, increasing $n_c$ by one. Retain the
subset $Z'\subset Z_j$ supplied by the lemma. Only now recenter
the selected exact extension at the centre of $B_j$, which merely
modulates its data. The new radius is $H^2T^{-b}$.

This proves \eqref{invariantcorner} inductively. There is at most
one forward and one reverse change for each decrease, and at most
one additional forward change. The retained sets are nested in
$X$ even if the covering balls are not nested. After $K$ decreases
the radius is at most $T^{-601}R_0$, whereas the retained mass is
at least $T^{-200u}$. This contradicts \eqref{longcorner}.

This proves Theorem~\ref{th:corner} for large $T$ and compactly
supported densities. The bounded range follows from
Theorem~\ref{th:sep}, and restriction to compact sets followed by
the mollification and limiting argument at the end of
Section~\ref{sec:finish} removes the measure restrictions.
\end{proof}

\subsection{Conclusion of the proof and consequences}
\begin{proof}[Conclusion of Theorem~\ref{th:main} at the corner]
Take $P=30/11$, $Q=30$ and $b(T)=T^{-\alpha-\tau}$ in
Lemma~\ref{lem:mixed}. The kernel is $2^{l/30}$ for $l<0$ and
$2^{-l\tau}$ for $l\ge0$. Both geometric tails remain summable
to the power $1-2/P=4/15$. This gives \eqref{endpoint}, since
$3/2-3/P-2/Q=1/3$.
\end{proof}

For completeness, we record the linear estimate and a refinement
of the mixed-norm estimate implicit in the preceding summation.

\begin{proof}[Proof of \eqref{intro:linearsharp}]
Apply Lemma~\ref{lem:tree} to exact extensions on a fixed frequency
cube. At a scale $\theta$ take the maximum over separated pairs
in $\ell^{p_*}$. The sum of the $p_*$th powers of the larger
data norms is bounded by $C\norm g_2^{p_*}$, by bounded pair
multiplicity and $p_*>2$. The terminal part tends to zero.
Using Theorem~\ref{th:corner} and \eqref{scaling} gives
\[
 \norm{\opE g}_{L^{p_*}(d\mu)}
 \lesssim\norm g_2\sum_{\theta\le1}
 \theta^{1/30}\max(1,\theta T)^{-1/30-\tau}
 \lesssim T^{-1/30}\norm g_2.
\]
Indeed, for $\theta T\le1$ the sum is bounded by $CT^{-1/30}$
by geometric summation in $\theta$. For $\theta T>1$ the
summands are $T^{-1/30}(\theta T)^{-\tau}$, and their sum has
the same bound.
\end{proof}

\begin{proof}[Proof of Corollary~\ref{cor:maximal}]
Take $T=1$. For any measurable choice $t(x)$, the pushforward of
Lebesgue measure by $x\mapsto(x,t(x))$ satisfies \eqref{admiss}
up to a fixed factor, since the spatial projection of any ball of
radius $r$ has volume at most $Cr^3$. The linear bound at $T=1$
follows already from Theorem~\ref{th:sep} by \eqref{linearR}, since
$\sum_{\theta\le1}\theta^{1/30}<\infty$ over dyadic scales. For
each finite set of times choose the first maximizer at each $x$.
The bound is uniform in the set. Exhaust a countable dense set
of times and use continuity and monotone convergence. This proves
\eqref{eq:maximal} at $N=1$. Scaling gives
$N^{3/2-3/p_*}=N^{2/5}$, and sharpness follows from the maximal
counterexamples discussed in Section~\ref{sec:sum}.
\end{proof}

\begin{corollary}\label{cor:lorentz}
At the corner the conclusion of Theorem~\ref{th:main} can be
strengthened to the time Lorentz norm
\[
 \norm{Uf}_{L_x^{30/11}L_t^{30,30/11}}
 \lesssim\norm f_{\dot H^{1/3}(\R^3)}.
\]
\end{corollary}
\begin{proof}
For $P=p_*$ and $Q=q_*$ the sum
$\sum_T T^{P/Q}\norm{F_x^*(T)}_{L_x^P}^P$ in the proof of
Lemma~\ref{lem:mixed} is equivalent to the $P$th power of
$\norm F_{L_x^PL_t^{Q,P}}$, by the definition
$\norm v_{L^{Q,P}}^P=\int_0^\infty(t^{1/Q}v^*(t))^P\dd t/t$.
The proof of Lemma~\ref{lem:mixed} bounds the $P$th root of this
sum by $C B_R^{2/P}\norm g_2$ and gives $\sup_R B_R<\infty$.
Letting $R\to\infty$ gives the Lorentz estimate on a fixed annulus.
Rescaling to $|\xi|\sim N$ introduces the factor $N^{1/3}$.

We justify the global frequency sum. The time-frequency recombination
operator $\{v_N\}\mapsto\sum_N\wt P_N^t v_N$, with time multipliers
equal to one on the corresponding frequency intervals
$|\sigma|\sim N^2$, is bounded from $L^r(\ell^2)$ to $L^r$ for
$1<r<\infty$ by the usual square function inequality and duality.
Real interpolation of two such inequalities, with exponents on
either side of $Q$, gives the bound from $L^{Q,P}(\ell^2)$
to $L^{Q,P}$. Applying it at each $x$ with $v_N=UP_Nf$
and using the triangle inequality in the equivalent Banach norm
of $L_t^{Q/2,P/2}$, since $Q/2,P/2>1$, we obtain
\[
 \begin{split}
 \norm{Uf}_{L_x^PL_t^{Q,P}}^2
 &\lesssim\left\|\sum_N |UP_Nf|^2\right\|_{L_x^{P/2}L_t^{Q/2,P/2}}\\
 &\lesssim\sum_N\norm{UP_Nf}_{L_x^PL_t^{Q,P}}^2
 \lesssim\sum_N N^{2/3}\norm{P_Nf}_2^2.
 \end{split}
\]
The last expression is bounded by $C\norm f_{\dot H^{1/3}}^2$.
The argument is first carried out for finite frequency sums and
then extended by completion.
\end{proof}

\section*{Use of artificial intelligence}
We formulated the questions studied in this paper and directed
the investigation of the three-dimensional problem, including
the endpoint. We examined the proposed arguments, revised and
reorganized the proofs, and simplified several intermediate
steps. We independently verified the mathematical arguments and
references in the preceding version.

During this work we discussed possible proofs with ChatGPT
(OpenAI). ChatGPT suggested several key ideas for the weighted
estimates for separated waves, the analysis of tangential packets
and the endpoint argument. It helped identify difficulties in
preliminary proofs and drafted substantial portions of the text.
We also used ChatGPT to develop and draft the arguments for
the weighted summation, the projected tube count, the selection
of planes and the endpoint iteration, and to give an example
limiting the possible decay for separated waves. In the present
revision we used it to compare the statements of the cited
estimates with their applications and to expand the proofs of
the local decoupling, transversality and energy redistribution
estimates. We used it for literature searches, English editing
and proofreading. We take full responsibility for the mathematical
arguments and the final text.

\begingroup
\small
\Needspace{12\baselineskip}

\endgroup

\begin{flushleft}
	\vspace{0.3cm}\textsc{Bowen An\\
		School of Mathematics and Statistics, Northwestern Polytechnical University, 710129, Xi'an, People's Republic of China\\
		Email address:}  anbowen@mail.nwpu.edu.cn

	\vspace{0.3cm}\textsc{Wenjuan Li\\
		School of Mathematics and Statistics, Northwestern Polytechnical University, 710129, Xi'an, People's Republic of China\\
		Email address:} liwj@nwpu.edu.cn

	\vspace{0.3cm}\textsc{Huiju Wang (Corresponding Author)\\
		School of Mathematics and Statistics, Henan University, 475000, Kaifeng, People's Republic of China\\
		Email address:} huijuwang@mail.nwpu.edu.cn
\end{flushleft}

\begin{thebibliography}{99}
\setlength{\itemsep}{2pt plus 1pt}

\bibitem{BD}
J. Bourgain and C. Demeter,
\href{https://doi.org/10.4007/annals.2015.182.1.9}{The proof of the
$\ell^2$ decoupling conjecture},
\emph{Ann. of Math.} (2) \textbf{182} (2015), 351--389.

\bibitem{DKWZ}
X. Du, J. Kim, H. Wang and R. Zhang,
\href{https://doi.org/10.4310/MRL.2020.v27.n3.a4}{Lower bounds for estimates of
the \Sch{} maximal function},
\emph{Math. Res. Lett.} \textbf{27} (2020), 687--692.

\bibitem{DL}
X. Du and J. Li,
\href{https://doi.org/10.1016/j.jfa.2024.110737}{$L^p$ estimates of the maximal
\Sch{} operator in $\R^n$},
\emph{J. Funct. Anal.} \textbf{288} (2025), Paper No. 110737.
Numbering as in \href{https://arxiv.org/abs/2404.10958v2}{arXiv:2404.10958v2}.

\bibitem{DLWZ}
X. Du, J. Li, H. Wang and R. Zhang,
$L^p$ weighted Fourier restriction estimates,
\href{https://arxiv.org/abs/2404.10951v1}{arXiv:2404.10951v1} (2024).

\bibitem{Kakeya}
L. Guth,
\href{https://arxiv.org/abs/0811.2251v2}{The endpoint case of the
Bennett--Carbery--Tao multilinear Kakeya conjecture},
\emph{Acta Math.} \textbf{205} (2010), 263--286.

\bibitem{Guth}
L. Guth,
\href{https://arxiv.org/abs/1603.04250v3}{Restriction estimates using
polynomial partitioning II},
\emph{Acta Math.} \textbf{221} (2018), 81--142.

\bibitem{LRV}
S. Lee, K. M. Rogers and A. Vargas,
\href{https://doi.org/10.1016/j.aim.2010.12.006}{An endpoint
space-time estimate for the \Sch{} equation},
\emph{Adv. Math.} \textbf{226} (2011), 4266--4285.

\bibitem{LMY}
J. Li, C. Miao and A. Yu,
The space-time estimates for the \Sch{} equation,
\href{https://arxiv.org/abs/2402.13539v1}{arXiv:2402.13539v1} (2024).

\bibitem{Lin}
Z. Lin, Reversed mixed-norm space-time estimates for the
\Sch{} evolution,
\href{https://arxiv.org/abs/2612.04030v1}{arXiv:2612.04030v1} (2026).

\bibitem{Planar}
OpenAI,
\href{https://mathcommunity.github.io/oai-math-revised/papers/Endpoint-convergence-for-the-planar-Schrodinger-equation-September-24-2026/paper.pdf}{Endpoint convergence for the planar \Sch{} equation},
preprint, 24 September 2026, Proposition 3.1 and Theorem 5.1.

\bibitem{Higher}
OpenAI,
\href{https://mathcommunity.github.io/oai-math-revised/papers/Endpoint-pointwise-convergence-for-the-Schrodinger-equation-in-higher-dimensions-September-24-2026/paper.pdf}{Endpoint pointwise convergence for the \Sch{} equation in higher dimensions},
preprint, 24 September 2026, Proposition 2.2.

\bibitem{Planchon}
F. Planchon, Dispersive estimates and the 2D cubic NLS equation,
\emph{J. Anal. Math.} \textbf{86} (2002), 319--334.

\bibitem{Tao}
T. Tao,
\href{https://arxiv.org/abs/math/0210084v2}{A sharp bilinear restriction
estimate for paraboloids},
\emph{Geom. Funct. Anal.} \textbf{13} (2003), 1359--1384.

\end{thebibliography}
\end{document}